\pdfoutput=1
\documentclass[11pt,a4paper]{article}
\usepackage[T1]{fontenc}
\usepackage[utf8]{inputenc}
\usepackage{lmodern}
\usepackage{microtype}
\usepackage{amsmath,amssymb,amsthm}
\usepackage[margin=2.5cm]{geometry}
\usepackage{enumitem}
\usepackage{booktabs,array,tabularx}
\usepackage{aliascnt}
\usepackage{capt-of}
\usepackage[hidelinks]{hyperref}
\hypersetup{
  pdftitle={Algebraic Criteria for Pseudofiniteness and Saturated Pseudofinite Abelian Groups},
  pdfauthor={Fazyl Zhebey, Markhabatov Nurlan}}

\theoremstyle{plain}
\newtheorem{theorem}{Theorem}[section]
\newaliascnt{lemma}{theorem}
\newtheorem{lemma}[lemma]{Lemma}
\aliascntresetthe{lemma}
\newaliascnt{proposition}{theorem}
\newtheorem{proposition}[proposition]{Proposition}
\aliascntresetthe{proposition}
\newaliascnt{corollary}{theorem}
\newtheorem{corollary}[corollary]{Corollary}
\aliascntresetthe{corollary}
\newtheorem*{theoremA}{Theorem A}
\newtheorem*{theoremB}{Theorem B}
\newtheorem*{theoremC}{Theorem C}
\theoremstyle{definition}
\newaliascnt{definition}{theorem}
\newtheorem{definition}[definition]{Definition}
\aliascntresetthe{definition}
\newaliascnt{example}{theorem}
\newtheorem{example}[example]{Example}
\aliascntresetthe{example}
\theoremstyle{remark}
\newaliascnt{remark}{theorem}
\newtheorem{remark}[remark]{Remark}
\aliascntresetthe{remark}
\numberwithin{equation}{section}

\newcommand{\N}{\mathbb{N}}
\newcommand{\Z}{\mathbb{Z}}
\newcommand{\Q}{\mathbb{Q}}
\newcommand{\R}{\mathbb{R}}
\newcommand{\PP}{\mathbb{P}}
\newcommand{\Fp}{\mathbb{F}_p}
\newcommand{\cont}{\mathfrak{c}}
\newcommand{\cU}{\mathcal{U}}
\newcommand{\cV}{\mathcal{V}}
\newcommand{\cW}{\mathcal{W}}
\newcommand{\cR}{\mathcal{R}}
\newcommand{\cD}{\mathcal{D}}
\newcommand{\cK}{\mathcal{K}}
\newcommand{\cG}{\mathcal{G}}
\newcommand{\cC}{\mathcal{C}}
\newcommand{\cH}{\mathcal{H}}
\newcommand{\cT}{\mathcal{T}}
\newcommand{\cP}{\mathcal{P}}
\newcommand{\Th}{\operatorname{Th}}
\newcommand{\Div}{\operatorname{Div}}
\newcommand{\coker}{\operatorname{coker}}
\newcommand{\ulim}{\operatorname{ulim}}
\newcommand{\lcm}{\operatorname{lcm}}
\newcommand{\diag}{\operatorname{diag}}
\newcommand{\tp}{\operatorname{tp}}
\newcommand{\Tf}{\mathrm{Tf}}
\newcommand{\tr}[1]{\langle #1\rangle}
\newcommand{\Pruf}[1]{C_{#1^{\infty}}}
\newcommand{\dimp}{\dim_{\Fp}}
\newcommand{\Zloc}{\Z_{(p)}}
\newcommand{\Ur}{\mathrm{U}}
\newcommand{\SU}{\mathrm{SU}}
\newcommand{\MM}{\mathbb{M}}
\newcommand{\fB}{\mathfrak{B}}
\newcommand{\cI}{\mathcal{I}}
\newcommand{\rhoCG}{\rho_{\mathrm{CG}}}
\newcommand{\Dim}{\operatorname{Dim}}
\newcommand{\Meas}{\operatorname{Meas}}

\title{\bfseries Algebraic Criteria for Pseudofiniteness\\ and Saturated Pseudofinite Abelian Groups\\[4pt]
\large\mdseries }
\author{Fazyl Zhebey, Markhabatov Nurlan\\
\small L.\,N.~Gumilyov Eurasian National University, Astana, Kazakhstan}
\date{\small}

\begin{document}
\maketitle

\begin{abstract}
We study two questions about an infinite abelian group $A$: when is $A$ pseudofinite, and when is $A$ \emph{isomorphic}, not merely elementarily equivalent, to a nonprincipal ultraproduct of finite abelian groups indexed by $\N$.

For the first question we prove that $A$ is pseudofinite if and only if, for every prime $p$ and every $k\ge 0$, multiplication by $p$ on $p^kA$ has kernel and cokernel that are both infinite or both finite of the same order. Equivalent forms use integer matrices acting on pp-definable subgroups, or the Ulm invariants of $A$ and the dimensions of $A/(tA+pA)$ and $\Div(A)[p]$. All these criteria are stated directly in terms of $A$; the proofs use Szmielew's classification and explicit finite abelian groups built from $\lambda$--$L$ tables.

For the second question we show that $A$ is such an ultraproduct if and only if $A$ is algebraically compact, its Ulm invariants and its $p$-adic and Pr\"ufer multiplicities lie in $\N_0\cup\{\cont\}$, the four invariants $b_p,c_p,s_p,q_p$ coincide for every $p$, and the torsion-free rank of the divisible part of $A$ is $0$ or $\cont$ according as $A$ has bounded or unbounded exponent. These groups are exactly the saturated pseudofinite abelian groups of cardinality continuum (in ZFC); each complete pseudofinite theory of abelian groups has exactly one such model up to isomorphism, and one explicit sequence of finite factors can be used for all nonprincipal ultrafilters on $\N$.

We compute the U-rank of pseudofinite abelian groups with finitely many infinite layers. We prove a recent conjecture on classes of finite $p$-width and obtain a general characterization of $N$-dimensional asymptotic classes of finite abelian groups. Our criterion uses the rows of the $L$-tables. We also show that an infinite abelian group is MS-measurable if and only if it is pseudofinite and superstable.
\end{abstract}



\tableofcontents

\section{Introduction}\label{sec:1}

\subsection{Two questions}\label{sec:1.1}

An infinite structure is \emph{pseudofinite} if every first-order sentence true in it has a finite model; for pseudofinite groups see the survey \cite{Mcp18}. For an infinite abelian group $A$ this is equivalent to
\begin{equation}\label{eq:1.1}
A\equiv\prod_{n\to\cU}F_n\qquad\text{for some finite abelian }F_n\text{ and some nonprincipal ultrafilter }\cU\text{ on }\N.
\end{equation}
Replacing $\equiv$ by $\cong$ gives a much finer property. Every infinite ultraproduct of finite sets over $\N$ has cardinality $\cont=2^{\aleph_0}$, so a countable pseudofinite group satisfies \eqref{eq:1.1} but is never isomorphic to such an ultraproduct. We study both properties and the class
\[
\cK=\Bigl\{A:\ A\text{ infinite and }A\cong\prod_{n\to\cU}F_n\text{ for finite abelian }F_n\text{ and nonprincipal }\cU\text{ on }\N\Bigr\}.
\]

\subsection{Main results}\label{sec:1.2}

Notation is fixed in Section~\ref{sec:2}. For a prime $p$ and $k\ge 0$ let $\mu_{p,k}\colon p^kA\to p^kA$ be multiplication by $p$; its kernel is $(p^kA)[p]$ and its cokernel is $p^kA/p^{k+1}A$. We write $a_{p,k}(A)$ for the Ulm invariants, $b_p(A)$ for $\dimp A/(tA+pA)$, $c_p(A)$ for $\dimp\Div(A)[p]$, $s_p(A),q_p(A)$ for the infima over $k$ of the dimensions of the kernel and of the cokernel of $\mu_{p,k}$, $\rho(A)$ for the torsion-free rank of $\Div(A)$, and $\tr{\kappa}$ for $\kappa$ if $\kappa$ is finite and for $\infty$ if $\kappa$ is infinite.

\begin{theoremA}
For an infinite abelian group $A$ the following are equivalent.
\begin{enumerate}[label=\textup{(\roman*)}]
\item $A$ is pseudofinite.
\item For every parameter-free pp-definable $H\le A^r$ and every $M\in M_t(\Z)$, the kernel and the cokernel of $M$ on $H^t$ are both infinite or both finite of the same order.
\item For every prime $p$ and every $k\ge 0$, the kernel and the cokernel of $\mu_{p,k}$ are both infinite or both finite of the same order.
\item $\tr{s_p(A)}=\tr{q_p(A)}$ for every prime $p$.
\item For every prime $p$, either $a_{p,k}(A)\ne 0$ for infinitely many $k$, or $\tr{b_p(A)}=\tr{c_p(A)}$.
\end{enumerate}
\end{theoremA}

Conditions (ii)--(v) are algebraic criteria stated directly in terms of $A$; they require neither algebraic compactness nor passage to a saturated elementary extension. For the earlier literature see Section~\ref{sec:1.3}. Section~\ref{sec:4.3} shows by counterexamples which natural weakenings and strengthenings of (ii)--(v) fail. By condition (iii$'$) of Theorem~\ref{thm:4.4}, it suffices in (iii) to consider the layers $k\ge k_p$.

\begin{theoremB}
For an infinite abelian group $A$ the following are equivalent.
\begin{enumerate}[label=\textup{(\Roman*)}]
\item $A\in\cK$.
\item $A\cong M(\cD)$ for an admissible system $\cD$ as in Definition~\ref{def:8.1}.
\item $A$ is algebraically compact; $a_{p,k}(A),b_p(A),c_p(A)\in\N_0\cup\{\cont\}$; $b_p(A)=c_p(A)=s_p(A)=q_p(A)$ for all $p$; and $\rho(A)=0$ if $A$ has bounded exponent, $\rho(A)=\cont$ otherwise.
\item $A$ is pseudofinite, $\aleph_1$-saturated, and $a_{p,k}(A),b_p(A),c_p(A),\rho(A)\in\N_0\cup\{\cont\}$.
\end{enumerate}
Moreover, for every admissible $\cD$ there is one explicit sequence of finite groups $F_n(\cD)$ such that
\[
\prod_{n\to\cU}F_n(\cD)\cong M(\cD)\qquad\text{for every nonprincipal }\cU\text{ on }\N.
\]
\end{theoremB}

\begin{theoremC}
In ZFC, $\cK$ is exactly the class of saturated pseudofinite abelian groups of cardinality $\cont$. Elementarily equivalent groups in $\cK$ are isomorphic, and every complete theory of infinite pseudofinite abelian groups has exactly one model in $\cK$ up to isomorphism.
\end{theoremC}

For the proofs of Theorems~A and~B, see Theorems~\ref{thm:4.4} and~\ref{thm:12.1}, respectively. Theorem~C follows from Theorems~\ref{thm:10.7} and~\ref{thm:13.2}.

Theorem~A characterizes pseudofiniteness and necessarily does not distinguish infinite cardinalities: a pseudofinite theory has models of every infinite cardinality and of very different structure. Theorem~B uses the cardinals themselves and characterizes the narrower class $\cK$. The family $\Z_p\oplus\Pruf{p}\oplus\Q^{(\kappa)}$ (Example~\ref{ex:14.6}) is pseudofinite for every $\kappa$ but lies in $\cK$ only for $\kappa=\cont$. In Theorem~C saturation cannot be weakened to $\theta$-saturation for any $\theta<\cont$; in particular, among pseudofinite abelian groups of cardinality $\cont$, $\aleph_1$-saturation characterizes $\cK$ if and only if the continuum hypothesis holds (Corollary~\ref{cor:10.9}). Each of the four cardinal conditions in Theorem~B(IV) is needed separately at every level of saturation $\aleph_1\le\theta<\cont$ (Theorem~\ref{thm:14.12}), and also for $\cont$-saturated groups of cardinality $\cont^+$ (Remark~\ref{rem:14.13}). These results are proved in ZFC. The equivalences of Theorem~B and the first statement of Theorem~C extend to good ultrafilters on an uncountable index set of cardinality $\kappa$, with $\cont$ replaced by $2^\kappa$; finite factors which can be used for all good ultrafilters then exist if and only if $\kappa$ has countable cofinality (Theorem~\ref{thm:12.4}).

\subsection{Relation to previous work}\label{sec:1.3}

The elementary theory of abelian groups was classified by Szmielew \cite{Szm55}; see also Eklof--Fisher \cite{EF72} and \cite[Appendix~A.2]{Hod93}. Ershov \cite{Er63} proved the decidability of the elementary theories of certain classes of abelian groups, including the class of finite abelian groups. Basarab \cite{Bas75} studied the models of the elementary theory of finite abelian groups; his conditions are formulated in terms of saturated models. Herzog and Rothmaler \cite[Theorem~3.1]{HR09} formulated equivalent conditions for pseudofiniteness, one of which involves the multiplicities of the Pr\"ufer and $p$-adic components in a saturated elementary extension. A related statement appears in \cite[Theorem~A.2.14]{Hod93}, with references to Ershov and Basarab, as observed by C\'ordoba-Caycedo and Garc\'ia \cite[\S1]{CG26}.

The first author's paper \cite{Zh26} gives a direct constructive proof of the equivalence (i)$\Leftrightarrow$(iv) for arbitrary infinite abelian groups by the $\lambda$--$L$ table method. In the present paper we establish equivalent algebraic criteria expressed directly in terms of the invariants of the group itself, without passing to a saturated elementary extension; the proofs use Szmielew's classification, the balance of kernels and cokernels, and the $\lambda$--$L$ tables of Section~\ref{sec:3}. Independently and at about the same time, C\'ordoba-Caycedo and Garc\'ia \cite[Theorem~3.17]{CG26} proved that $G$ is pseudofinite if and only if the divisible and torsion-free Szmielew invariants $D(p,n;G)$ and $\Tf(p,n;G)$ agree for all primes $p$ and $n>0$, where equality is understood in the sense of \cite[Observation~2.20]{CG26}, that is, all infinite values are identified (Remark~\ref{rem:15.1}). In this form the condition is equivalent to (iii) of Theorem~A, since the layer $n=0$ follows from $n=1$ by Lemma~\ref{lem:4.2}. The identity $|C[p]|=|C/pC|$ for finite cyclic $C$, transferred to pseudofinite groups, is also used in \cite[Appendix~B]{dE22} (joint with Herzog) to characterize pseudofinite-cyclic groups.

Section~\ref{sec:15} also records clarifications of some further statements of \cite{CG26}. In brief: the invariants of \cite[Definition~2.19]{CG26} are to be read with values in $\N\cup\{\infty\}$ (Remark~\ref{rem:15.1}); \cite[Theorem~3.27]{CG26} on the $\omega$-stable case holds for countable groups, and in general with arbitrary cardinals (Proposition~\ref{prop:15.2}); the group of \cite[Example~4.8]{CG26} has all Ulm invariants $a_{p,k}$ equal to $1$ and is elementarily equivalent to $\bigoplus_k C_{p^k}$ (Remark~\ref{rem:15.3}); the U-rank of an infinite pseudofinite abelian group $A$ with finitely many infinite layers (that is, with $p^nA/p^{n+1}A$ infinite for only finitely many pairs $(p,n)$) is $\sum k+\varepsilon(A)$, the sum over the pairs $(p,k)$ with $a_{p,k}(A)$ infinite and $\varepsilon(A)\in\{0,1\}$, which agrees with the value in \cite[Theorem~5.4]{CG26} exactly when at most one Ulm invariant is infinite at each prime (Theorem~\ref{thm:15.9}, Corollary~\ref{cor:15.10}); \cite[Corollary~4.24]{CG26} is replaced by a characterization of the $N$-dimensional asymptotic classes closed under direct sums as the classes of powers of a single finite $p$-group (Theorem~\ref{thm:15.21}); and \cite[Conjecture~4.30]{CG26} holds (Theorem~\ref{thm:15.19}). More generally, we describe all $N$-dimensional asymptotic classes of finite abelian groups by the rows of their $L$-tables (Theorem~\ref{thm:15.26}), and we show that an infinite abelian group is MS-measurable if and only if it is pseudofinite and superstable (Theorem~\ref{thm:15.29}). The main criterion of \cite{CG26} is not affected.

In connection with the criteria of Pavlyuk and Sudoplatov
\cite[Theorem~4.2(2),(3), Corollary~4.3]{PS19}, we note that
$\beta_p$ and $\gamma_p$ may take positive finite values.
For every integer $r\ge1$, the group
$G_r=\prod_{n\to\cU}C_{p^n}^{(r)}$ is pseudofinite and satisfies
$\beta_p(G_r)=\gamma_p(G_r)=r$.

Ultraproducts of arbitrary abelian groups were studied by Eklof \cite{Ek73}. He proved that nonprincipal ultraproducts over a countable index set are ultrapowers with respect to $\omega$-incomplete ultrafilters \cite[Abstract, Corollary~3.2]{Ek73}, that such ultrapowers are algebraically compact and satisfy, in our notation, $b_p=q_p$ and $c_p=s_p$ \cite[Lemma~2.2]{Ek73}, and he characterized them \cite[Theorem~2.3]{Ek73}. His diagonal lemma \cite[Theorem~1.7]{Ek73} and the embedding into $A/(tA+pA)$ of an ultraproduct of layers chosen along a diagonal in the proof of \cite[Theorem~3.1]{Ek73} are used in our Section~\ref{sec:6}. Ivanov \cite{Iv92} computed the invariants of ultrapowers $A^\omega/\cU$ and characterized such ultrapowers \cite[Theorems~1--5]{Iv92}. Using Eklof's results we show that $\cK$ consists exactly of those ultrapowers $A^\omega/\cU$ of cardinality $\cont$ in which $b_p=c_p$ for every $p$ (Proposition~\ref{prop:8.2}); the cardinality alone does not suffice (Remark~\ref{rem:8.3}). The structure of algebraically compact groups is due to Kaplansky and Fuchs \cite{Kap69,Fu15}; the dichotomy ``finite or $\cont$'' for ultraproducts of finite sets is due to Frayne--Morel--Scott and Keisler \cite{FMS62,Kei67}; saturated models of stable theories exist by Harnik \cite{Har75} (see also \cite{She90}); for abelian groups, the $\theta$-saturated groups and the cardinals in which a saturated model exists were described by Eklof and Fisher \cite{EF72}.

What is specific to the present paper is the following.
\begin{enumerate}[label=(\alph*)]
\item The kernel--cokernel forms (ii), (iii) and the form (v) of the pseudofiniteness criterion, with algebraic proofs using Szmielew's theorem, the counterexamples of Section~\ref{sec:4.3}, and the corollaries for torsion-free and torsion groups; in particular every infinite reduced torsion group is pseudofinite, so an isomorphism classification of all pseudofinite groups would in particular classify all reduced $p$-groups (Remark~\ref{rem:4.7}).
\item For finite factors, the coincidence $s_p=q_p$ coming from the finite balance $(p^kF)[p]\cong p^kF/p^{k+1}F$; combined with Eklof's equalities it gives the identity $b_p=c_p=s_p=q_p$ (Theorem~\ref{thm:6.4}). We give a complete proof inside the $\lambda$--$L$ framework.
\item The algebraic characterization of $\cK$ (Theorem~B), its identification with the saturated pseudofinite groups of cardinality $\cont$ in ZFC, the canonical representative of each pseudofinite theory (Theorem~C), and the description of $\cK$ among ultrapowers over $\omega$ (Proposition~\ref{prop:8.2}).
\item The explicit uniform realization $\prod_{n\to\cU}F_n(\cD)\cong M(\cD)$, and the description of all sequences of finite groups which realize $M(\cD)$ along every nonprincipal ultrafilter on $\N$ (Proposition~\ref{prop:9.8}). The groups $F_n(\cD)$ are an adaptation of the construction in \cite[proof of Theorem~5]{Zh26}; the isomorphism follows from the computation of the invariants and Theorem~\ref{thm:2.2}. The extension to good ultrafilters on uncountable index sets, where such a uniform choice is possible if and only if the cardinality of the index set has countable cofinality (Theorem~\ref{thm:12.4}).
\item Examples and counterexamples: independence of the four conditions in Theorem~B, the saturation spectrum of $C_p^{(\mu)}\oplus C_{p^2}^{(\cont)}$, the families $\Z_p\oplus\Pruf{p}\oplus\Q^{(\kappa)}$ and $C_p^{(\kappa)}$, and the role of the continuum hypothesis. It is equivalent to the statement that $\aleph_1$-saturation characterizes $\cK$ among pseudofinite abelian groups of cardinality $\cont$. If $\cont>\aleph_1$, each of the four cardinal conditions in Theorem~B(IV) is needed separately (Corollary~\ref{cor:10.9}, Theorem~\ref{thm:14.12}).
\item The U-rank formula for infinite pseudofinite abelian groups with finitely many infinite layers (Theorem~\ref{thm:15.9}); the description of the $N$-dimensional asymptotic classes of finite abelian groups by $L$-rows (Theorem~\ref{thm:15.26}), the proof of \cite[Conjecture~4.30]{CG26} (Theorem~\ref{thm:15.19}), whose part (2) also follows from a direct counting argument with the $L$-rows and the definition of an asymptotic class (second proof of Proposition~\ref{prop:15.18}), and the classification of such classes closed under direct sums (Theorem~\ref{thm:15.21}); the realization of every pseudofinite superstable theory of abelian groups by an asymptotic class of the least possible dimension (Theorem~\ref{thm:15.29}); and clarifications to several statements of \cite{CG26} (Section~\ref{sec:15}).
\end{enumerate}
We do not claim novelty for the general results of model theory used in the proofs (stability of theories of modules, existence of saturated models, the description of $\theta$-saturated groups by their invariants in Theorem~\ref{thm:10.3}, which we prove for completeness, the description of U-ranks by chains of pp-definable subgroups in Theorem~\ref{thm:15.7}), nor for statements that follow directly from \cite{Ek73,Iv92}, nor for the equivalence of MS-measurability with pseudofiniteness and superstability, which can also be obtained from Kestner's classification \cite[Theorem~4.13]{Kes14}.

\subsection{Organization}\label{sec:1.4}

Section~\ref{sec:2} fixes notation and recalls algebraic compactness and the Kaplansky--Fuchs classification. Section~\ref{sec:3} describes the $\lambda$--$L$ tables. Section~\ref{sec:4} proves Theorem~A and gives the counterexamples. Sections~\ref{sec:5}--\ref{sec:7} prove the necessity part of Theorem~B. Section~\ref{sec:8} treats admissible systems and ultrapowers over $\omega$, Section~\ref{sec:9} the explicit factors and the row criterion, Section~\ref{sec:10} saturation (including a criterion for $\theta$-saturation), Section~\ref{sec:11} kernels and cokernels. The main theorem is proved in Section~\ref{sec:12}, canonical models in Section~\ref{sec:13}, Section~\ref{sec:14} collects examples, Section~\ref{sec:15} treats U-ranks, asymptotic classes and MS-measurability, with clarifications to \cite{CG26}, and Section~\ref{sec:16} contains concluding remarks.

\section{Preliminaries}\label{sec:2}

\subsection{Notation and invariants}\label{sec:2.1}

All groups are abelian and written additively; the language is $\{0,+,-\}$. We write $\N=\{1,2,\dots\}$, $\N_0=\N\cup\{0\}$, $\PP$ for the set of primes, $C_{p^k}=\Z/p^k\Z$, $\Pruf{p}$ for the Pr\"ufer $p$-group, $\Zloc=\{a/b\in\Q:p\nmid b\}$, $\Z_p$ for the $p$-adic integers and $M^{(\kappa)}$ for the direct sum of $\kappa$ copies of $M$. For a group $A$, $tA$ is the torsion subgroup, $\Div(A)$ the largest divisible subgroup, $A[m]=\{a:ma=0\}$ and $mA=\{ma:a\in A\}$. Throughout, $\cU$ is a nonprincipal ultrafilter on $\N$.

For $p\in\PP$ and $k\ge 1$ the \emph{Ulm invariant} of $A$ at height $k-1$ is
\begin{equation}\label{eq:2.1}
a_{p,k}(A)=\dimp\frac{(p^{k-1}A)[p]}{(p^kA)[p]}.
\end{equation}
For $k\ge 0$ put
\begin{equation}\label{eq:2.2}
D_{p,k}(A)=\dimp(p^kA)[p],\qquad T_{p,k}(A)=\dimp p^kA/p^{k+1}A.
\end{equation}
These are the dimensions of the kernel and of the cokernel of multiplication $\mu_{p,k}\colon p^kA\to p^kA$ by $p$. Put
\begin{equation}\label{eq:2.3}
s_p(A)=\inf_{k\ge 0}D_{p,k}(A),\qquad q_p(A)=\inf_{k\ge 0}T_{p,k}(A),
\end{equation}
and
\begin{equation}\label{eq:2.4}
b_p(A)=\dimp\frac{A}{tA+pA},\qquad c_p(A)=\dimp\Div(A)[p],\qquad \rho(A)=\dim_{\Q}\frac{\Div(A)}{\Div(A)\cap tA}.
\end{equation}
All of these are cardinals; distinct infinite values are not identified. For a cardinal $\kappa$ let $\tr{\kappa}=\kappa$ if $\kappa<\aleph_0$ and $\tr{\kappa}=\infty$ otherwise, and for $r\in\N_0\cup\{\infty\}$ let $\iota(r)=r$ if $r<\infty$ and $\iota(\infty)=\cont$.

In Szmielew's classification \cite{Szm55,EF72} two groups are elementarily equivalent if and only if they have the same invariants $\tr{a_{p,k}}$, $\tr{s_p}$, $\tr{q_p}$ and the same exponent (finite or unbounded). In the notation of \cite{Zh26}, writing $\infty$ for the common infinite value $\omega$, we have $\alpha_{p,k}=\tr{a_{p,k}}$, $\beta_p=\tr{s_p}$ and $\gamma_p=\tr{q_p}$ (cf.\ \cite[\S A.2]{Hod93}). The indexing in \cite[\S3]{PS19} gives $\alpha^{\mathrm{PS}}_{p,n}=\min\{a_{p,n+1},\omega\}$.

A \emph{pp-formula} is an existentially quantified finite conjunction of homogeneous integral linear equations; it defines a subgroup of a finite power of the group, and an instance with parameters defines the empty set or a coset of that subgroup. Modulo the theory of a given group every formula is a Boolean combination of pp-formulas \cite{Bau76,Pre88,Zie84}. Quotients of pp-definable subgroups are uniformly interpretable. For an infinite cardinal $\theta$, a structure is $\theta$-saturated if it realizes all types over fewer than $\theta$ parameters; a structure of cardinality $\theta$ is saturated if it is $\theta$-saturated.

\begin{lemma}\label{lem:2.1}
Let $A$ be a group, $p$ a prime, $k\ge 0$, and $L_k=A[p^k]+pA$.
\begin{enumerate}[label=\textup{(\alph*)}]
\item There are exact sequences of $\Fp$-spaces
\[
0\to(p^{k+1}A)[p]\to(p^kA)[p]\to\tfrac{(p^kA)[p]}{(p^{k+1}A)[p]}\to 0,\qquad
0\to\tfrac{(p^kA)[p]}{(p^{k+1}A)[p]}\to\tfrac{p^kA}{p^{k+1}A}\xrightarrow{\ \cdot p\ }\tfrac{p^{k+1}A}{p^{k+2}A}\to 0,
\]
and the quotient $(p^kA)[p]/(p^{k+1}A)[p]$ occurring in both has dimension $a_{p,k+1}(A)$.
\item The map $x\mapsto p^kx$ induces $A/L_k\cong p^kA/p^{k+1}A$, identifying $L_{k+1}/L_k$ with the image of $(p^kA)[p]/(p^{k+1}A)[p]$ in \textup{(a)}.
\item $\bigcup_kL_k=tA+pA$. Consequently $b_p(A)\le q_p(A)$ and $c_p(A)\le s_p(A)$.
\end{enumerate}
\end{lemma}

\begin{proof}
(a) In the first sequence the maps are the inclusion and the quotient map. In the second, multiplication by $p$ maps $p^kA$ onto $p^{k+1}A$. If $px\in p^{k+2}A$ with $x\in p^kA$, write $px=p\cdot p^{k+1}z$; then $x-p^{k+1}z\in(p^kA)[p]$, so the kernel is $((p^kA)[p]+p^{k+1}A)/p^{k+1}A\cong(p^kA)[p]/(p^{k+1}A)[p]$.

(b) The map $\varphi\colon x\mapsto p^kx+p^{k+1}A$ is onto $p^kA/p^{k+1}A$. If $p^kx=p^{k+1}y$ then $x-py\in A[p^k]$, so $\ker\varphi=L_k$. Since $\varphi(pA)=0$, $\varphi(L_{k+1})=\varphi(A[p^{k+1}])$. If $p^{k+1}y=0$ then $p^ky\in(p^kA)[p]$, and every element of $(p^kA)[p]$ has this form. Hence $\varphi(L_{k+1})=((p^kA)[p]+p^{k+1}A)/p^{k+1}A\cong(p^kA)[p]/(p^{k+1}A)[p]$.

(c) Each torsion element is the sum of a $p$-primary element and an element of order prime to $p$, and the latter lies in $pA$; hence $tA+pA=\bigcup_kL_k$. By (b), $b_p(A)=\dimp A/\bigcup_kL_k\le\dimp A/L_k=T_{p,k}(A)$ for every $k$. Finally $\Div(A)[p]\subseteq(p^kA)[p]$ for every $k$.
\end{proof}

\subsection{Algebraic compactness}\label{sec:2.2}

A group $A$ is \emph{algebraically compact} (pure-injective) if every system of integral linear equations with constants in $A$, all of whose finite subsystems are solvable in $A$, is solvable in $A$.

A nonprincipal ultraproduct over $\N$ in a countable language is $\aleph_1$-saturated \cite[Theorem~6.1.1]{CK90}, and every $\aleph_1$-saturated group is algebraically compact. To see the latter, well-order the variables of a finitely solvable system and assign values one at a time. When the earlier values are fixed, each finite subsystem restricts the next variable to a nonempty coset of a pp-definable subgroup; these cosets have the finite intersection property, and cosets of the same homogeneous subgroup which intersect coincide. Since there are only countably many parameter-free unary pp-formulas, countably many coset conditions suffice, and $\aleph_1$-saturation gives a value keeping every finite subsystem solvable. At limit stages every finite subsystem involves finitely many assigned variables. For ultraproducts see also \cite[Lemma~1.8]{Ek73}. In an algebraically compact group, every finitely solvable system $x=n_1y_1$, $y_1=n_2y_2,\dots$ is solvable; in particular
\begin{equation}\label{eq:2.5}
\bigcap_k(p^kA)[p]=\Div(A)[p],\qquad \bigcap_{n\ge 1}nA=\Div(A).
\end{equation}

\begin{theorem}\label{thm:2.2}
Every algebraically compact group $A$ satisfies
\begin{equation}\label{eq:2.6}
A\cong\Q^{(\rho(A))}\oplus\bigoplus_p\Pruf{p}^{(c_p(A))}\oplus\prod_p\Bigl(\Zloc^{(b_p(A))}\oplus\bigoplus_{k\ge 1}C_{p^k}^{(a_{p,k}(A))}\Bigr)^{\wedge}_{p},
\end{equation}
where ${}^{\wedge}_{p}$ is the $p$-adic completion $B\mapsto\varprojlim_mB/p^mB$. The cardinals $\rho,b_p,c_p,a_{p,k}$ determine $A$ up to isomorphism, and arbitrary cardinals on the right-hand side give an algebraically compact group with exactly these invariants.
\end{theorem}

For the Kaplansky--Fuchs classification see \cite{Kap69} and \cite[Ch.~6]{Fu15}. For the form of the invariants see \cite[Lemma~2.1]{Ek73}. The $p$-adic completion in \eqref{eq:2.6} must not be confused with the full product of the cyclic summands; see Example~\ref{ex:14.4}.

\section{The \texorpdfstring{$\lambda$--$L$}{lambda-L} table method}\label{sec:3}

Let $F$ be a finite abelian group and write
\begin{equation}\label{eq:3.1}
F\cong\bigoplus_p\bigoplus_{j\ge 1}C_{p^j}^{(\lambda_{p,j}(F))},\qquad L_{p,k}(F)=\sum_{j\ge k}\lambda_{p,j}(F).
\end{equation}
The $\lambda$-table records the number of cyclic summands of order exactly $p^k$; the $L$-table records the number of cyclic $p$-summands of order at least $p^k$. Here $k$ indexes the \emph{order} $p^k$ of a summand (a generator has $p$-height $0$), not the height of an element. On finite groups $\lambda_{p,k}(F)$ is the classical Ulm--Kaplansky invariant $a_{p,k}(F)$, and
\begin{equation}\label{eq:3.2}
\lambda_{p,k}(F)=L_{p,k}(F)-L_{p,k+1}(F),\qquad L_{p,k}(F)\ge L_{p,k+1}(F)\ge 0.
\end{equation}
For each finite group $F$ the subtraction in \eqref{eq:3.2} is carried out with the integers $L_{p,k}(F)$ and $L_{p,k+1}(F)$, before passing to an ultralimit.

\begin{lemma}\label{lem:3.1}
For a finite abelian group $F$, a prime $p$ and $k\ge 0$,
\begin{equation}\label{eq:3.3}
(p^kF)[p]\cong p^kF/p^{k+1}F\cong C_p^{(L_{p,k+1}(F))},\qquad
\frac{(p^{k-1}F)[p]}{(p^kF)[p]}\cong C_p^{(\lambda_{p,k}(F))}\ (k\ge 1).
\end{equation}
Thus $D_{p,k}(F)=T_{p,k}(F)=L_{p,k+1}(F)$ and $a_{p,k}(F)=\lambda_{p,k}(F)$.
\end{lemma}

\begin{proof}
Both sides commute with finite direct sums, so let $F=C_{q^j}$. If $q\ne p$ both groups vanish. If $q=p$ and $j\le k$ both vanish. If $j>k$, then $(p^kC_{p^j})[p]$ and $p^kC_{p^j}/p^{k+1}C_{p^j}$ are cyclic of order $p$. Hence every cyclic $p$-summand of order at least $p^{k+1}$ contributes one dimension to each side. Passing from layer $k-1$ to layer $k$ removes exactly the contributions of the summands of order $p^k$.
\end{proof}

\begin{example}\label{ex:3.2}
For $F=C_p\oplus C_{p^2}^{(2)}\oplus C_{p^5}\oplus C_{p^7}^{(3)}$ the nonzero $\lambda$-entries are $\lambda_{p,1}=1$, $\lambda_{p,2}=2$, $\lambda_{p,5}=1$, $\lambda_{p,7}=3$, and its $L$-row is given in Table~\ref{tab:1}.
\begin{center}
$\begin{array}{c|cccccccc}
k & 1 & 2 & 3 & 4 & 5 & 6 & 7 & 8\\ \hline
L_{p,k}(F) & 7 & 6 & 4 & 4 & 4 & 3 & 3 & 0
\end{array}$
\captionof{table}{The $L$-row of the group $F$ at the prime $p$.}\label{tab:1}
\end{center}
For instance $(p^2F)[p]\cong C_p^{(4)}\cong p^2F/p^3F$ and $\lambda_{p,5}=L_{p,5}-L_{p,6}=1$. One table determines both the torsion layers and the quotient layers.
\end{example}

\begin{remark}\label{rem:3.3}
The entries $\lambda_{p,k}$ are the Ulm invariants. The equality of orders in \eqref{eq:3.3} follows from Lemma~\ref{lem:4.1}. It is used in \cite[Appendix~B]{dE22} for cyclic groups and in \cite[Theorem~3.12]{CG26} for all finite abelian groups. In the \emph{$\lambda$--$L$ table method} we arrange these entries in arrays indexed by the factor $F_n$, the prime $p$ and the integer $k$. Proposition~\ref{prop:5.3} reads the rows along $\cU$. In Section~\ref{sec:6} we use Eklof's diagonal lemma to choose an index $h(n)\to_{\cU}\infty$ along the $L$-rows. In Section~\ref{sec:9} we follow \cite{Zh26} to construct finite factors with prescribed rows.
\end{remark}

\section{Algebraic criteria of pseudofiniteness}\label{sec:4}

\subsection{Three lemmas}\label{sec:4.1}

\begin{lemma}\label{lem:4.1}
If $X$ is a finite abelian group and $\varphi\colon X\to X$ is a homomorphism, then $|\ker\varphi|=|\coker\varphi|$.
\end{lemma}

\begin{proof}
$|X|=|\ker\varphi|\cdot|\varphi(X)|=|\varphi(X)|\cdot|X/\varphi(X)|$.
\end{proof}

\begin{lemma}\label{lem:4.2}
For every group $A$, prime $p$ and $k\ge 0$,
\[
D_{p,k}(A)=a_{p,k+1}(A)+D_{p,k+1}(A),\qquad T_{p,k}(A)=a_{p,k+1}(A)+T_{p,k+1}(A),
\]
where both sums use cardinal addition. Hence $D_{p,k}$ and $T_{p,k}$ are at least $\sum_{j=k+1}^{m}a_{p,j}(A)$ for every $m>k$, and if $\tr{D_{p,k+1}(A)}=\tr{T_{p,k+1}(A)}$ then $\tr{D_{p,k}(A)}=\tr{T_{p,k}(A)}$.
\end{lemma}

\begin{proof}
Exact sequences of vector spaces split, so Lemma~\ref{lem:2.1}(a) gives the two equalities. Iterating gives the lower bound. For the last claim: if $a_{p,k+1}$ is infinite, both $D_{p,k}$ and $T_{p,k}$ are infinite; if it is finite, adding it to two cardinals that are equal or both infinite preserves this property.
\end{proof}

\begin{lemma}\label{lem:4.3}
Let $A$ be a group and $p$ a prime.
\begin{enumerate}[label=\textup{(\alph*)}]
\item If $a_{p,k}(A)\ne 0$ for infinitely many $k$, then $D_{p,k}(A)$ and $T_{p,k}(A)$ are infinite for every $k$; in particular $s_p(A)$ and $q_p(A)$ are infinite.
\item If $a_{p,k}(A)=0$ for all $k>N$, then for every $k\ge N$
\[
(p^kA)[p]=\Div(A)[p],\qquad A[p^k]+pA=tA+pA,
\]
so $D_{p,k}(A)=c_p(A)$ and $T_{p,k}(A)=b_p(A)$. Hence $s_p(A)=c_p(A)$ and $q_p(A)=b_p(A)$ as cardinals.
\item If $s_p(A)$ or $q_p(A)$ is finite, then $a_{p,k}(A)=0$ for all sufficiently large $k$.
\end{enumerate}
No algebraic compactness is assumed.
\end{lemma}

\begin{proof}
(a) follows from the lower bound in Lemma~\ref{lem:4.2}, and (c) is its contrapositive.

(b) For $k\ge N$, $a_{p,k+1}=0$ means $(p^kA)[p]=(p^{k+1}A)[p]$. Let $T$ be the $p$-primary component of $tA$. If $x=p^ky$ and $px=0$, then $p^{k+1}y=0$, so $y\in T$; hence $(p^kA)[p]=(p^kT)[p]$ for all $k$. Put $B=p^NT$. For every $m$, $B[p]=(p^NA)[p]=(p^{N+m}A)[p]=(p^{N+m}T)[p]\subseteq p^mB$. A $p$-group $B$ with $B[p]\subseteq\bigcap_mp^mB$ is divisible: if $x\in B$ has order $p^j$ with $j\ge 2$, then $p^{j-1}x\in B[p]\subseteq p^jB$, say $p^{j-1}x=p^jz$, so $x-pz$ has order at most $p^{j-1}$; by induction on $j$, $x\in pB$. Hence $B\subseteq\Div(A)$ and $(p^kA)[p]=(p^NA)[p]=B[p]\subseteq\Div(A)[p]$ for $k\ge N$. The reverse inclusion always holds.

By Lemma~\ref{lem:2.1}(b), $L_{k+1}/L_k\cong(p^kA)[p]/(p^{k+1}A)[p]=0$ for $k\ge N$, so $L_k=L_N$ for all $k\ge N$, and Lemma~\ref{lem:2.1}(c) gives $tA+pA=L_N$. Therefore $b_p(A)=\dimp A/L_N=T_{p,N}(A)$, and $T_{p,k}=T_{p,N}$ for $k\ge N$ by Lemma~\ref{lem:4.2}. The statements on $s_p,q_p$ follow since $D_{p,k}$ and $T_{p,k}$ are nonincreasing.
\end{proof}

\subsection{The criteria}\label{sec:4.2}

\begin{theorem}\label{thm:4.4}
For an infinite abelian group $A$ the following are equivalent.
\begin{enumerate}[label=\textup{(\roman*)},topsep=5pt,itemsep=3pt,parsep=0pt]
\item $A$ is pseudofinite.
\item For every parameter-free pp-definable subgroup $H\le A^r$ and every $M\in M_t(\Z)$ acting coordinatewise on $H^t$, the groups $\ker(M|_{H^t})$ and $\coker(M|_{H^t})$ are both infinite, or both finite of the same order.
\item For every prime $p$ and every $k\ge 0$, $\tr{D_{p,k}(A)}=\tr{T_{p,k}(A)}$; that is, the kernel $(p^kA)[p]$ and the cokernel $p^kA/p^{k+1}A$ of $\mu_{p,k}$ are both infinite or both finite of the same order.
\item[\textup{(iii$'$)}] For every prime $p$ there is $k_p$ such that $\tr{D_{p,k}(A)}=\tr{T_{p,k}(A)}$ for all $k\ge k_p$.
\item $\tr{s_p(A)}=\tr{q_p(A)}$, i.e.\ $\beta_p(A)=\gamma_p(A)$, for every prime $p$.
\item For every prime $p$, either $a_{p,k}(A)\ne 0$ for infinitely many $k$, or $\tr{b_p(A)}=\tr{c_p(A)}$.
\end{enumerate}
\end{theorem}

\begin{proof}
(i)$\Rightarrow$(ii). Fix $H$, given by a pp-formula $\varphi(\bar x)$, and $M$. For $m\ge 1$ let $\sigma_m$ be the sentence ``$\ker(M|_{H^t})$ has at least $m$ elements if and only if $\coker(M|_{H^t})$ has at least $m$ elements''. It is first-order: the kernel is defined by $\varphi$ and linear equations, and ``the cokernel has at least $m$ elements'' says that there are $\bar y_1,\dots,\bar y_m\in H^t$ with $\bar y_i-\bar y_j\notin M(H^t)$ for $i\ne j$. In every finite abelian group $X$, $\varphi(X)^t$ is finite and Lemma~\ref{lem:4.1} applies to $M$, so $\sigma_m$ holds. If $A\models\neg\sigma_m$, then $\neg\sigma_m$ together with the axioms of abelian groups is a sentence true in $A$ with no finite model, contradicting (i). Thus $A\models\sigma_m$ for all $m$, which is (ii).

(ii)$\Rightarrow$(iii). Take $H=p^kA$, defined by $\exists y\,(x=p^ky)$, $t=1$ and $M=(p)$. Then $\ker(M|_H)=(p^kA)[p]$ and $\coker(M|_H)=p^kA/p^{k+1}A$.

(iii)$\Leftrightarrow$(iii$'$). One direction is trivial; the other follows from the last statement of Lemma~\ref{lem:4.2} by downward induction on $k$.

(iii)$\Rightarrow$(iv). If $s_p(A)$ is finite, then $D_{p,k}=s_p$ for large $k$, and (iii) gives $T_{p,k}=D_{p,k}$ for these $k$, so $q_p=s_p$. If $s_p$ is infinite, every $D_{p,k}$ is infinite, hence so is every $T_{p,k}$, and $q_p$ is infinite.

(iv)$\Rightarrow$(iii$'$). If $s_p=q_p=d<\aleph_0$, both nonincreasing sequences are eventually equal to $d$. If both are infinite, all $D_{p,k}$ and $T_{p,k}$ are infinite.

(iv)$\Leftrightarrow$(v). If $a_{p,k}(A)\ne 0$ for infinitely many $k$, both $s_p$ and $q_p$ are infinite by Lemma~\ref{lem:4.3}(a), and (v) holds at $p$. Otherwise Lemma~\ref{lem:4.3}(b) gives $s_p=c_p$ and $q_p=b_p$, so $\tr{s_p}=\tr{q_p}$ if and only if $\tr{b_p}=\tr{c_p}$.

(iv)$\Rightarrow$(i). We prove this implication by an explicit construction of finite abelian groups using $\lambda$--$L$ tables and Szmielew's theorem, following \cite[Theorem~5]{Zh26}. The complete proof is given in Section~\ref{sec:13.1}.
\end{proof}

\begin{remark}\label{rem:4.5}
(1) Conditions (ii)--(v) are algebraic: they involve only kernels and cokernels of definable linear maps, or the classical invariants of $A$, and no ultraproducts or saturated extensions. Examples~\ref{ex:4.10} and~\ref{ex:14.7} show that $\tr{\cdot}$ cannot be omitted, since a pseudofinite theory has models of every infinite cardinality.

(2) The invariant $\rho(A)$ does not occur in Theorem~\ref{thm:4.4}. As Example~\ref{ex:14.6} shows, pseudofiniteness does not depend on the number of copies of $\Q$. The invariant $\rho(A)$ enters the isomorphism criterion of Theorem~\ref{thm:12.1}.

(3) For algebraically compact $A$ the cardinals in (v) are the Kaplansky invariants in \eqref{eq:2.6}, so pseudofiniteness can be read off from the decomposition. For Szmielew groups, condition (v) is \cite[Theorem~3.17(3)]{CG26}; Lemma~\ref{lem:4.3} shows that it holds without change for the actual invariants of an arbitrary group.
\end{remark}

\begin{corollary}\label{cor:4.6}
Let $A$ be an infinite abelian group.
\begin{enumerate}[label=\textup{(\alph*)}]
\item If $A$ is torsion-free, then $A$ is pseudofinite if and only if $A$ is divisible, i.e.\ $A\cong\Q^{(\kappa)}$.
\item If $A$ is torsion, then $A$ is pseudofinite if and only if, for every prime $p$, either $a_{p,k}(A)\ne 0$ for infinitely many $k$, or $c_p(A)=0$.
\end{enumerate}
\end{corollary}

\begin{proof}
(a) Here $a_{p,k}=0$, $c_p=0$ and $b_p=\dimp A/pA$. By (v), $A$ is pseudofinite if and only if $A=pA$ for every $p$. (b) Here $tA=A$, so $b_p=0$, and (v) reads as stated.
\end{proof}

For instance $\Pruf{p}\oplus\bigoplus_kC_{p^k}$ is pseudofinite, while $\Pruf{p}\oplus C_p^{(\kappa)}$ is not, for any $\kappa$.

\begin{remark}\label{rem:4.7}
By Corollary~\ref{cor:4.6}(b), \emph{every infinite reduced torsion group is pseudofinite}, since then $c_p(A)=0$ for all $p$. Hence a classification of all pseudofinite groups up to isomorphism would contain a classification of all reduced $p$-groups. Ulm's theorem gives such a classification for countable reduced $p$-groups, but no comparable system of invariants is known for uncountable ones \cite{Fu15}. This is why Theorem~\ref{thm:4.4} classifies pseudofinite groups up to elementary equivalence, while the isomorphism classification of Theorem~\ref{thm:12.1} is restricted to the class $\cK$ of ultraproducts.
\end{remark}

\subsection{Sharpness: counterexamples}\label{sec:4.3}

Each of the following examples shows that a natural weakening or strengthening of one of the conditions in Theorem~\ref{thm:4.4} fails. Not every weakening fails: condition (iii) may be restricted to the layers $k\ge k_p$, as in (iii$'$).

\begin{example}\label{ex:4.8}
For $\Z$ and $\Zloc$: $D_{p,0}=0$ and $T_{p,0}=1$. For $\Pruf{p}$: $D_{p,0}=1$ and $T_{p,0}=0$. For $\Z_p$: $D_{p,0}=0$ and $T_{p,0}=1$. None of these groups is pseudofinite. In terms of (v): $a_{p,k}=0$ for all $k$, while $(b_p,c_p)=(1,0)$ for $\Z$, $\Zloc$ and $\Z_p$, and $(b_p,c_p)=(0,1)$ for $\Pruf{p}$.
\end{example}

\begin{example}\label{ex:4.9}
Let $A=C_p^{(\aleph_0)}\oplus\Pruf{p}$. At $k=0$ the kernel $A[p]$ and the cokernel $A/pA\cong C_p^{(\aleph_0)}$ are both infinite. At $k=1$, $pA=\Pruf{p}$, so $D_{p,1}=1$ and $T_{p,1}=0$. Hence $A$ is not pseudofinite: the balance of $A[p]$ and $A/pA$ alone does not suffice in (iii). In (v), $a_{p,1}(A)=\aleph_0$ is infinite but it is the only nonzero Ulm invariant, and $b_p=0\ne 1=c_p$. Thus ``infinitely many nonzero $a_{p,k}$'' cannot be replaced by ``some infinite $a_{p,k}$''.
\end{example}

\begin{example}\label{ex:4.10}
Let $A=\Pruf{p}^{(\aleph_0)}\oplus\Zloc^{(\cont)}$. Multiplication by $p$ is surjective on each Pr\"ufer summand and injective on each copy of $\Zloc$ with cokernel $\Fp$; the same holds on $p^kA$. Hence for every $k\ge 0$
\[
(p^kA)[p]\cong C_p^{(\aleph_0)},\qquad p^kA/p^{k+1}A\cong C_p^{(\cont)}.
\]
At primes $q\ne p$ all layers vanish. By Theorem~\ref{thm:4.4}(iii), $A$ is pseudofinite, although kernel and cokernel of $\mu_{p,k}$ have different cardinalities and are not isomorphic. In (v), $b_p(A)=\cont$ and $c_p(A)=\aleph_0$. So in (ii)--(v) equality of the values $\tr{\cdot}$ cannot be replaced by equality of cardinals, and balance cannot be replaced by isomorphism. For groups in $\cK$, Theorem~\ref{thm:11.2} gives an isomorphism. The same example shows how the Szmielew invariants of \cite{CG26} are to be read; see Remark~\ref{rem:15.1}.
\end{example}

\begin{example}\label{ex:4.11}
Let $V=C_p^{(\aleph_0)}$ with basis $e_1,e_2,\dots$, and let $\sigma(e_i)=e_{i+1}$. Then $\sigma$ is injective and $\coker\sigma\cong C_p$, so $|\ker\sigma|=1\ne p=|\coker\sigma|$. Since $V$ is infinite of bounded exponent, it is pseudofinite by Corollary~\ref{cor:4.6}(b). Similarly, the shift on $\Q^{(\aleph_0)}$ has trivial kernel and infinite cokernel. Thus (ii) cannot be extended to arbitrary endomorphisms.
\end{example}

\begin{example}\label{ex:4.12}
Let $A=\bigl(\bigoplus_{k\ge 1}C_{p^k}\bigr)\oplus\Zloc$. It is countable and reduced, so $c_p(A)=0$, while $b_p(A)=\dimp\Zloc/p\Zloc=1$. Since $a_{p,k}(A)=1$ for every $k$, $A$ is pseudofinite by (v). Thus $\tr{b_p}=\tr{c_p}$ is not necessary. Example~\ref{ex:14.4} gives an algebraically compact example, $\prod_kC_{p^k}$, with $b_p=\cont$ and $c_p=0$.
\end{example}

\begin{example}\label{ex:4.13}
For $r\ge 1$ let $G_r=\prod_{n\to\cU}C_{p^n}^{(r)}$. For each fixed $k$ and $n>k$ both $(p^kC_{p^n}^{(r)})[p]$ and $p^kC_{p^n}^{(r)}/p^{k+1}C_{p^n}^{(r)}$ have dimension $r$, so $D_{p,k}(G_r)=T_{p,k}(G_r)=r$ by Proposition~\ref{prop:5.3}, and $\beta_p(G_r)=\gamma_p(G_r)=r$. The group $G_r$ is pseudofinite by \L o\'s's theorem. Thus the requirement $\beta_p=\gamma_p=\omega$ for nonzero values in \cite[Theorem~4.2(2),(3), Corollary~4.3]{PS19} does not hold in general. By Theorem~\ref{thm:12.1}, $G_r\cong\Z_p^{\,r}\oplus\Pruf{p}^{(r)}\oplus\Q^{(\cont)}$.
\end{example}

\section{Ultraproducts of finite-dimensional spaces}\label{sec:5}

\begin{lemma}\label{lem:5.1}
Let $V_n$ be finite-dimensional $\Fp$-spaces and $V=\prod_{n\to\cU}V_n$. If $\{n:\dim V_n=r\}\in\cU$ for some $r\in\N_0$, then $\dim V=r$; otherwise $\{n:\dim V_n\ge r\}\in\cU$ for every $r$ and $\dimp V=\cont$. In particular $\dimp V\in\N_0\cup\{\cont\}$.
\end{lemma}

\begin{proof}
This is a special case of the theorem of Frayne--Morel--Scott and Keisler on ultraproducts of finite sets \cite{FMS62,Kei67}; we include the short argument. The first case is clear. Otherwise choose $t(n)\le\dim V_n$ with $t(n)\to_{\cU}\infty$ and independent $e_{n,1},\dots,e_{n,t(n)}$. To $\eta\in 2^{\N}$ associate the class of $\bigl(\sum_{j\le t(n)}\eta(j)e_{n,j}\bigr)_n$. If $\eta(j)\ne\nu(j)$, the representatives differ on the $\cU$-large set $\{n:t(n)\ge j\}$. Hence $|V|\ge\cont$; and $|V|\le|\prod_nV_n|\le\cont$. An infinite vector space over a finite field has dimension equal to its cardinality.
\end{proof}

\begin{lemma}\label{lem:5.2}
If every $F_n$ is finite and $G=\prod_{n\to\cU}F_n$ is infinite, then $|G|=\cont$.
\end{lemma}

\begin{proof}
For every $r$, $\{n:|F_n|\ge r\}\in\cU$, since otherwise $G$ would be finite. Choose $t(n)\to_{\cU}\infty$ with $2^{t(n)}\le|F_n|$ and encode binary strings of length $t(n)$ by distinct elements of $F_n$; as above this injects $2^{\N}$ into $G$. The reverse inequality is clear.
\end{proof}

For a row $(r_n)$ in $\N_0$ we write $\ulim_{\cU}r_n$ for the finite value attained on a $\cU$-large set, if there is one, and $\cont$ otherwise. By Lemma~\ref{lem:5.1} this is the dimension of an ultraproduct of spaces of dimensions $r_n$; it is a cardinal computation, not an ordinary limit.

\begin{proposition}\label{prop:5.3}
Let $G=\prod_{n\to\cU}F_n$ with finite abelian $F_n$, $p$ a prime and $k\ge 1$. Then
\[
a_{p,k}(G)=\ulim_{\cU}\lambda_{p,k}(F_n),\qquad D_{p,k-1}(G)=T_{p,k-1}(G)=\ulim_{\cU}L_{p,k}(F_n),
\]
and $(p^kG)[p]\cong p^kG/p^{k+1}G$ for every $k\ge 0$.
\end{proposition}

\begin{proof}
Since $(p^kX)[p]$ and $p^kX$ are uniformly pp-definable, \L o\'s's theorem identifies the groups $(p^kG)[p]$, $p^kG/p^{k+1}G$ and $(p^{k-1}G)[p]/(p^kG)[p]$ with the ultraproducts of the corresponding groups for $F_n$. Lemma~\ref{lem:3.1} computes their dimensions in $F_n$, and Lemma~\ref{lem:5.1} computes the dimensions of the ultraproducts. The isomorphisms \eqref{eq:3.3}, chosen in each factor, induce the last isomorphism.
\end{proof}

\begin{remark}\label{rem:5.4}
The isomorphism $(p^kG)[p]\cong p^kG/p^{k+1}G$ is not canonical; the two spaces are a subgroup and a quotient. For arbitrary pseudofinite groups only the balance $\tr{D_{p,k}}=\tr{T_{p,k}}$ holds, as Example~\ref{ex:4.10} shows.
\end{remark}

\section{A diagonal lemma and the identity \texorpdfstring{$b_p=c_p=s_p=q_p$}{bp=cp=sp=qp}}\label{sec:6}

Proposition~\ref{prop:5.3} determines $s_p(G)$ and $q_p(G)$, but $b_p$ and $c_p$ are defined through $tA$ and $\Div(A)$, which are not given by a single first-order formula. Taking the infimum over $k$ need not commute with taking the ultralimit along $\cU$; a diagonal choice of the index $k$ is needed.

\begin{lemma}\label{lem:6.1}
Let $r_{n,k}\in\N_0$ $(n\ge 1,k\ge 0)$ satisfy $r_{n,k+1}\le r_{n,k}$, let $R_k=\ulim_{\cU}r_{n,k}$ and $d=\inf_kR_k\in\N_0\cup\{\cont\}$. There is $h\colon\N\to\N_0$ with $h(n)\to_{\cU}\infty$ and $\ulim_{\cU}r_{n,h(n)}=d$.
\end{lemma}

\begin{proof}
Suppose $d<\aleph_0$ and choose $k_0$ with $R_k=d$ for $k\ge k_0$. For $j\ge k_0$ let $X_j=\{n\ge j:r_{n,i}=d\text{ for }k_0\le i\le j\}\in\cU$; then $X_{j+1}\subseteq X_j$. Let $h(n)$ be the largest $j\in[k_0,n]$ with $n\in X_j$, and $h(n)=0$ if there is none. Then $h(n)\ge j$ on $X_j$, so $h(n)\to_{\cU}\infty$, and $r_{n,h(n)}=d$ on $X_{k_0}$.

If $d=\cont$, then $R_k=\cont$ for all $k$. Let $X_j=\{n\ge j:r_{n,i}\ge j\text{ for }0\le i\le j\}\in\cU$ and let $h(n)$ be the largest $j\le n$ with $n\in X_j$, or $0$ if there is no such $j$. On $X_j$ we have $r_{n,h(n)}\ge h(n)\ge j$, so $r_{n,h(n)}\to_{\cU}\infty$.
\end{proof}

\begin{remark}\label{rem:6.2}
Lemma~\ref{lem:6.1} is a special case of Eklof's diagonal lemma \cite[Theorem~1.7]{Ek73}. There the function is only required not to be $\cU$-almost everywhere constant; for functions $l\colon\N\to\N$ this is equivalent to $l(n)\to_{\cU}\infty$, because $\{n:l(n)\le K\}$ is a finite union of the sets $\{n:l(n)=j\}$, $j\le K$.
\end{remark}

\begin{corollary}\label{cor:6.3}
Let $G=\prod_{n\to\cU}F_n$, fix $p$, put $r_{n,k}=L_{p,k+1}(F_n)$, and let $h$ be as in Lemma~\ref{lem:6.1}. Let $W_n=(p^{h(n)}F_n)[p]$ and $V_n=p^{h(n)}F_n/p^{h(n)+1}F_n$. Then
\[
\dimp\prod_{n\to\cU}W_n=\dimp\prod_{n\to\cU}V_n=d=\inf_k\dimp(p^kG)[p].
\]
\end{corollary}

\begin{proof}
By Lemma~\ref{lem:3.1}, $\dim W_n=\dim V_n=r_{n,h(n)}$; apply Lemmas~\ref{lem:6.1} and~\ref{lem:5.1}.
\end{proof}

The role of the $L$-table here is that \emph{one} row $L_{p,k+1}(F_n)$ computes both the torsion layer and the quotient layer, so one function $h$ is used for both of them.

\begin{theorem}\label{thm:6.4}
Let $G=\prod_{n\to\cU}F_n$ with finite abelian $F_n$. For every prime $p$,
\[
b_p(G)=c_p(G)=s_p(G)=q_p(G)\in\N_0\cup\{\cont\}.
\]
\end{theorem}

\begin{proof}
By Proposition~\ref{prop:5.3}, $D_{p,k}(G)=T_{p,k}(G)\in\N_0\cup\{\cont\}$ for every $k$, so $s_p(G)=q_p(G)=d\in\N_0\cup\{\cont\}$.

\emph{Step 1: $c_p(G)=d$.} Let $W=\prod_{n\to\cU}W_n\le G[p]$ with $W_n$ as in Corollary~\ref{cor:6.3}. For each $k$, $h(n)\ge k$ on a $\cU$-large set, so $W\subseteq(p^kG)[p]$. For $x\in W$ the countable system $py_1=x,\ py_2=y_1,\ py_3=y_2,\dots$ is finitely solvable, hence solvable since $G$ is $\aleph_1$-saturated; so $x\in\Div(G)$. Thus $W\subseteq\Div(G)[p]$ and $c_p(G)\ge d$. Conversely $c_p(G)\le s_p(G)=d$ by Lemma~\ref{lem:2.1}.

\emph{Step 2: $b_p(G)=d$.} Let $V=\prod_{n\to\cU}V_n$. Multiplication by $p^{h(n)}$ induces a surjection $\pi_n\colon F_n/pF_n\to V_n$; choose linear sections $\sigma_n\colon V_n\to F_n/pF_n$. Their ultraproduct is an injection $\sigma\colon V\to G/pG$. We claim that $V\to G/pG\to G/(tG+pG)$ is injective. Let $v=[v_n]$ map to $0$ and let $x_n\in F_n$ represent $\sigma_n(v_n)$. Then $x=[x_n]=t+py$ with $t\in tG$; choose $m=p^rq\ge 1$ with $mt=0$ and $p\nmid q$. Then $p^rqx=p^{r+1}qy$. On the $\cU$-large set where $p^rqx_n=p^{r+1}qy_n$ and $h(n)\ge r$, multiplying by $p^{h(n)-r}$ gives $p^{h(n)}qx_n\in p^{h(n)+1}F_n$. As $q$ is invertible on $V_n$, $v_n=\pi_n\sigma_n(v_n)=0$ there; so $v=0$. Hence $b_p(G)\ge\dim V=d$, and $b_p(G)\le q_p(G)=d$ by Lemma~\ref{lem:2.1}.
\end{proof}

\begin{remark}\label{rem:6.5}
For ultraproducts of \emph{arbitrary} abelian groups modulo a nonprincipal ultrafilter on a countable index set the equalities $b_p=q_p$ and $c_p=s_p$ follow from Eklof's results: such an ultraproduct is an ultrapower with respect to an $\omega$-incomplete ultrafilter \cite[Abstract, Corollary~3.2]{Ek73}, and for these ultrapowers the $p$-adic and Pr\"ufer multiplicities are the limits of $T_{p,k}$ and $D_{p,k}$ \cite[Lemma~2.2]{Ek73}. Step~1 uses the same canonical embedding as \cite[Lemma~2.2(ii)]{Ek73}, and Step~2 is the same construction as in the proof of \cite[Theorem~3.1]{Ek73}. What is specific to finite factors is the equality $s_p=q_p$, which comes from the finite balance \eqref{eq:3.3}; it connects the equalities $b_p=q_p$ and $c_p=s_p$ and gives $b_p=c_p$, i.e.\ the multiplicity of $\Pruf{p}$ equals that of $\Z_p$. The identity $b_p=c_p=s_p=q_p$ therefore follows from \cite{Ek73} together with Lemma~\ref{lem:3.1}; the proof above is self-contained and uses one function $h$ for both $b_p$ and $c_p$.
\end{remark}

\section{The invariant \texorpdfstring{$\rho$}{rho} and the necessary conditions}\label{sec:7}

\begin{lemma}\label{lem:7.1}
Let $G=\prod_{n\to\cU}F_n$ with finite abelian $F_n$. If $G$ has bounded exponent then $\rho(G)=0$; otherwise $\rho(G)=\cont$.
\end{lemma}

\begin{proof}
A nonzero divisible group has unbounded exponent, so the bounded case is clear. Suppose $G$ is unbounded and let $e_n=\exp F_n$. For every $M$, $\{n:e_n>M\}\in\cU$, since otherwise $M!\,G=0$. Choose $g_n\in F_n$ of order $e_n$. Let $r_n$ be the largest positive integer such that $r_n!\,r_n^2\le e_n$. Then $r_n\to_{\cU}\infty$. Put $m_n=r_n!$ and $S_n=\{jm_ng_n:0\le j<r_n\}$, $S=\prod_{n\to\cU}S_n$. For each $q\ge 1$, $q\mid m_n$ on a $\cU$-large set, so $S\subseteq\bigcap_qqG=\Div(G)$ by \eqref{eq:2.5}. For $0\le j\ne j'<r_n$, the order of $(j-j')m_ng_n$ is at least $e_n/(|j-j'|m_n)>e_n/(r_nm_n)\ge r_n$; so distinct elements of $S$ have differences of infinite order, and $S$ injects into $\Div(G)/(\Div(G)\cap tG)$. The argument of Lemma~\ref{lem:5.2} gives $|S|=\cont$. Since $|G|\le\cont$, we obtain $\rho(G)=\cont$.
\end{proof}

\begin{remark}\label{rem:7.2}
For ultrapowers $\rho$ is computed in \cite[Lemma~2.2(iii)]{Ek73} as $\lim_n\operatorname{rank}(n!A)$ and in \cite[Theorem~4]{Iv92}. The role of Lemma~\ref{lem:7.1} is to give the value $\rho(G)=\cont$ for finite factors: the mere existence of an element of infinite order would not give it.
\end{remark}

\begin{definition}\label{def:7.3}
We consider the following conditions on an infinite group $A$:
\begin{enumerate}[label=\textup{(K\arabic*)},topsep=5pt,itemsep=3pt,parsep=0pt]
\item $A$ is algebraically compact;
\item $a_{p,k}(A),b_p(A),c_p(A)\in\N_0\cup\{\cont\}$ for all $p$ and $k\ge 1$;
\item $b_p(A)=c_p(A)=s_p(A)=q_p(A)$ for all $p$;
\item $\rho(A)=0$ if $A$ has bounded exponent, and $\rho(A)=\cont$ otherwise.
\end{enumerate}
\end{definition}

\begin{proposition}\label{prop:7.4}
Every $G\in\cK$ satisfies \textup{(K1)--(K4)}; moreover $G$ is pseudofinite, $\aleph_1$-saturated, of cardinality $\cont$, and $\rho(G)\in\{0,\cont\}$.
\end{proposition}

\begin{proof}
$G$ is $\aleph_1$-saturated \cite[Theorem~6.1.1]{CK90}, hence algebraically compact, and pseudofinite by \L o\'s's theorem; $|G|=\cont$ by Lemma~\ref{lem:5.2}. (K2) for $a_{p,k}$ follows from Proposition~\ref{prop:5.3}; (K3) and (K2) for $b_p,c_p$ from Theorem~\ref{thm:6.4}; (K4) from Lemma~\ref{lem:7.1}.
\end{proof}

\section{Admissible systems}\label{sec:8}

\begin{definition}\label{def:8.1}
Let $\rho\in\{0,\cont\}$, $d=(d_p)_p$ and $a=(a_{p,k})_{p,k\ge 1}$ with $d_p,a_{p,k}\in\N_0\cup\{\cont\}$. The system $\cD=(\rho,d,a)$ is \emph{admissible} if
\begin{enumerate}[label=\textup{(D\arabic*)}]
\item if $d_p<\aleph_0$, then $a_{p,k}=0$ for all sufficiently large $k$;
\item if $\rho=0$, then $d_p=0$ for all $p$ and $a_{p,k}\ne 0$ for only finitely many pairs $(p,k)$;
\item if $\rho=0$, then $a_{p,k}=\cont$ for at least one pair $(p,k)$.
\end{enumerate}
Put
\begin{equation}\label{eq:8.1}
M(\cD)=\Q^{(\rho)}\oplus\bigoplus_p\Pruf{p}^{(d_p)}\oplus\prod_p\Bigl(\Zloc^{(d_p)}\oplus\bigoplus_{k\ge 1}C_{p^k}^{(a_{p,k})}\Bigr)^{\wedge}_{p}.
\end{equation}
\end{definition}

By Theorem~\ref{thm:2.2}, $M(\cD)$ is algebraically compact with $a_{p,k}(M(\cD))=a_{p,k}$, $b_p=c_p=d_p$ and $\rho(M(\cD))=\rho$. Condition (D3) only ensures that $M(\cD)$ is infinite.

\begin{proposition}\label{prop:8.2}
Let $G$ be an infinite abelian group of cardinality $\cont$. Then $G\in\cK$ if and only if $G\cong A^\omega/\cU$ for some group $A$ and some nonprincipal ultrafilter $\cU$ on $\omega$, and $b_p(G)=c_p(G)$ for every prime $p$.
\end{proposition}

\begin{proof}
\emph{Only if.} Let $G\in\cK$. Then $b_p(G)=c_p(G)$, since $G$ satisfies (K3) by Proposition~\ref{prop:7.4}, and $G\cong G^\omega/\cU$ for every nonprincipal $\cU$ on $\omega$ by \cite[Corollary~3.2]{Ek73}.

\emph{If.} Let $G\cong A^\omega/\cU$ with $b_p(G)=c_p(G)$ for every $p$. We verify (K1)--(K4); then $G\in\cK$ by Theorem~\ref{thm:12.1}, whose proof does not use this proposition. Since $G$ is infinite, so is $A$.

(K1) $G$ is $\aleph_1$-saturated \cite[Theorem~6.1.1]{CK90}, hence algebraically compact by Section~\ref{sec:2.2}.

(K2) For pp-formulas $\psi\le\varphi$, \L o\'s's theorem gives $\varphi(G)/\psi(G)\cong X^\omega/\cU$ with $X=\varphi(A)/\psi(A)$. If $X$ is finite, this quotient has $|X|$ elements. If $X$ is infinite, injections $\{0,\dots,n-1\}\to X$ induce an injection of $\prod_{n\to\cU}\{0,\dots,n-1\}$ into $X^\omega/\cU$. The domain has cardinality $\cont$ by the proof of Lemma~\ref{lem:5.2}. As $|G|=\cont$, every pp-quotient of $G$ is finite or of cardinality $\cont$. Applied to the quotients defining the Ulm invariants, to $(p^kG)[p]$ and to $p^kG/p^{k+1}G$, this gives $a_{p,k}(G),D_{p,k}(G),T_{p,k}(G)\in\N_0\cup\{\cont\}$, hence $s_p(G),q_p(G)\in\N_0\cup\{\cont\}$. By \cite[Lemma~2.2]{Ek73}, $b_p(G)=q_p(G)$ and $c_p(G)=s_p(G)$; so $b_p(G),c_p(G)\in\N_0\cup\{\cont\}$.

(K3) follows from $b_p=q_p$, $c_p=s_p$ and the hypothesis $b_p(G)=c_p(G)$.

(K4) If $G$ is bounded, $\rho(G)=0$. Otherwise $A$ is unbounded, so for each $n$ we can choose $g_n\in A$ with $(n!\,n^2)!\,g_n\ne 0$. Its order is infinite or greater than $n!\,n^2$. Put $S_n=\{j\,n!\,g_n:0\le j<n\}$ and $S=\prod_{n\to\cU}S_n\subseteq G$. For $0\le j\ne j'<n$ the element $(j-j')\,n!\,g_n$ has infinite order or order greater than $n$. As in the proof of Lemma~\ref{lem:7.1}, $S\subseteq\bigcap_qqG=\Div(G)$ by \eqref{eq:2.5}, distinct elements of $S$ have differences of infinite order, and $|S|=\cont$. Hence $\rho(G)=\cont$.
\end{proof}

\begin{remark}\label{rem:8.3}
Proposition~\ref{prop:8.2} shows that, among ultrapowers over $\omega$ of cardinality $\cont$, the class $\cK$ is characterized by the condition $b_p(G)=c_p(G)$ for every prime $p$. For ultrapowers, Eklof proved $b_p=q_p$ and $c_p=s_p$ \cite[Lemma~2.2]{Ek73}. In Theorem~\ref{thm:6.4}, the balance \eqref{eq:3.3} for finite factors gives the further equality $s_p=q_p$ and hence $b_p=c_p$. The ultrapower $\Z_p^\omega/\cU$ has cardinality $\cont$, $b_p=1$ and $c_p=0$, so it is not in $\cK$. The main results of this paper do not use Proposition~\ref{prop:8.2}.
\end{remark}

\begin{lemma}\label{lem:8.4}
Let $A$ be infinite, of bounded exponent, and satisfy \textup{(K2)}--\textup{(K3)}. Then $b_p=c_p=s_p=q_p=0$ for all $p$, only finitely many $a_{p,k}(A)$ are nonzero, and at least one of them equals $\cont$.
\end{lemma}

\begin{proof}
If $mA=0$, then $\Div(A)=0$, so $c_p=0$ and, by (K3), $b_p=s_p=q_p=0$. Only pairs with $p^k\mid m$ can occur. A bounded group is a direct sum of cyclic groups; if all its finitely many multiplicities were finite, $A$ would be finite. So some $a_{p,k}$ is infinite, hence equal to $\cont$ by (K2).
\end{proof}

\begin{proposition}\label{prop:8.5}
If an infinite group $A$ satisfies \textup{(K1)--(K4)}, then $A\cong M(\cD)$ for the admissible system $\cD=(\rho(A),(b_p(A))_p,(a_{p,k}(A))_{p,k})$.
\end{proposition}

\begin{proof}
By (K1) and Theorem~\ref{thm:2.2}, $A$ has the decomposition \eqref{eq:2.6}, which by (K3) is \eqref{eq:8.1} with $d_p=b_p(A)=c_p(A)$. By (K2) and (K4), $d_p,a_{p,k}\in\N_0\cup\{\cont\}$ and $\rho\in\{0,\cont\}$. If $d_p$ is finite, then $s_p(A)=d_p$ is finite and Lemma~\ref{lem:4.3}(c) gives (D1). If $\rho=0$, then $A$ is bounded by (K4), and Lemma~\ref{lem:8.4} gives (D2) and (D3).
\end{proof}

\section{Explicit finite factors}\label{sec:9}

Enumerate the primes $p_1<p_2<\cdots$. For $\kappa\in\N_0\cup\{\cont\}$ and $m\ge 1$ let $\kappa^{[m]}=\kappa$ if $\kappa<\aleph_0$ and $\kappa^{[m]}=m$ if $\kappa=\cont$.

\begin{definition}\label{def:9.1}
For an admissible $\cD=(\rho,d,a)$ let
\begin{equation}\label{eq:9.1}
F_n(\cD)=\bigoplus_{j=1}^{n}\Bigl(\bigoplus_{k=1}^{n}C_{p_j^k}^{(a^{[n]}_{p_j,k})}\oplus C_{p_j^{\,n+1}}^{(d^{[n]}_{p_j})}\Bigr)\oplus E_n,\qquad
E_n=\begin{cases}0,&\rho=0,\\ C_{p_n^{\,n+1}},&\rho=\cont.\end{cases}
\end{equation}
\end{definition}

At stage $n$ the construction uses the first $n$ primes, the orders $p_j^k$ with $k\le n$, and summands of order $p_j^{n+1}$ with multiplicity $d^{[n]}_{p_j}$; the factor $E_n$ makes the exponent unbounded when $\rho=\cont$ without affecting any fixed row from some point on. This is the construction of \cite[proof of Theorem~5]{Zh26}, adapted to admissible systems; $E_n=C_{p_n}$ could be used equally well.

\begin{lemma}\label{lem:9.2}
Fix $p=p_j$ and $k\ge 1$. For $n>\max\{j,k\}$ we have $\lambda_{p,k}(F_n)=a^{[n]}_{p,k}$. Hence $a_{p,k}(\prod_{n\to\cU}F_n)=a_{p,k}$ for every nonprincipal $\cU$.
\end{lemma}

\begin{proof}
For $n>\max\{j,k\}$ the summands $C_{p_j^{\,n+1}}$ have order $p_j^{n+1}>p_j^k$, and $E_n$ is a $p_n$-group with $p_n\ne p_j$. The only summands of order $p_j^k$ are the $a^{[n]}_{p_j,k}$ copies of $C_{p_j^k}$. Apply Proposition~\ref{prop:5.3}.
\end{proof}

\begin{lemma}\label{lem:9.3}
For $p=p_j$, $k\ge 0$ and all sufficiently large $n$,
\[
L_{p,k+1}(F_n)=d^{[n]}_p+\sum_{s=k+1}^{n}a^{[n]}_{p,s}.
\]
Hence $s_p(G)=q_p(G)=d_p$ for $G=\prod_{n\to\cU}F_n$ and every nonprincipal $\cU$.
\end{lemma}

\begin{proof}
For large $n$ the cyclic $p$-summands of order at least $p^{k+1}$ are those of order $p^s$ with $k+1\le s\le n$ and those of order $p^{n+1}$. If $d_p=\cont$, the right-hand side is at least $n$, so every $L$-row has ultralimit $\cont$. If $d_p<\aleph_0$, (D1) gives $N$ with $a_{p,s}=0$ for $s>N$; for $k\ge N$ the sum vanishes for large $n$ and the row is eventually $d_p$, while for smaller $k$ it is at least $d_p$. Apply Proposition~\ref{prop:5.3}.
\end{proof}

\begin{lemma}\label{lem:9.4}
For $G=\prod_{n\to\cU}F_n$ we have $\rho(G)=\rho$, and $G$ is infinite.
\end{lemma}

\begin{proof}
If $\rho=0$, (D2) gives a common exponent for all $F_n$ with $n$ large, so $G$ is bounded and $\rho(G)=0$ by Lemma~\ref{lem:7.1}; by (D3) some multiplicity grows without bound, so $G$ is infinite. If $\rho=\cont$, $\exp E_n\to\infty$, so $G$ is unbounded, infinite, and $\rho(G)=\cont$.
\end{proof}

\begin{theorem}\label{thm:9.5}
For every admissible $\cD$ and every nonprincipal ultrafilter $\cU$ on $\N$,
\[
\prod_{n\to\cU}F_n(\cD)\cong M(\cD).
\]
\end{theorem}

\begin{proof}
Let $G=\prod_{n\to\cU}F_n$. It is algebraically compact by Proposition~\ref{prop:7.4}. By Lemma~\ref{lem:9.2}, $a_{p,k}(G)=a_{p,k}$; by Lemma~\ref{lem:9.3} and Theorem~\ref{thm:6.4}, $b_p(G)=c_p(G)=s_p(G)=q_p(G)=d_p$; by Lemma~\ref{lem:9.4}, $\rho(G)=\rho$. Thus $G$ and $M(\cD)$ have the same Kaplansky invariants, and Theorem~\ref{thm:2.2} gives $G\cong M(\cD)$. The proof uses only the tails of the rows and the behavior of $\exp F_n$. The exponents are bounded if $\rho=0$ and tend to infinity if $\rho=\cont$. These properties hold along every nonprincipal ultrafilter $\cU$.
\end{proof}

\begin{corollary}\label{cor:9.6}
For admissible $\cD$ and nonprincipal $\cU,\cV$ on $\N$, $\prod_{n\to\cU}F_n(\cD)\cong\prod_{n\to\cV}F_n(\cD)$.
\end{corollary}

The proof of Theorem~\ref{thm:9.5} uses only the eventual behavior of the fixed rows and of the exponents of $F_n(\cD)$. We now describe exactly which sequences of finite groups realize $M(\cD)$ along every nonprincipal ultrafilter. For a sequence $(r_n)$ in $\N_0$ and $\ell\in\N_0\cup\{\cont\}$ we write $r_n\leadsto\ell$ if either $\ell\in\N_0$ and $r_n=\ell$ for all sufficiently large $n$, or $\ell=\cont$ and $r_n\to\infty$.

\begin{lemma}\label{lem:9.7}
Let $(r_n)$ be a sequence in $\N_0$ and $\ell\in\N_0\cup\{\cont\}$. Then $\ulim_{\cU}r_n=\ell$ for every nonprincipal ultrafilter $\cU$ on $\N$ if and only if $r_n\leadsto\ell$.
\end{lemma}

\begin{proof}
If $r_n=\ell$ for all large $n$, the set $\{n:r_n=\ell\}$ is cofinite and belongs to every nonprincipal $\cU$. If $r_n\to\infty$, every set $\{n:r_n=m\}$ is finite, so no finite value is attained on a $\cU$-large set. Conversely, let $\ulim_{\cU}r_n=\ell$ for every nonprincipal $\cU$. If $\ell\in\N_0$ and $X=\{n:r_n\ne\ell\}$ were infinite, a nonprincipal ultrafilter containing $X$ would give a value different from $\ell$. If $\ell=\cont$ and $r_n\not\to\infty$, some value $m$ is attained on an infinite set $X$, and a nonprincipal ultrafilter containing $X$ gives the value $m$.
\end{proof}

\begin{proposition}\label{prop:9.8}
Let $\cD=(\rho,d,a)$ be admissible and let $(H_n)_{n\ge 1}$ be finite abelian groups. The following are equivalent.
\begin{enumerate}[label=\textup{(\alph*)}]
\item $\prod_{n\to\cU}H_n\cong M(\cD)$ for every nonprincipal ultrafilter $\cU$ on $\N$.
\item The tables of $(H_n)$ satisfy:
\begin{enumerate}[label=\textup{(R\arabic*)},leftmargin=3em]
\item $\lambda_{p,k}(H_n)\leadsto a_{p,k}$ for every prime $p$ and every $k\ge 1$;
\item for every prime $p$ and every $k\ge 1$ there is $\ell_{p,k}\in\N_0\cup\{\cont\}$ with $L_{p,k}(H_n)\leadsto\ell_{p,k}$, and $\inf_k\ell_{p,k}=d_p$;
\item the sequence $\exp H_n$ is bounded if $\rho=0$, and $\exp H_n\to\infty$ if $\rho=\cont$.
\end{enumerate}
\end{enumerate}
\end{proposition}

\begin{proof}
(b)$\Rightarrow$(a). Fix $\cU$ and put $G=\prod_{n\to\cU}H_n$. If $\rho=\cont$, then by (R3) the set $\{n:MH_n=0\}\subseteq\{n:\exp H_n\le M\}$ is finite for every $M\ge 1$, so $G$ has unbounded exponent. If $\rho=0$, then by (D3) and (R1) some row $\lambda_{p,k}(H_n)$ tends to infinity, so $|H_n|\to\infty$. In both cases $G$ is infinite, so $G\in\cK$ and $G$ is algebraically compact by Proposition~\ref{prop:7.4}. By Proposition~\ref{prop:5.3}, Lemma~\ref{lem:9.7} and (R1), $a_{p,k}(G)=a_{p,k}$. By Proposition~\ref{prop:5.3}, Lemma~\ref{lem:9.7} and (R2), $D_{p,k-1}(G)=T_{p,k-1}(G)=\ell_{p,k}$ for every $k\ge 1$, so $s_p(G)=q_p(G)=d_p$, and Theorem~\ref{thm:6.4} gives $b_p(G)=c_p(G)=d_p$. If $\rho=0$, let $B$ be an integer bound for $\exp H_n$ given by (R3). Then $M=B!$ satisfies $MH_n=0$ for all $n$, so $G$ is bounded and $\rho(G)=0$. If $\rho=\cont$, $G$ is unbounded and $\rho(G)=\cont$ by Lemma~\ref{lem:7.1}. Theorem~\ref{thm:2.2} gives $G\cong M(\cD)$.

(a)$\Rightarrow$(b). By Theorem~\ref{thm:9.5}, $M(\cD)$ is isomorphic to an ultraproduct of the groups $F_n(\cD)$, so $D_{p,k-1}(M(\cD))\in\N_0\cup\{\cont\}$ for every $k\ge 1$ by Proposition~\ref{prop:5.3}, and $s_p(M(\cD))=d_p$ by Lemma~\ref{lem:9.3}. Put $\ell_{p,k}=D_{p,k-1}(M(\cD))$. By (a) and Proposition~\ref{prop:5.3},
\[
\ulim_{\cU}\lambda_{p,k}(H_n)=a_{p,k},\qquad \ulim_{\cU}L_{p,k}(H_n)=\ell_{p,k}
\]
for every nonprincipal $\cU$, and Lemma~\ref{lem:9.7} gives (R1) and the first part of (R2); moreover $\inf_k\ell_{p,k}=s_p(M(\cD))=d_p$. For (R3), let first $\rho=0$. Then $M(\cD)$ is bounded. If $\exp H_n$ were unbounded, we could choose an infinite set $X\subseteq\N$ along which $\exp H_n\to\infty$ and a nonprincipal ultrafilter $\cU$ containing $X$; then $\{n\in X:MH_n=0\}$ would be finite for every $M\ge 1$, so $\prod_{n\to\cU}H_n$ would be unbounded, a contradiction. Now let $\rho=\cont$. Then $\prod_{n\to\cU}H_n$ is unbounded for every nonprincipal $\cU$, so for every $M\ge 1$ the set $\{n:M!\,H_n=0\}$ belongs to no nonprincipal ultrafilter and is therefore finite. Since $\exp H_n\le M$ implies $M!\,H_n=0$, we get $\exp H_n\to\infty$.
\end{proof}

\begin{corollary}\label{cor:9.9}
Let $\cD=(\rho,d,a)$ be admissible. Let $(P_n)_{n\ge 1}$ be finite sets of primes such that every prime belongs to all but finitely many $P_n$, let $h,t\colon\N\to\N$ satisfy $h(n)\to\infty$ and $t(n)\to\infty$, let $(q_n)$ be primes with $q_n\to\infty$, and let $e_n\in\N$. Put
\[
H_n=\bigoplus_{p\in P_n}\Bigl(\bigoplus_{k=1}^{h(n)}C_{p^k}^{(a^{[t(n)]}_{p,k})}\oplus C_{p^{\,h(n)+1}}^{(d^{[t(n)]}_p)}\Bigr)\oplus E_n,\qquad
E_n=\begin{cases}0,&\rho=0,\\ C_{q_n^{e_n}},&\rho=\cont.\end{cases}
\]
Then $\prod_{n\to\cU}H_n\cong M(\cD)$ for every nonprincipal ultrafilter $\cU$ on $\N$. The groups $F_n(\cD)$ of \eqref{eq:9.1} are the case $P_n=\{p_1,\dots,p_n\}$, $h(n)=t(n)=n$, $q_n=p_n$, $e_n=n+1$.
\end{corollary}

\begin{proof}
We verify (R1)--(R3) of Proposition~\ref{prop:9.8}. Fix $p$ and $k\ge 1$. For all sufficiently large $n$ we have $p\in P_n$, $h(n)\ge k$ and $q_n\ne p$. For such $n$ each summand $C_{p^{\,h(n)+1}}$, if present, has order $p^{h(n)+1}>p^k$, so $\lambda_{p,k}(H_n)=a^{[t(n)]}_{p,k}$, which gives (R1) because $t(n)\to\infty$. For the same $n$,
\[
L_{p,k}(H_n)=d^{[t(n)]}_p+\sum_{s=k}^{h(n)}a^{[t(n)]}_{p,s}.
\]
If $d_p=\cont$, this is at least $t(n)$, so $L_{p,k}(H_n)\leadsto\cont$ for every $k$. If $d_p<\aleph_0$, (D1) gives $N$ with $a_{p,s}=0$ for $s>N$, and for large $n$ the row equals $d_p+\sum_{s=k}^{N}a^{[t(n)]}_{p,s}$; it is eventually constant if $a_{p,s}$ is finite for all $k\le s\le N$, tends to infinity otherwise, and is eventually equal to $d_p$ for $k>N$. This is (R2). If $\rho=0$, then by (D2) all $d_p$ vanish and only finitely many $a_{p,k}$ are nonzero, so all $H_n$ have exponent dividing $\lcm\{p^k:a_{p,k}\ne 0\}$. If $\rho=\cont$, then $\exp H_n\ge q_n\to\infty$. This is (R3).
\end{proof}

\begin{remark}\label{rem:9.10}
(1) Condition (R3) cannot be omitted, because the invariant $\rho$ is not determined by any fixed row: for each fixed pair $(p,k)$ the $\lambda$- and $L$-entries of $C_p^{(n)}$ and $C_p^{(n)}\oplus C_{p_n^{\,n+1}}$ eventually agree, but their ultraproducts are $C_p^{(\cont)}$ and $C_p^{(\cont)}\oplus\Q^{(\cont)}$, respectively. Compare Example~\ref{ex:14.3}.

(2) Corollary~\ref{cor:9.9} shows that the realization does not depend on the enumeration of the primes, on the function $h$ or on the rate of growth of the multiplicities.

(3) The advantage of \eqref{eq:9.1} is that it is explicit and depends on $\cD$ alone. It is an explicit mathematical description, not an algorithm, when $\cD$ is given as an arbitrary infinite table; an algorithmic realization would require an effective presentation of the admissible system.
\end{remark}

\section{Saturation}\label{sec:10}

\begin{lemma}\label{lem:10.1}
Let $\theta$ be an uncountable cardinal, $A$ a $\theta$-saturated group and $p$ a prime.
\begin{enumerate}[label=\textup{(\alph*)}]
\item If $\psi\le\varphi$ are pp-formulas and $\varphi(A)/\psi(A)$ is infinite, then $|\varphi(A)/\psi(A)|\ge\theta$. In particular an infinite $a_{p,k}(A)$ is at least $\theta$.
\item If $s_p(A)$ is finite, then $c_p(A)=s_p(A)$; if it is infinite, then $c_p(A)\ge\theta$.
\item If $q_p(A)$ is finite, then $b_p(A)=q_p(A)$; if it is infinite, then $b_p(A)\ge\theta$.
\item If $A$ has unbounded exponent, then $\rho(A)\ge\theta$.
\end{enumerate}
No regularity of $\theta$ is assumed.
\end{lemma}

\begin{proof}
$A$ is $\aleph_1$-saturated, hence algebraically compact, so \eqref{eq:2.5} holds. In (a)--(d) we choose elements by recursion on $\alpha<\theta$. At stage $\alpha$ let $C$ be the subgroup generated by the elements already chosen. In (a) these elements represent the cosets already obtained. Then $|C|\le\max(\aleph_0,|\alpha|)<\theta$, also when $\theta$ is singular, so every type over $C$ is realized in $A$.

(a) The type $\{\varphi(x)\}\cup\{\neg\psi(x-c):c\in C\}$ is finitely satisfiable, because an infinite quotient is not covered by finitely many cosets. A realization lies in a coset of $\psi(A)$ in $\varphi(A)$ not met by $C$. After $\theta$ steps we have $\theta$ distinct cosets. For $a_{p,k}$ take $\varphi(x)=(px=0\wedge p^{k-1}\mid x)$ and $\psi(x)=(px=0\wedge p^k\mid x)$.

(b) If $s_p(A)$ is finite, Lemma~\ref{lem:4.3}(c) shows that $a_{p,k}(A)=0$ for large $k$, and Lemma~\ref{lem:4.3}(b) gives $c_p(A)=s_p(A)$. If $s_p(A)$ is infinite, every $(p^kA)[p]$ is infinite, so the type
\[
\{px=0\}\cup\{\exists y\,(p^ky=x):k\ge 0\}\cup\{x\ne c:c\in C\}
\]
is finitely satisfiable: a finite part mentions finitely many $k\le K$ and finitely many $c$, and the infinite group $(p^KA)[p]$ is not covered by finitely many points. A realization $x$ lies in $\bigcap_k(p^kA)[p]=\Div(A)[p]$ and outside $C$; since $C$ contains the $\Fp$-span of the earlier choices, the chosen elements are linearly independent. Hence $c_p(A)\ge\theta$.

(c) If $q_p(A)$ is finite, Lemma~\ref{lem:4.3}(c),(b) gives $b_p(A)=q_p(A)$. If it is infinite, every $A/L_k$ with $L_k=A[p^k]+pA$ is infinite by Lemma~\ref{lem:2.1}(b). The type $\{x-c\notin L_k:k\ge 0,\ c\in C\}$ is finitely satisfiable: a finite part concerns finitely many $c$ and subgroups $L_k$ with $k\le K$, all contained in $L_K$, and finitely many cosets of $L_K$ do not cover $A$. A realization $x$ satisfies $x\notin C+\bigcup_kL_k=C+tA+pA$. If $\sum_i\lambda_ix_{\alpha_i}\in tA+pA$ with $\lambda_i\in\Fp$ and the last coefficient nonzero, then the last element lies in $C+tA+pA$ for its own stage, a contradiction. So the chosen elements are independent modulo $tA+pA$ and $b_p(A)\ge\theta$.

(d) Consider $\{\exists y\,(ny=x):n\ge 1\}\cup\{mx\ne c:m\ge 1,\ c\in C\}$. A finite part is satisfied if $x\in NA$ for a common multiple $N$ of the finitely many divisors involved and $m_ix\ne c_i$ for $i\le r$. If these finitely many fibers covered $NA$, multiplication by $M=\prod_im_i$ would map $NA$ into the finite set $\{(M/m_i)c_i\}$, so $MNA$ would be finite and $A$ would have bounded exponent. Hence the type is finitely satisfiable. A realization lies in $\bigcap_nnA=\Div(A)$, and no nonzero multiple of it lies in $C+tA$: if $mx=c+t$ with $\ell t=0$, then $(\ell m)x=\ell c\in C$, which is excluded. Hence the images of the chosen elements in $\Div(A)/(\Div(A)\cap tA)$ are $\Q$-independent, and $\rho(A)\ge\theta$.
\end{proof}

The conditions of Lemma~\ref{lem:10.1} are also sufficient. We first record that, for an infinite cardinal $\lambda$, every subset of cardinality at most $\lambda$ of an algebraically compact group lies in a direct summand whose invariants are at most $\lambda$. By the \emph{invariants} of an algebraically compact group we mean the cardinals $a_{p,k},b_p,c_p,\rho$ of Theorem~\ref{thm:2.2}; they are additive under finite direct sums, since each of them is the dimension of a quotient that commutes with finite direct sums.

\begin{lemma}\label{lem:10.2}
Let $G$ be algebraically compact, $X\subseteq G$, and $\lambda$ an infinite cardinal with $|X|\le\lambda$. Then $G=E\oplus E'$ with $X\subseteq E$, where every invariant of $E$ is at most $\lambda$ and every invariant of $G$ which is greater than $\lambda$ is also the corresponding invariant of $E'$.
\end{lemma}

\begin{proof}
By Theorem~\ref{thm:2.2} we may assume that $G$ is the right-hand side of \eqref{eq:2.6}. For each prime $p$ write $\Zloc^{(b_p)}\oplus\bigoplus_kC_{p^k}^{(a_{p,k})}=\bigoplus_{i\in I_p}Z_i$ with each $Z_i$ isomorphic to $\Zloc$ or to some $C_{p^k}$, and for $J\subseteq I_p$ put $B_J=\bigoplus_{i\in J}Z_i$. Then $(B_{I_p})^{\wedge}_{p}=(B_J)^{\wedge}_{p}\oplus(B_{I_p\setminus J})^{\wedge}_{p}$. An element of $(B_{I_p})^{\wedge}_{p}=\varprojlim_mB_{I_p}/p^mB_{I_p}$ is a compatible sequence of elements of $\bigoplus_iZ_i/p^mZ_i$, each of finite support, so it lies in $(B_J)^{\wedge}_{p}$ for a countable $J\subseteq I_p$. Elements of $\Q^{(\rho)}$ and of $\bigoplus_p\Pruf{p}^{(c_p)}$ have finite support. Hence $X$ lies in the sum $E$ of the summands $\Q^{(J_0)}$, $\bigoplus_p\Pruf{p}^{(J'_p)}$ and $\prod_p(B_{J_p})^{\wedge}_{p}$ for suitable index sets $J_0$, $J'_p$, $J_p$ of cardinality at most $\lambda$, and the complementary index sets define a complement $E'$. By Theorem~\ref{thm:2.2} the invariants of $E$ and $E'$ are the cardinalities of the corresponding index sets. Those of $E$ are at most $\lambda$, and removing at most $\lambda$ indices from a set of cardinality greater than $\lambda$ does not change its cardinality.
\end{proof}

\begin{theorem}\label{thm:10.3}
Let $\theta$ be an uncountable cardinal. A group $A$ is $\theta$-saturated if and only if $A$ is algebraically compact and, for every prime $p$ and every $k\ge 1$,
\begin{enumerate}[label=\textup{(S\arabic*)}]
\item $a_{p,k}(A)\ge\theta$ whenever $a_{p,k}(A)$ is infinite;
\item $c_p(A)\ge\theta$ whenever $s_p(A)$ is infinite;
\item $b_p(A)\ge\theta$ whenever $q_p(A)$ is infinite;
\item $\rho(A)\ge\theta$ whenever $A$ has unbounded exponent.
\end{enumerate}
\end{theorem}

\begin{proof}
Necessity follows from Section~\ref{sec:2.2} and Lemma~\ref{lem:10.1}. Conversely, let $A$ be algebraically compact and satisfy (S1)--(S4).

\emph{Step 1: every invariant of $A$ is finite or at least $\theta$, and its finite invariants are the same in every group $N\equiv A$.} For $a_{p,k}$ this is (S1) and the fact that ``$a_{p,k}=r$'' is first-order. If $c_p(A)$ is infinite, so is $s_p(A)\ge c_p(A)$ by Lemma~\ref{lem:2.1}(c), and (S2) gives $c_p(A)\ge\theta$. If $c_p(A)$ is finite, then $s_p(A)$ is finite by (S2), so $c_p(A)=s_p(A)$ by Lemma~\ref{lem:4.3}(c),(b); the value $\tr{s_p}$ is determined by the theory, so $s_p(N)=s_p(A)$, and likewise $c_p(N)=s_p(N)$. The same argument with (S3) and $q_p$ applies to $b_p$. If $\rho(A)\ne 0$, then $A$ is unbounded and $\rho(A)\ge\theta$ by (S4). If $\rho(A)=0$, then (S4) implies that $A$ is bounded. Hence $N$ is bounded as well and $\rho(N)=0$.

\emph{Step 2: a realization in an extension.} Let $C\subseteq A$ with $|C|<\theta$, and let $p(x)$ be a complete type over $C$. Take a $\theta$-saturated elementary extension $N$ of $A$ \cite[Ch.~5]{CK90} and $r\in N$ realizing $p$. Since $A\preceq N$, $A$ is pure in $N$, and as $A$ is algebraically compact, $N=A\oplus A^*$ for a subgroup $A^*$, which is algebraically compact because $N$ is. Write $r=r_A+r_*$ with $r_A\in A$ and $r_*\in A^*$. The invariants of $N$ are the sums of those of $A$ and $A^*$. By Step~1, wherever an invariant of $A$ is finite, $N$ has the same value and $A^*$ has the value $0$. So for every nonzero invariant of $A^*$ the corresponding invariant of $A$ is at least $\theta$.

\emph{Step 3: embedding $E_*$ into $A$ as a direct summand.} By Lemma~\ref{lem:10.2} with $\lambda=\aleph_0$, $r_*$ lies in a direct summand $E_*$ of $A^*$ all of whose invariants are countable; they vanish wherever those of $A^*$ do. By Lemma~\ref{lem:10.2} with $\lambda=|C|+\aleph_0<\theta$, $A=E\oplus E'$ with $C\cup\{r_A\}\subseteq E$, where $E'$ has the same invariants as $A$ wherever those are at least $\theta$. Thus, wherever $E_*$ has a nonzero invariant, the corresponding invariant of $E'$ is at least $\theta$, hence uncountable, and adding the countable invariant of $E_*$ does not change it. By Theorem~\ref{thm:2.2}, $E'\cong E_*\oplus E'$. Let $B\subseteq E'$ be the image of $E_*$ under such an isomorphism, $z\in B$ the image of $r_*$, and $E'=B\oplus E''$. Then $A=A_0\oplus B$ with $A_0=E\oplus E''\supseteq C\cup\{r_A\}$.

\emph{Step 4: $r_A+z$ realizes $p$.} For a direct sum $X\oplus Y$, a pp-formula $\psi(x,\bar y)$ and parameters $\bar e$ from $X$, a solution of the linear system defining $\psi$ splits into its components. Conversely, witnesses in the two components add to a witness in $X\oplus Y$. Thus, even when $\psi(X,\bar e)$ is empty or a coset, $\psi(X\oplus Y,\bar e)=\{x+y\mid x\in\psi(X,\bar e),\ y\in\psi(Y,\bar 0)\}$. Let $\psi$ be pp and $\bar e$ from $C$. Applied to $N=A\oplus A^*$ and to $A=A_0\oplus B$, this gives
\begin{align*}
r\in\psi(N,\bar e)&\iff r_A\in\psi(A,\bar e)\text{ and }r_*\in\psi(A^*,\bar 0),\\
r_A+z\in\psi(A,\bar e)&\iff r_A\in\psi(A_0,\bar e)\text{ and }z\in\psi(B,\bar 0).
\end{align*}
Since $A_0$, $E_*$ and $B$ are direct summands, $\psi(A_0,\bar e)=\psi(A,\bar e)\cap A_0$ and $z\in\psi(B,\bar 0)$ if and only if $r_*\in\psi(E_*,\bar 0)$, if and only if $r_*\in\psi(A^*,\bar 0)$. Hence $r_A+z$ and $r$ satisfy the same pp-formulas with parameters from $C$. By pp-elimination \cite{Bau76} they have the same type over $C$ in $N$, so $r_A+z\in A$ realizes $p$.
\end{proof}

For an algebraically compact group $A$ let $\sigma(A)$ be the least of the cardinals occurring in (S1)--(S4), namely the infinite $a_{p,k}(A)$, the $c_p(A)$ with $s_p(A)$ infinite, the $b_p(A)$ with $q_p(A)$ infinite, and $\rho(A)$ if $A$ is unbounded, with $\sigma(A)=\infty$ if there are none. By Theorem~\ref{thm:10.3}, for uncountable $\theta$, an algebraically compact group $A$ is $\theta$-saturated if and only if $\theta\le\sigma(A)$, and $A$ of uncountable cardinality is saturated if and only if $\sigma(A)\ge|A|$.

\begin{remark}\label{rem:10.4}
The characterization in Theorem~\ref{thm:10.3} goes back to Eklof and Fisher \cite[Theorems~1.11 and~2.7]{EF72}; see also Ziegler's analysis of pure-injective modules \cite{Zie84}. We claim no novelty for the statement and include the short proof for completeness. It is used in the proof of Theorem~\ref{thm:10.7} below.
\end{remark}

\begin{proposition}\label{prop:10.5}
Let $A$ be an infinite pseudofinite $\aleph_1$-saturated group such that
\[
a_{p,k}(A),\ b_p(A),\ c_p(A),\ \rho(A)\in\N_0\cup\{\cont\}\qquad\text{for all }p,k.
\]
Then $A$ satisfies \textup{(K1)--(K4)}.
\end{proposition}

\begin{proof}
$A$ is algebraically compact, which is (K1), and (K2) is assumed. By Theorem~\ref{thm:4.4}, $\tr{s_p(A)}=\tr{q_p(A)}$ for every $p$.

\emph{Finite case.} If this common value is a finite $r$, then by Lemma~\ref{lem:4.3}(c) only finitely many $a_{p,k}(A)$ are nonzero, and Lemma~\ref{lem:4.3}(b) gives $c_p(A)=s_p(A)=r$ and $b_p(A)=q_p(A)=r$.

\emph{Infinite case.} Lemma~\ref{lem:10.1}(b),(c) with $\theta=\aleph_1$ gives $b_p(A),c_p(A)\ge\aleph_1$, hence $b_p(A)=c_p(A)=\cont$ by hypothesis. To bound $s_p(A)$ and $q_p(A)$ from above, apply Theorem~\ref{thm:2.2}: all multiplicities of $A$ are at most $\cont$, the $p$-adic completion of a group of cardinality at most $\cont$ has cardinality at most $\cont^{\aleph_0}=\cont$, and countable products and direct sums of at most $\cont$ groups of cardinality at most $\cont$ have cardinality at most $\cont$. Hence $|A|\le\cont$, and $\cont=c_p(A)\le s_p(A)\le|A|\le\cont$, $\cont=b_p(A)\le q_p(A)\le\cont$. This proves (K3).

\emph{The invariant $\rho$.} If $A$ has bounded exponent, $\Div(A)=0$ and $\rho(A)=0$. If not, Lemma~\ref{lem:10.1}(d) gives $\rho(A)\ge\aleph_1$, hence $\rho(A)=\cont$. This is (K4).
\end{proof}

The cardinal hypothesis cannot be dropped: for $\kappa>\cont$ the group $C_p^{(\kappa)}$ is pseudofinite and saturated, hence $\aleph_1$-saturated, but $a_{p,1}=\kappa$ (Example~\ref{ex:14.7}). It can be replaced by the assumption $|A|=\cont$ if and only if the continuum hypothesis holds (Corollary~\ref{cor:10.9} and Example~\ref{ex:14.11}).

\begin{lemma}\label{lem:10.6}
Let $T$ be a complete theory of infinite pseudofinite abelian groups, let $G\in\cK$ be a model of $T$, and let $S$ be a $\cont$-saturated model of $T$ with $|S|=\cont$. Then $S\cong G$.
\end{lemma}

\begin{proof}
Proposition~\ref{prop:7.4} gives algebraic compactness of $G$ and conditions (K1)--(K4). The group $S$ is algebraically compact because it is $\aleph_1$-saturated. By Theorem~\ref{thm:2.2} it suffices to compare $a_{p,k},b_p,c_p,\rho$. We use $S\equiv G$ and the fact that every invariant of $S$ is at most $|S|=\cont$.

\emph{Ulm invariants.} The statement ``$a_{p,k}=r$'' is first-order for each finite $r$, so finite values agree. If $a_{p,k}(S)$ is infinite, so is $a_{p,k}(G)$, which then equals $\cont$ by (K2); and $\cont\le a_{p,k}(S)\le\cont$ by Lemma~\ref{lem:10.1}(a) with $\theta=\cont$.

\emph{The invariants $b_p$ and $c_p$.} The values $\tr{s_p}$ and $\tr{q_p}$ are determined by the theory, since ``$D_{p,k}\ge r$'' and ``$T_{p,k}\ge r$'' are first-order. Since $T$ is pseudofinite, these values coincide by Theorem~\ref{thm:4.4}. If the common value is a finite $r$, then $b_p(S)=c_p(S)=r$ by Lemma~\ref{lem:10.1}(b),(c), and $b_p(G)=c_p(G)=r$ by (K3). If it is infinite, Lemma~\ref{lem:10.1}(b),(c) with $\theta=\cont$ gives $b_p(S),c_p(S)\ge\cont$, hence both equal $\cont$; and $b_p(G)=c_p(G)=\cont$ by (K2), (K3).

\emph{The invariant $\rho$.} A group has bounded exponent if and only if it satisfies $\forall x\,(mx=0)$ for some $m\ge 1$, so $S$ and $G$ are both bounded or both unbounded. In the bounded case $\rho(S)=\rho(G)=0$. In the unbounded case $\rho(G)=\cont$ by (K4), and $\cont\le\rho(S)\le\cont$ by Lemma~\ref{lem:10.1}(d).
\end{proof}

\begin{theorem}\label{thm:10.7}
For an infinite abelian group $A$ the following are equivalent:
\begin{enumerate}[label=\textup{(\roman*)}]
\item $A\in\cK$;
\item $A$ is pseudofinite, $|A|=\cont$, and $A$ is saturated.
\end{enumerate}
No hypothesis beyond ZFC is used.
\end{theorem}

\begin{proof}
\emph{Step 1: a model in $\cK$.} Let $T$ be a complete theory of infinite pseudofinite abelian groups. Enumerate $T=\{\sigma_1,\sigma_2,\dots\}$ and let $\sigma_{\mathrm{Ab}}$ be the conjunction of the finitely many axioms of abelian groups. For each $n$ the sentence
\[
\sigma_{\mathrm{Ab}}\wedge\sigma_1\wedge\dots\wedge\sigma_n\wedge\exists x_1\dots\exists x_n\bigwedge_{i<j}x_i\ne x_j
\]
lies in $T$ and therefore has a finite model $F_n$, which is an abelian group with at least $n$ elements. For a nonprincipal $\cU$, \L o\'s's theorem gives $G=\prod_{n\to\cU}F_n\models T$, and $G$ is infinite, so $G\in\cK$.

\emph{(i)$\Rightarrow$(ii).} Let $A\in\cK$. By Proposition~\ref{prop:7.4}, $A$ is pseudofinite, algebraically compact, of cardinality $\cont$, and satisfies (K1)--(K4). Conditions (K2)--(K4) imply (S1)--(S4) of Theorem~\ref{thm:10.3} with $\theta=\cont$: an infinite $a_{p,k}(A)$ equals $\cont$ by (K2); if $s_p(A)$ is infinite, then $c_p(A)=s_p(A)$ by (K3), so $c_p(A)$ is infinite and equals $\cont$ by (K2); in the same way $b_p(A)=\cont$ if $q_p(A)$ is infinite; and $\rho(A)=\cont$ if $A$ is unbounded, by (K4). Hence $A$ is $\cont$-saturated, and since $|A|=\cont$, it is saturated.

\emph{(ii)$\Rightarrow$(i).} Let $T=\Th(A)$ and let $G\in\cK$ be the model from Step~1. Lemma~\ref{lem:10.6}, applied with $S=A$, gives $A\cong G\in\cK$.
\end{proof}

\begin{remark}\label{rem:10.8}
In Lemma~\ref{lem:10.6}, $\cont$-saturation of $S$ gives the lower bound $\cont$ for every infinite invariant, and $|S|=\cont$ gives the upper bound. With $\aleph_1$-saturation only the lower bound $\aleph_1$ is available, which is why Theorem~\ref{thm:12.1}(IV) needs the hypothesis that all invariants lie in $\N_0\cup\{\cont\}$, as Examples~\ref{ex:14.7} and~\ref{ex:14.11} show. Example~\ref{ex:14.7} also shows why (ii) requires cardinality $\cont$. The group $C_p^{(\kappa)}$ is saturated and pseudofinite for every infinite $\kappa$.

The implication (i)$\Rightarrow$(ii) does not use the finiteness of the factors: every infinite ultraproduct $P=\prod_{n\to\cU}B_n$ of abelian groups with $|B_n|\le\cont$ is saturated of cardinality $\cont$. Indeed, $P$ is algebraically compact and $|P|\le\cont$. By the argument of Lemma~\ref{lem:5.2}, every pp-definable quotient of $P$ is finite or has cardinality $\cont$; hence every infinite $a_{p,k}(P)$ equals $\cont$, and so do $b_p(P)=q_p(P)$ and $c_p(P)=s_p(P)$ when they are infinite \cite[Lemma~2.2, Corollary~3.2]{Ek73}. If $P$ is unbounded, $\aleph_1$-saturation and \eqref{eq:2.5} give an element $x\in\Div(P)$ of infinite order. Since $P\cong P^{\N}/\cU$ \cite[Corollary~3.2]{Ek73}, the classes of the sequences $(m_nx)_n$ with $m_n\in\Z$ form a torsion-free subgroup of $\Div(P^{\N}/\cU)$ of cardinality $\cont$, so $\rho(P)=\cont$. By Theorem~\ref{thm:10.3}, $P$ is $\cont$-saturated; hence $|P|=\cont$ and $P$ is saturated. What is specific to finite factors is pseudofiniteness and the identity $b_p=c_p=s_p=q_p$ (Theorem~\ref{thm:6.4}).
\end{remark}

\begin{corollary}\label{cor:10.9}\leavevmode
\begin{enumerate}[label=\textup{(\alph*)}]
\item Let $\theta$ be an uncountable cardinal with $\theta\le\cont$. Every pseudofinite $\theta$-saturated abelian group of cardinality $\cont$ lies in $\cK$ if and only if $\theta=\cont$.
\item In particular, $\cK$ is the class of pseudofinite $\aleph_1$-saturated abelian groups of cardinality $\cont$ if and only if $\cont=\aleph_1$.
\end{enumerate}
\end{corollary}

\begin{proof}
By Theorem~\ref{thm:10.7}, every $G\in\cK$ is pseudofinite, saturated and of cardinality $\cont$, hence $\theta$-saturated for every $\theta\le\cont$. So in (a) only the inclusion into $\cK$ is at issue. If $\theta=\cont$, a pseudofinite $\cont$-saturated group of cardinality $\cont$ is saturated and lies in $\cK$ by Theorem~\ref{thm:10.7}. If $\aleph_1\le\theta<\cont$, the group $Y_\theta=C_p^{(\theta)}\oplus C_{p^2}^{(\cont)}$ of Proposition~\ref{prop:14.10} with $\mu=\theta$ is pseudofinite, $\theta$-saturated and of cardinality $\cont$, but $a_{p,1}(Y_\theta)=\theta\notin\N_0\cup\{\cont\}$, so $Y_\theta\notin\cK$ by (K2). Part (b) is (a) with $\theta=\aleph_1$. The proof of Proposition~\ref{prop:14.10} does not use the present corollary.
\end{proof}

When $\cont>\aleph_1$, each of the four cardinal conditions of Theorem~\ref{thm:12.1}(IV) is needed separately for every level of saturation $\aleph_1\le\theta<\cont$ (Theorem~\ref{thm:14.12} and Remark~\ref{rem:14.13}).

\begin{remark}\label{rem:10.10}
The implication (i)$\Rightarrow$(ii) of Theorem~\ref{thm:10.7} can also be obtained from stability theory. Let $T$ be a complete theory of infinite pseudofinite abelian groups and $M\models T$ with $|M|\le\cont$. By pp-elimination \cite{Bau76}, a complete 1-type over $M$ is determined by the pp-formulas with parameters from $M$ that it contains. For a parameter-free pp-formula $\varphi(x,\bar y)$, the sets $\varphi(N,\bar m)$ in an elementary extension $N$ are empty or cosets of $\varphi(N,\bar 0)$, and two such cosets that meet are equal; so the $\varphi$-part of a type is determined by one tuple from $M$ or by being empty. Hence $|S_1(M)|\le(\cont+1)^{\aleph_0}=\cont$, and $T$ is stable in $\cont$; this is an instance of the stability of theories of modules in every $\lambda=\lambda^{\aleph_0}$ \cite{Pre88}. Harnik's theorem \cite{Har75} then gives a saturated model $S$ of $T$ with $|S|=\cont$ without any regularity assumption on $\cont$. For $A\in\cK$ with $\Th(A)=T$, Lemma~\ref{lem:10.6} gives $A\cong S$. For saturated models and ultrapowers of stable theories in general see \cite{She90}.
\end{remark}

\section{Kernels and cokernels}\label{sec:11}

\begin{lemma}\label{lem:11.1}
Let $X$ be a finite abelian group and $M\in M_t(\Z)$. Then $\ker(M\colon X^t\to X^t)\cong\coker(M\colon X^t\to X^t)$.
\end{lemma}

\begin{proof}
Choose $P,Q\in GL_t(\Z)$ with $PMQ=\diag(m_1,\dots,m_t)$. Since $P$ and $Q$ act as automorphisms of $X^t$, replacing $M$ by $PMQ$ does not change the isomorphism types of kernel and cokernel. For each $i$, $\ker(m_i)=X[m_i]\cong X/m_iX=\coker(m_i)$ by the cyclic decomposition of $X$; both equal $X$ if $m_i=0$. Take direct sums.
\end{proof}

\begin{theorem}\label{thm:11.2}
Let $G\in\cK$, let $H\le G^r$ be parameter-free pp-definable and $M\in M_t(\Z)$. Then $\ker(M|_{H^t})\cong\coker(M|_{H^t})$. In particular $G[m]\cong G/mG$ for every $m\ge 1$, and $(p^kG)[p]\cong p^kG/p^{k+1}G$ for every $k\ge 0$, the common dimension lying in $\N_0\cup\{\cont\}$ with infimum $b_p(G)=c_p(G)$.
\end{theorem}

\begin{proof}
Write $G=\prod_{n\to\cU}F_n$. Since $H$ is defined by a pp-formula, $H=\prod_{n\to\cU}H(F_n)$ with finite $H(F_n)\le F_n^r$. The kernel of $M$ is defined by linear equations, and the image of $M$ is pp-definable, so kernel and cokernel are uniformly interpretable; by \L o\'s's theorem they are the ultraproducts of the finite kernels and cokernels. The ultraproduct of the isomorphisms $\theta_n$ given by Lemma~\ref{lem:11.1} for $X=H(F_n)$ is the required isomorphism. The special cases are $H=G$, $M=(m)$ and $H=p^kG$, $M=(p)$; the last statement is Theorem~\ref{thm:6.4}.
\end{proof}

The isomorphisms $\theta_n$ depend on choices, so the isomorphism is not canonical; one side is a subgroup and the other a quotient of $H^t$.

\begin{theorem}\label{thm:11.3}
Let $A$ be an infinite pseudofinite group, $H\le A^r$ parameter-free pp-definable and $M\in M_t(\Z)$. Then $\ker(M|_{H^t})\equiv\coker(M|_{H^t})$.
\end{theorem}

\begin{proof}
By \eqref{eq:1.1}, $A\equiv G$ for some ultraproduct $G$ of finite groups over $\N$, and $G$ is infinite, so $G\in\cK$. Kernel and cokernel are uniformly interpretable, so their theories depend only on $\Th(A)=\Th(G)$. Theorem~\ref{thm:11.2} gives the isomorphism in $G$; hence the two groups are elementarily equivalent in $A$.
\end{proof}

\begin{corollary}\label{cor:11.4}
In the situation of Theorem~\ref{thm:11.3}, if $\ker(M|_{H^t})$ or $\coker(M|_{H^t})$ is finite, the two are isomorphic. For $H=p^kA$ and $M=(p)$ both are $\Fp$-spaces, and they are isomorphic if and only if their dimensions coincide.
\end{corollary}

\begin{proof}
A finite structure is determined up to isomorphism by its theory. $\Fp$-spaces are classified by dimension.
\end{proof}

Theorem~\ref{thm:11.3} refines (i)$\Rightarrow$(ii) of Theorem~\ref{thm:4.4}. By Example~\ref{ex:4.10}, isomorphism cannot be asserted for arbitrary pseudofinite groups.

\begin{remark}\label{rem:11.5}
Isomorphism of kernels and cokernels, as in Theorem~\ref{thm:11.2}, does not characterize $\cK$. For $B=C_p^{(\aleph_0)}\oplus C_{p^2}^{(\cont)}$, $(p^kB)[p]\cong p^kB/p^{k+1}B$ for every $k$. Both spaces have dimension $\cont$ for $k=0,1$ and $0$ for $k\ge 2$. Yet $B\notin\cK$ because $a_{p,1}(B)=\aleph_0$. The group $E_3$ of Section~\ref{sec:14.5} is an algebraically compact example with unbounded exponent.

For completeness, both examples satisfy the full matrix assertion of Theorem~\ref{thm:11.2}. For $B$, every subgroup $H\le B^r$ has bounded exponent and hence is a direct sum of finite cyclic groups. On each cyclic summand the kernel and the cokernel of multiplication by $m$ are isomorphic. Taking direct sums gives $H[m]\cong H/mH$. Smith normal form, as in Lemma~\ref{lem:11.1}, gives the assertion for every square integer matrix.

For $E_3=R\oplus\Q^{(\cont)}$, where $R=(\bigoplus_{k\ge 1}C_{p^k}^{(\cont)})^{\wedge}_{p}$, every nonzero parameter-free pp-quotient $\varphi(E_3)/\psi(E_3)$ has cardinality $\cont$. Indeed, put $X=\bigoplus_{k\ge 1}C_{p^k}^{(\cont)}$. Then $a_{p,k}(X)=\cont$ for every $k$, and $a_{p,k}(E_3)=\cont$ for every $k$ by Example~\ref{ex:14.14}. Lemma~\ref{lem:4.2} then gives infinite values for all their Szmielew invariants at $p$. Both groups have unbounded exponent, and at the other primes all their invariants vanish. By Szmielew's theorem $E_3\equiv X$, so $\varphi(X)\ne\psi(X)$. Since pp-formulas commute with direct sums, $\varphi(C_{p^k})\ne\psi(C_{p^k})$ for some $k$. The summand $C_{p^k}^{(\cont)}$ is a direct summand of $E_3$ by the proof of Example~\ref{ex:14.14}, so $\varphi(E_3)/\psi(E_3)$ contains a copy of $\bigl(\varphi(C_{p^k})/\psi(C_{p^k})\bigr)^{(\cont)}$ and has cardinality at least $\cont$. The upper bound is $|E_3|=\cont$.

Now let $H\le E_3^r$ be parameter-free pp-definable and $m\ne 0$. Theorem~\ref{thm:11.3} gives $H[m]\equiv H/mH$ since $E_3$ is pseudofinite by Example~\ref{ex:14.14}. The quotients defining the Ulm invariants of both groups are pp-quotients in $E_3$. For $H/mH$ one takes preimages in $H$, expressing equality modulo $mH$ by membership of the difference in $mH$. Hence each Ulm invariant is $0$ or $\cont$, and elementary equivalence forces the same value on both sides. Both groups have exponent dividing $|m|$, so their cyclic decompositions give $H[m]\cong H/mH$. For $m=0$ both groups equal $H$. Smith normal form again gives the matrix assertion.
\end{remark}

\section{The main theorem}\label{sec:12}

\begin{theorem}\label{thm:12.1}
For an infinite abelian group $A$ the following are equivalent.
\begin{enumerate}[label=\textup{(\Roman*)}]
\item There are finite abelian groups $F_n$ and a nonprincipal ultrafilter $\cU$ on $\N$ with $A\cong\prod_{n\to\cU}F_n$.
\item $A\cong M(\cD)$ for an admissible system $\cD$.
\item $A$ satisfies \textup{(K1)--(K4)} of Definition~\ref{def:7.3}: $A$ is algebraically compact; $a_{p,k}(A),b_p(A),c_p(A)\in\N_0\cup\{\cont\}$; $b_p(A)=c_p(A)=s_p(A)=q_p(A)$ for all $p$; and $\rho(A)=0$ or $\rho(A)=\cont$ according as $A$ has bounded or unbounded exponent.
\item $A$ is pseudofinite, $\aleph_1$-saturated, and $a_{p,k}(A),b_p(A),c_p(A),\rho(A)\in\N_0\cup\{\cont\}$ for all $p,k$.
\end{enumerate}
Under \textup{(II)}, the explicit groups $F_n(\cD)$ of \eqref{eq:9.1} satisfy $A\cong\prod_{n\to\cU}F_n(\cD)$ for every nonprincipal $\cU$ on $\N$.
\end{theorem}

\begin{proof}
All implications have been proved in the preceding sections.

\smallskip\noindent
(I)$\Rightarrow$(III) and (I)$\Rightarrow$(IV): by Proposition~\ref{prop:7.4}, a group in $\cK$ is pseudofinite and $\aleph_1$-saturated, satisfies (K1)--(K4), and has $\rho\in\{0,\cont\}$; in particular $a_{p,k},b_p,c_p,\rho\in\N_0\cup\{\cont\}$.

\smallskip\noindent
(III)$\Rightarrow$(II): Proposition~\ref{prop:8.5}, with $\cD=(\rho(A),(b_p(A))_p,(a_{p,k}(A))_{p,k})$.

\smallskip\noindent
(II)$\Rightarrow$(I), together with the last statement: Theorem~\ref{thm:9.5} gives $\prod_{n\to\cU}F_n(\cD)\cong M(\cD)$ for every nonprincipal $\cU$ on $\N$.

\smallskip\noindent
(IV)$\Rightarrow$(III): Proposition~\ref{prop:10.5}.
\end{proof}

\begin{remark}\label{rem:12.2}
The equivalence (I)$\Leftrightarrow$(III) can also be derived from known results. Given (I), \cite[Lemma~2.2, Corollary~3.2]{Ek73} give (K1) and $b_p=q_p$, $c_p=s_p$; Lemma~\ref{lem:3.1} and Proposition~\ref{prop:5.3} give $s_p=q_p$ and the values in $\N_0\cup\{\cont\}$; Lemma~\ref{lem:7.1} gives (K4). Given (III), Theorem~\ref{thm:4.4}(iv)$\Rightarrow$(i), proved independently in Section~\ref{sec:13.1}, shows that $A$ is pseudofinite, so $A\equiv G$ for some $G\in\cK$. The finite values of the Ulm invariants agree by elementary equivalence. Condition (K3) determines the finite $b_p,c_p$ from $s_p$ and $q_p$, and (K4) determines $\rho$ from boundedness of the exponent. All infinite values among $a_{p,k},b_p,c_p,\rho$ equal $\cont$ in both groups, and Theorem~\ref{thm:2.2} gives $A\cong G$. The main proof above uses only (i)$\Rightarrow$(iv) of Theorem~\ref{thm:4.4}, and Theorem~\ref{thm:9.5} gives explicit factors.
\end{remark}

\begin{remark}\label{rem:12.3}
The uniformity in Theorem~\ref{thm:12.1} concerns all nonprincipal ultrafilters on $\N$. The extension to uncountable index sets depends on the ultrafilter and on cardinal arithmetic. Theorem~\ref{thm:12.4} extends the equivalences to good ultrafilters. A uniform choice of factors is possible exactly when $\operatorname{cf}(\kappa)=\aleph_0$, where $\kappa$ is the cardinality of the index set.

\emph{Notation.} For cardinals $\vartheta_i$ $(i\in I)$ and an ultrafilter $D$ on $I$, take sets $X_i$ with $|X_i|=\vartheta_i$ and put $I^+=\{i:\vartheta_i>0\}$. If $I^+\in D$, then $\prod_i\vartheta_i/D$ denotes the cardinality of $\prod_{i\in I^+}X_i/(D\!\restriction I^+)$, where $D\!\restriction I^+=\{Y\subseteq I^+:Y\in D\}$. Equivalently, one may replace the empty factors off $I^+$ by singletons. If $I\setminus I^+\in D$, we put $\prod_i\vartheta_i/D=0$. Following \cite[p.~70 and \S3]{Ek73}, let $\cG$ be the class of all uniform ultrafilters $D$ on cardinals $\kappa$ which satisfy the diagonal lemma \cite[Theorem~1.7]{Ek73} with $\omega$ replaced by $\kappa$: whenever $(\vartheta_{m,v})_{m<\omega}$ is a nonincreasing sequence of cardinals for each $v<\kappa$, there is $l\colon\kappa\to\omega$, not $D$-almost everywhere constant, with $\prod_v\vartheta_{l(v),v}/D=\inf_m\prod_v\vartheta_{m,v}/D$.

Let $I$ be a set of uncountable cardinality $\kappa$, $(B_i)_{i\in I}$ abelian groups, $D$ an ultrafilter on $I$, and $P=\prod_{i\in I}B_i/D$. We identify $I$ with $\kappa$ by a bijection. As in \cite{Ek73}, a good ultrafilter here is countably incomplete and $\kappa^+$-good.
\begin{itemize}
\item If $D\in\cG$, then $P\cong P^{\N}/\cU$ for every nonprincipal $\cU$ on $\N$ \cite[Theorem~3.1]{Ek73}.
\item If $D$ is good, then $P\cong P^I/D'$ for every $\omega$-incomplete ultrafilter $D'$ on $I$ \cite[Corollary~3.3, (2)$\Rightarrow$(3)]{Ek73}. In this case $D\in\cG$ as well \cite[Theorem~1.7 (bis) and proof of Corollary~3.3]{Ek73}, \cite{KP74}. To check uniformity, choose $I=\Delta_0\supseteq\Delta_1\supseteq\cdots$ in $D$ with empty intersection. By $\kappa^+$-goodness, the decreasing map $u\mapsto\Delta_{|u|}$ on $[\kappa]^{<\omega}$ admits a refinement $g\colon[\kappa]^{<\omega}\to D$ with $g(u)\subseteq\Delta_{|u|}$ and $g(u\cup v)=g(u)\cap g(v)$. If $i$ belonged to infinitely many $g(\{\alpha\})$, for each $m\ge 1$ we could choose $m$ such indices forming a set $u$ and obtain $i\in g(u)\subseteq\Delta_m$, a contradiction. Thus these sets form a regularizing family. Every member of $D$ meets all $\kappa$ of them and hence has size $\kappa$. The diagonal property now follows from \cite[Theorem~1.7 (bis)]{Ek73}.
\item Eklof gives two examples showing the limits of regularity \cite[Theorem~3.4]{Ek73}. In part (a), if $2^\kappa>\cont$, there are a regular $D\in\cG$ on $I$ and groups $B_i$ with $P\not\cong A^I/D'$ for every group $A$ and every regular $D'$ on $I$. Since $D\in\cG$, we still have $P\cong P^{\N}/\cU$. In part (b), if there is a regular $D\notin\cG$ on $I$, there are groups $B_i$ for which $P$ is not an ultrapower with respect to any $\omega$-incomplete ultrafilter. The construction in (b) uses infinite factors.
\end{itemize}

\medskip\noindent
\emph{Countably complete ultrafilters.} Let $D$ be countably complete and every $B_i$ finite. Then $\prod_iB_i/D$ is finite. Indeed, the sets $N_m=\{i\in I:|B_i|=m\}$, $m\ge 1$, form a countable partition of $I$. If $N_m\notin D$ for every $m$, then $I\setminus N_m\in D$ for every $m$, and by countable completeness $\bigcap_m(I\setminus N_m)=I\setminus\bigcup_mN_m=\varnothing$ lies in $D$, a contradiction. So $N_m\in D$ for some $m$, and by \L o\'s's theorem $|\prod_iB_i/D|=m$.

\medskip\noindent
\emph{A version of \cite[Theorem~3.4(a)]{Ek73} with finite factors.} Fix a prime $p$ and let $J=[\kappa]^{<\omega}$. The sets $J_\alpha=\{s\in J:\alpha\in s\}$ for $\alpha<\kappa$ have the finite intersection property, so there is an ultrafilter $\cR$ on $J$ containing all of them. Fix a nonprincipal $\cU$ on $\N$ and put $I=J\times\N$, so that $|I|=\kappa$. For $X\subseteq I$ put $X_n=\{s\in J:(s,n)\in X\}$ and
\[
X\in\cW\iff\{n\in\N:X_n\in\cR\}\in\cU.
\]
This is an ultrafilter on $I$. It is regular: the sets $I_\alpha=J_\alpha\times\N$ lie in $\cW$, and $(s,n)$ lies in $I_\alpha$ only for the finitely many $\alpha\in s$. Hence it is uniform: if $X\in\cW$ had $|X|<\kappa$, then fewer than $\kappa$ of the sets $I_\alpha$ would meet $X$, and any other $I_\alpha$ and $X$ would be disjoint members of $\cW$.

Ultraproducts over $\cW$ are iterated ultraproducts: for nonempty sets $X_{s,n}$ the map
\[
\prod_{(s,n)\in I}X_{s,n}/\cW\longrightarrow\prod_{n\to\cU}\Bigl(\prod_{s\in J}X_{s,n}/\cR\Bigr),\qquad
[(x_{s,n})]_{\cW}\longmapsto\bigl[\,[(x_{s,n})_{s\in J}]_{\cR}\,\bigr]_{\cU},
\]
is well defined and injective by the definition of $\cW$, and it is onto; it is an isomorphism of groups when the $X_{s,n}$ are groups. With the convention for zero cardinals the same identity holds for cardinal ultraproducts. Hence $\cW\in\cG$. Indeed, let $(\vartheta_{m,s,n})_{m\ge 0}$ be nonincreasing and put $\eta_{m,n}=\prod_{s\in J}\vartheta_{m,s,n}/\cR$. By \cite[Theorem~1.7]{Ek73} and Remark~\ref{rem:6.2} there is $h\colon\N\to\N_0$ with $h(n)\to_{\cU}\infty$ and $\prod_n\eta_{h(n),n}/\cU=\inf_m\prod_n\eta_{m,n}/\cU$. Then $\ell(s,n)=h(n)$ tends to infinity along $\cW$, so it is not $\cW$-almost everywhere constant, and
\[
\prod_{(s,n)\in I}\vartheta_{\ell(s,n),s,n}/\cW=\prod_n\eta_{h(n),n}/\cU=\inf_m\prod_n\eta_{m,n}/\cU=\inf_m\prod_{(s,n)\in I}\vartheta_{m,s,n}/\cW.
\]

Now let $G=\prod_{(s,n)\in I}F_{s,n}/\cW$ with $F_{s,n}=C_p^{(n)}$. For fixed $n$, every function $J\to C_p^{(n)}$ is constant on an $\cR$-large set, so $\prod_{s\in J}C_p^{(n)}/\cR\cong C_p^{(n)}$ and $G\cong\prod_{n\to\cU}C_p^{(n)}\cong C_p^{(\cont)}$ by Lemma~\ref{lem:5.1}. Thus $G\in\cK$, $|G|=\cont$, and $G\cong(C_p^{(\aleph_0)})^{\N}/\cU$, both being $\Fp$-spaces of dimension $\cont$, in accordance with \cite[Theorem~3.1]{Ek73}. On the other hand, let $D'$ be any regular ultrafilter on $I$, witnessed by sets $X_\alpha\in D'$ $(\alpha<\kappa)$ such that every $i\in I$ lies in only finitely many of them, and let $A$ be an infinite group. Put $u_i=\{\alpha:i\in X_\alpha\}$ and choose injections $e_i\colon\cP(u_i)\to A$. If $S\ne T$ are subsets of $\kappa$ and $\alpha\in S\mathbin{\triangle}T$, then $e_i(S\cap u_i)\ne e_i(T\cap u_i)$ for all $i\in X_\alpha$; so $S\mapsto[(e_i(S\cap u_i))_{i\in I}]_{D'}$ is injective and $|A^I/D'|\ge 2^\kappa$. For finite $A$ one has $A^I/D'\cong A$. Consequently, if $2^\kappa>\cont$, then $G\not\cong A^I/D'$ for every group $A$ and every regular ultrafilter $D'$ on $I$: the obstruction of \cite[Theorem~3.4(a)]{Ek73} already occurs for finite elementary abelian factors, and regularity of an ultrafilter on a set of cardinality $\kappa$ does not force an infinite ultraproduct of finite abelian groups to have cardinality $2^\kappa$. This last fact is not new: by Shelah \cite[Ch.~VI, \S3]{She90}, every cardinal $\mu=\mu^{\aleph_0}\le 2^\kappa$ is the cardinality of an ultraproduct of finite sets modulo some regular ultrafilter on a set of cardinality $\kappa$, and the sets of infinite cardinals that occur in this way for a single regular ultrafilter are characterized in \cite[Theorem~2.20]{She18}. The construction above is direct and gives in addition $\cW\in\cG$.

The hypothesis $2^\kappa>\cont$ holds for every $\kappa\ge\cont$ by Cantor's theorem; for $\aleph_1\le\kappa<\cont$ it is a hypothesis on cardinal arithmetic. It cannot be dropped: if $2^\kappa=\cont$, then for $A=C_p^{(\aleph_0)}$ and any regular $D'$ on $I$ we have $2^\kappa\le|A^I/D'|\le\aleph_0^{\,\kappa}=2^\kappa$, so $A^I/D'\cong C_p^{(\cont)}\cong G$.
\end{remark}

\begin{theorem}\label{thm:12.4}
Let $I$ be a set of infinite cardinality $\kappa$, let $D$ be an $\omega$-incomplete $\kappa^+$-good ultrafilter on $I$, and put $\tau=2^\kappa$. For an infinite abelian group $A$ the following are equivalent.
\begin{enumerate}[label=\textup{(\roman*)}]
\item $A\cong\prod_{i\in I}F_i/D$ for some finite abelian groups $F_i$.
\item $A\cong M(\cD^\tau)$ for some admissible system $\cD$, where $\cD^\tau$ is obtained from $\cD$ by replacing every value $\cont$ by $\tau$, and $M(\cD^\tau)$ is defined by \eqref{eq:8.1}.
\item $A$ satisfies \textup{(K1)--(K4)} with $\cont$ replaced by $\tau$.
\item $A$ is pseudofinite, $\aleph_1$-saturated, and $a_{p,k}(A),b_p(A),c_p(A),\rho(A)\in\N_0\cup\{\tau\}$ for all $p,k$.
\item $A$ is pseudofinite and saturated, and $|A|=\tau$.
\end{enumerate}
Moreover, let $\cD$ be an admissible system. Finite abelian groups $F_i$ $(i\in I)$ with $\prod_{i\in I}F_i/D\cong M(\cD^\tau)$ for \emph{every} $\omega$-incomplete $\kappa^+$-good ultrafilter $D$ on $I$ exist if and only if $\kappa$ has countable cofinality.
\end{theorem}

For $\kappa=\aleph_0$ every nonprincipal ultrafilter on $I$ is $\omega$-incomplete and $\aleph_1$-good, and we recover Theorems~\ref{thm:12.1} and~\ref{thm:10.7}.

\begin{proof}
We use three facts. (a) Ultraproducts modulo $D$ of structures in a countable language are $\kappa^+$-saturated \cite[\S6.1]{CK90}, \cite[Theorem~10.5]{Kei10}; so ultraproducts of abelian groups modulo $D$ are algebraically compact. (b) An ultraproduct of finite sets modulo $D$ is finite or has cardinality $\tau$ \cite[Ch.~VI, \S3]{She90}, \cite[Theorem~10.4]{Kei10}. (c) There are $I=\Delta_0\supseteq\Delta_1\supseteq\cdots$ in $D$ with empty intersection. Put $f(i)=1+\max\{m:i\in\Delta_m\}$; then $f\colon I\to\N$ and $f\to_D\infty$, i.e.\ $\{i:f(i)\ge m\}\in D$ for every $m$.

\smallskip\noindent
\emph{(i)$\Rightarrow$(iii).} The proofs in Sections~\ref{sec:5}--\ref{sec:7} apply with $\cU$ and $\cont$ replaced by $D$ and $\tau$. Indeed, (b) replaces the counting arguments in Lemmas~\ref{lem:5.1}, \ref{lem:5.2} and~\ref{lem:7.1}. In the proof of Lemma~\ref{lem:6.1} the sets $X_j\subseteq\{n:n\ge j\}$ are replaced by the sets $X_j\subseteq\Delta_j$ defined by the same conditions on the numbers $r_{i,k}$. Since $\bigcap_j\Delta_j=\varnothing$, each $i$ belongs to only finitely many $X_j$, so we may again take $h(i)=\max\{j:i\in X_j\}$ with value $0$ for the empty set. The remaining arguments use only \L o\'s's theorem, $\aleph_1$-saturation and the bound $|\prod_{i\in I}F_i|\le\aleph_0^{\,\kappa}=\tau$.

\smallskip\noindent
\emph{(iii)$\Rightarrow$(ii).} The proofs of Lemma~\ref{lem:8.4} and Proposition~\ref{prop:8.5} apply with $\cont$ replaced by $\tau$.

\smallskip\noindent
\emph{(ii)$\Rightarrow$(i).} Let $F_i=F_{f(i)}(\cD)$ be the groups \eqref{eq:9.1} and $P=\prod_{i\in I}F_i/D$. Since $f\to_D\infty$, the row computations of Lemmas~\ref{lem:9.2}, \ref{lem:9.3} and~\ref{lem:9.4} hold on $D$-large sets. In particular, $P$ is infinite, by (D3) if $\rho=0$ and by the unbounded exponents of $E_{f(i)}$ otherwise. Together with (i)$\Rightarrow$(iii) these computations show that $P$ and $M(\cD^\tau)$ have the same invariants. So $P\cong M(\cD^\tau)$ by Theorem~\ref{thm:2.2}.

\smallskip\noindent
\emph{(i)$\Rightarrow$(iv)} follows from (a), \L o\'s's theorem and (iii). \emph{(iv)$\Rightarrow$(iii)} is the proof of Proposition~\ref{prop:10.5} with $\cont$ replaced by $\tau$; note that $\tau^{\aleph_0}=\tau$.

\smallskip\noindent
\emph{(iii)$\Rightarrow$(v).} By (ii) and (i), $A$ is pseudofinite. By (K2)--(K4) all the cardinals in (S1)--(S4) of Theorem~\ref{thm:10.3} are equal to $\tau$, so $A$ is $\tau$-saturated. At least one of them occurs, because $A$ is infinite, so $|A|\ge\tau$; and $|A|\le\tau^{\aleph_0}=\tau$ as in the proof of Proposition~\ref{prop:10.5}.

\smallskip\noindent
\emph{(v)$\Rightarrow$(iv).} Since $\tau\ge\aleph_1$, $A$ is $\aleph_1$-saturated. All invariants of $A$ are at most $|A|=\tau$. By Theorem~\ref{thm:10.3} with $\theta=\tau$ an infinite $a_{p,k}(A)$ is at least $\tau$; if $c_p(A)$ is infinite, so is $s_p(A)\ge c_p(A)$, and $c_p(A)\ge\tau$; similarly for $b_p(A)$ and $q_p(A)$; and if $\rho(A)\ne 0$, then $A$ is unbounded and $\rho(A)\ge\tau$.

\smallskip\noindent
\emph{The choice of the $F_i$.} Let $\kappa$ have countable cofinality and write $I$ as a union of sets $I_1\subseteq I_2\subseteq\cdots$ of cardinality less than $\kappa$. Put $f(i)=\min\{m:i\in I_m\}$. An $\omega$-incomplete $\kappa^+$-good ultrafilter $D$ on $I$ is regular and hence uniform by the second item of Remark~\ref{rem:12.3}; for $\kappa=\aleph_0$ every nonprincipal ultrafilter on $I$ is uniform. So $I_m\notin D$ for every $m$, that is, $f\to_D\infty$, and the proof of (ii)$\Rightarrow$(i) shows that the groups $F_{f(i)}(\cD)$ have the required property. Now let $\kappa$ have uncountable cofinality, and let $F_i$ $(i\in I)$ be any finite groups. Since $I=\bigcup_m\{i:|F_i|\le m\}$, there is $m$ such that $X=\{i:|F_i|\le m\}$ has cardinality $\kappa$. Let $D_0$ be an $\omega$-incomplete $\kappa^+$-good ultrafilter on $X$ \cite[Theorem~6.1.4]{CK90} and $D=\{Y\subseteq I:Y\cap X\in D_0\}$. Then $D$ is an $\omega$-incomplete $\kappa^+$-good ultrafilter on $I$. Indeed, a countable family in $D_0$ with empty intersection still witnesses incompleteness in $D$. Intersecting the values of any decreasing map into $D$ with $X$ gives a map into $D_0$ whose multiplicative refinement also refines the original map. Thus $\prod_{i\in I}F_i/D\cong\prod_{i\in X}F_i/D_0$ is finite, whereas $M(\cD^\tau)$ is infinite.
\end{proof}

\section{Complete pseudofinite theories}\label{sec:13}

\begin{theorem}\label{thm:13.1}
If $G,H\in\cK$, then $G\equiv H$ if and only if $G\cong H$. For admissible $\cD,\cD'$, $M(\cD)\cong M(\cD')$ if and only if $\cD=\cD'$.
\end{theorem}

\begin{proof}
Suppose $G\equiv H$. Each $a_{p,k}$ is the dimension of an interpretable quotient, so its finite values agree, and an infinite value is $\cont$ in both by (K2). The values $\tr{s_p}$ agree, and by (K3) $b_p=c_p=\iota(\tr{s_p})$ in both. Bounded exponent is preserved under elementary equivalence even though no single sentence expresses it. Indeed, if $mG=0$, then $H\models\forall x\,(mx=0)$, and conversely. Thus $\rho$ agrees by (K4). Theorem~\ref{thm:2.2} gives $G\cong H$. The second statement follows from the uniqueness in Theorem~\ref{thm:2.2}, since $\cD$ is read off from the invariants of $M(\cD)$.
\end{proof}

\begin{theorem}\label{thm:13.2}
The map $G\mapsto\Th(G)$ is a bijection between isomorphism classes of groups in $\cK$ and complete theories of infinite pseudofinite abelian groups. The model of $T$ in $\cK$ is the saturated model of $T$ of cardinality $\cont$.
\end{theorem}

\begin{proof}
Groups in $\cK$ are pseudofinite. Injectivity is Theorem~\ref{thm:13.1}. Surjectivity is Step~1 of the proof of Theorem~\ref{thm:10.7}. The last statement is Theorem~\ref{thm:10.7}.
\end{proof}

\begin{corollary}\label{cor:13.3}
An infinite group $A$ is pseudofinite if and only if $A\equiv M(\cD)$ for some admissible $\cD$; this $\cD$ is unique. Explicitly, $\cD=\bigl(\rho,\ (\iota\tr{s_p(A)})_p,\ (\iota\tr{a_{p,k}(A)})_{p,k}\bigr)$ with $\rho=0$ for bounded and $\rho=\cont$ for unbounded $A$.
\end{corollary}

\begin{proof}
If $A$ is pseudofinite, Theorem~\ref{thm:13.2} gives $M(\cD)\in\cK$ with $A\equiv M(\cD)$, and the invariants of $M(\cD)$ are those displayed. Conversely $M(\cD)\in\cK$ is pseudofinite, and pseudofiniteness depends only on the theory. Uniqueness is Theorem~\ref{thm:13.1}.
\end{proof}

\begin{remark}\label{rem:13.4}
Let $A$ be pseudofinite with canonical representative $M(\cD)$. Since $M(\cD)$ is saturated of cardinality $\cont$, every $A$ with $|A|\le\cont$ embeds elementarily into $M(\cD)$: extend a partial elementary map by realizing, at each stage, the type of the next element over fewer than $\cont$ parameters. A countable $A$ is never isomorphic to $M(\cD)$, and for $|A|>\cont$ there is no elementary embedding into $M(\cD)$. Elementarily equivalent groups in $\cK$ are isomorphic (Theorem~\ref{thm:13.1}), but this fails outside $\cK$ in general. Every pseudofinite theory has models of every infinite cardinality. Proposition~\ref{prop:14.10} gives a pseudofinite theory with non-isomorphic models of cardinality $\cont$. By contrast, the theory of an infinite $\Fp$-vector space is categorical in every infinite cardinality.
\end{remark}

For an arbitrary complete theory of abelian groups, Eklof and Fisher determined the cardinals in which it has a saturated model and described this model \cite[\S3]{EF72}. For pseudofinite theories we state the answer in terms of admissible systems.

\begin{corollary}\label{cor:13.5}
Let $T$ be a complete theory of infinite pseudofinite abelian groups, let $\cD=(\rho,d,a)$ be the admissible system with $M(\cD)\models T$, and let $\tau$ be an infinite cardinal. Then $T$ has a saturated model of cardinality $\tau$ if and only if one of the following conditions holds:
\begin{enumerate}[label=\textup{(\alph*)}]
\item $d_p=0$ for all $p$, and $a_{p,k}\ne 0$ for only finitely many pairs $(p,k)$;
\item $d_p$ is finite for all $p$, $a_{p,k}=\cont$ for only finitely many pairs $(p,k)$, and $\tau\ge\cont$;
\item $\tau^{\aleph_0}=\tau$.
\end{enumerate}
The saturated model of cardinality $\tau$ is then $M(\cD^\tau)$, where $\cD^\tau$ is obtained from $\cD$ by replacing every value $\cont$ by $\tau$.
\end{corollary}

\begin{proof}
The groups $M(\cD^\tau)$ and $M(\cD)$ have the same invariants $\tr{a_{p,k}}$. If $d_p$ is finite, then $s_p=q_p=d_p$ in both by (D1) and Lemma~\ref{lem:4.3}(b), and if $d_p=\cont$, then $s_p\ge c_p$ and $q_p\ge b_p$ are infinite in both. Both groups are bounded if $\rho=0$, by (D2), and both are unbounded otherwise. So $M(\cD^\tau)\models T$ by Szmielew's theorem.

\emph{Uncountable $\tau$.} By Theorem~\ref{thm:10.3}, $M(\cD^\tau)$ is $\tau$-saturated, since all the cardinals in (S1)--(S4) are equal to $\tau$. Conversely, let $A$ be a saturated model of $T$ with $|A|=\tau$. By Theorem~\ref{thm:10.3} the cardinals in (S1)--(S4) are equal to $\tau$ for $A$, and the finite values of $a_{p,k},b_p,c_p$ are determined by $T$ by Lemma~\ref{lem:10.1}(b),(c); hence $A\cong M(\cD^\tau)$ by Theorem~\ref{thm:2.2}. So $T$ has a saturated model of cardinality $\tau$ if and only if $|M(\cD^\tau)|=\tau$. We compute this cardinality. Let $R_p$ be the $p$-adic factor of $M(\cD^\tau)$ in \eqref{eq:8.1}. In case (a), $M(\cD^\tau)$ is an infinite direct sum of countable groups with multiplicities at most $\tau$, one of them being $\tau$, and has cardinality $\tau$. Suppose that (a) fails; then $\rho=\cont$ by (D2), so $|M(\cD^\tau)|\ge\tau$. If $d_p=\cont$ for some $p$, then $|R_p|\ge|(\Zloc^{(\tau)})^{\wedge}_{p}|=\tau^{\aleph_0}$. Indeed, each quotient modulo $p^m$ of the free module has size at most $\tau$, giving the upper bound by the inverse limit. For the reverse bound, let $(e_\alpha)_{\alpha<\tau}$ be its basis. The map $(\alpha_n)_{n<\omega}\mapsto\sum_{n<\omega}p^ne_{\alpha_n}$ into the completion is injective, since a first difference at $n$ is detected modulo $p^{n+1}$. If all $d_p$ are finite and $a_{p,k}=\cont$ for infinitely many pairs, then by (D1) this happens for infinitely many primes $p$, and $|\prod_pR_p|\ge\tau^{\aleph_0}$. Since $|M(\cD^\tau)|\le\tau^{\aleph_0}$ in any case, $|M(\cD^\tau)|=\tau^{\aleph_0}$ in both situations. In the remaining case $M(\cD^\tau)$ is the direct sum of a group of cardinality $\tau$ and a product $\prod_pR'_p$, where $R'_p$ is the direct sum of $\Z_p^{\,d_p}$ and a finite group; as (a) fails, some $d_p$ is not $0$ or infinitely many $R'_p$ are not $0$, so this product has cardinality $\cont$, and $|M(\cD^\tau)|=\max(\tau,\cont)$. This proves the claim, because $\tau^{\aleph_0}=\tau$ implies $\tau\ge\cont$.

\emph{Countable models.} Let $\tau=\aleph_0$; then (b) and (c) fail. If (a) holds, then every countable model of $T$ is a direct sum $\Q^{(\beta)}\oplus\bigoplus_{p,k}C_{p^k}^{(\alpha_{p,k})}$ with $\tr{\alpha_{p,k}}=\tr{a_{p,k}}$ by Proposition~\ref{prop:15.2}. Thus $T$ has at most countably many countable models up to isomorphism, hence a countable saturated model $A$. Indeed, every complete $n$-type over $\emptyset$ is realized in a countable model by L\"owenheim--Skolem, so there are only countably many such types for each $n$. The same holds over any fixed finite tuple by considering joint types. Build an elementary chain of countable models of length $\omega$, realizing at the next stage all types over finite tuples from the current stage by compactness and L\"owenheim--Skolem. Its union is saturated. In $A$ all infinite $\alpha_{p,k}$ are equal to $\aleph_0$, and if $T$ is unbounded, then $\beta=\aleph_0$, because the types used in the proof of Lemma~\ref{lem:10.1}(d) are realized over finitely generated subgroups, whose elements are terms in finitely many generators. So $A\cong M(\cD^{\aleph_0})$. If (a) fails, then $T$ has $\cont$ many $n$-types over $\emptyset$ for some $n\le 2$, so it has no countable saturated model. Indeed, if $d_p\ne 0$, then $M(\cD)$ has a direct summand $\Z_p$, and the types of the pairs $(1,\alpha)$, $\alpha\in\Z_p$, are pairwise different, since they determine $\alpha$ modulo every $p^n$ by the formulas $p^n\mid y-mx$ $(m\in\Z)$. If all $d_p$ are $0$, then in $M(\cD^{\aleph_0})\models T$ the factor $R_p$ is nonzero for infinitely many primes $p$. Choose $x_p\in R_p\setminus pR_p$ for these primes. For each subset $S$ of them take $x^S\in\prod_pR_p$ with coordinate $x_p$ at $p\in S$ and $0$ elsewhere. Since multiplication by $p$ is invertible on each $R_q$ with $q\ne p$, we have $p\mid x^S$ exactly when $p\notin S$. Thus different sets $S$ give different types.
\end{proof}

By Proposition~\ref{prop:15.2} and Corollary~\ref{cor:15.13} below, the conditions on $\cD$ in (a) and (b) say that $T$ is $\omega$-stable and superstable, respectively. So the corollary agrees with the general relation between the existence of saturated models and the stability spectrum \cite{Har75,She90}; the proof given here uses only Theorem~\ref{thm:10.3} for uncountable $\tau$.

\subsection{The pseudofiniteness criterion via \texorpdfstring{$\lambda$--$L$}{lambda-L} tables}\label{sec:13.1}

We give the proof of (iv)$\Rightarrow$(i) in Theorem~\ref{thm:4.4} by the $\lambda$--$L$ construction. This is the argument of \cite[Theorem~5]{Zh26} in the present notation. The construction uses Lemmas~\ref{lem:4.3}, \ref{lem:9.2} and~\ref{lem:9.3}, Proposition~\ref{prop:5.3} and Szmielew's theorem, independently of Theorem~\ref{thm:4.4}.

Let $A$ be infinite with $\tr{s_p(A)}=\tr{q_p(A)}$ for every $p$. Put
\[
a^*_{p,k}=\iota(\tr{a_{p,k}(A)}),\qquad d_p=\iota(\tr{s_p(A)}),\qquad
\rho=\begin{cases}0,&A\text{ bounded},\\ \cont,&A\text{ unbounded}.\end{cases}
\]
This system is admissible. If $d_p$ is finite, Lemma~\ref{lem:4.3}(c) gives (D1). If $A$ is bounded with $mA=0$ and $e=v_p(m)$, then for $k\ge e$ the group $p^kA$ is annihilated by $m/p^e$, which is prime to $p$, so multiplication by $p$ is an automorphism of $p^kA$, its kernel and cokernel vanish, and $d_p=0$; a nonzero $a_{p,k}(A)$ requires $p^k\mid m$; and an infinite group of bounded exponent has a cyclic summand $C_{q^j}$ of infinite multiplicity. This gives (D2) and (D3).

Let $G=\prod_{n\to\cU}F_n(\cD)$. By Lemmas~\ref{lem:9.2} and~\ref{lem:9.3}, $\tr{a_{p,k}(G)}=\tr{a_{p,k}(A)}$ and $\tr{s_p(G)}=\tr{q_p(G)}=\tr{s_p(A)}=\tr{q_p(A)}$. If $A$ is bounded, so is $G$, and both exponents equal $\lcm\{p^k:a_{p,k}(A)\ne 0\}$; if $A$ is unbounded, $E_n$ makes $G$ unbounded. In the bounded case (D3) gives an infinite Ulm invariant of $G$, so in either case $G$ is infinite. By Szmielew's theorem $A\equiv G$, so $A$ is pseudofinite.\qed

\section{Examples and counterexamples}\label{sec:14}

\subsection{Finite cyclic approximations}\label{sec:14.1}

\begin{example}\label{ex:14.1}
For $F_n=C_{p^r}^{(n)}$ we have $\lambda_{p,r}(F_n)=n$ and all other $\lambda$-rows vanish. Thus $L_{p,k}(F_n)=n$ for $1\le k\le r$ and $L_{p,k}(F_n)=0$ for $k>r$, so $a_{p,r}=\cont$, $d_p=0$, $\rho=0$ and $\prod_{n\to\cU}F_n\cong C_{p^r}^{(\cont)}$ for every $\cU$. The countable group $C_{p^r}^{(\aleph_0)}$ has the same theory but is not in $\cK$.
\end{example}

\begin{example}\label{ex:14.2}
Let $F_n=C_{p^n}$. For fixed $k$, $\lambda_{p,k}(F_n)=0$ for $n>k$ and $L_{p,k}(F_n)=1$ for $n\ge k$. Hence $a_{p,k}=0$, $d_p=1$, $\rho=\cont$, and
\[
\prod_{n\to\cU}C_{p^n}\cong\Z_p\oplus\Pruf{p}\oplus\Q^{(\cont)}.
\]
By Theorem~\ref{thm:6.4}, a single cyclic summand of growing order produces one summand $\Z_p$ and one summand $\Pruf{p}$. Lemma~\ref{lem:7.1} gives the summand $\Q^{(\cont)}$ from the unbounded exponent.

The values $b_p(G)=c_p(G)=1$ can also be checked directly in $G=\prod_{n\to\cU}C_{p^n}$. The element $x=[p^{n-1}]$ has order $p$ and, for every $m$, $x=p^m[p^{n-1-m}]$ on the cofinite set $n>m$; so $x\in\Div(G)[p]$ and $c_p(G)\ge 1$. The element $y=[1]$ is not in $tG+pG$: if $y=t+pz$ with $p^rqt=0$ and $p\nmid q$, then $p^rq\cdot 1\in p^{r+1}C_{p^n}$ for $\cU$-many $n$, which fails for $n>r$ because $q$ is a unit modulo $p^n$. So $b_p(G)\ge 1$. Since $c_p\le s_p=1$ and $b_p\le q_p=1$, both equal $1$.
\end{example}

\begin{example}\label{ex:14.3}
Let $F_n=C_{p_n}$ with $p_n$ the $n$-th prime. Every fixed row is eventually $0$, while $\exp F_n\to\infty$; hence $\prod_{n\to\cU}C_{p_n}\cong\Q^{(\cont)}\cong(\R,+)$. Write $G=\prod_{n\to\cU}C_{p_n}$ and fix $m\ge 1$. If $mx=0$, then $mx_n=0$ for $\cU$-many $n$. Since only finitely many $p_n$ divide $m$, it follows that $x_n=0$ for $\cU$-many $n$. Thus $G$ is torsion-free. It is also divisible, since multiplication by $m$ is bijective on $C_{p_n}$ for $p_n\nmid m$. So $G$ is a $\Q$-vector space of cardinality $\cont$. The invariant $\rho$ cannot be read off from any fixed prime, which is why (K4) is a separate condition. The isomorphism with $(\R,+)$ is also noted in \cite[\S1]{CG26}. Similarly $\prod_{n\to\cU}\bigoplus_{j\le n}C_{p_j}\cong\prod_pC_p\oplus\Q^{(\cont)}$, since $a_{p,1}=1$ for every $p$, all $d_p=0$ and $\rho=\cont$.
\end{example}

\begin{example}\label{ex:14.4}
Let $F_n=\bigoplus_{k=1}^nC_{p^k}$. Then $\lambda_{p,k}(F_n)=1$ for $n\ge k$ and $L_{p,k}(F_n)=\max\{n-k+1,0\}$ for all $n,k\ge 1$, so $a_{p,k}=1$ for all $k$, $d_p=\cont$, $\rho=\cont$, and
\[
\prod_{n\to\cU}F_n\cong\Q^{(\cont)}\oplus\Pruf{p}^{(\cont)}\oplus\Bigl(\Zloc^{(\cont)}\oplus\bigoplus_{k\ge 1}C_{p^k}\Bigr)^{\wedge}_{p}\cong\Q^{(\cont)}\oplus\Pruf{p}^{(\cont)}\oplus\prod_{k\ge 1}C_{p^k}.
\]
For the second isomorphism let $P=\prod_kC_{p^k}$; it is algebraically compact. Each Ulm invariant $a_{p,j}(P)$ is $1$. If $x\in\bigcap_mp^mP$, every coordinate of $x$ vanishes, so $P$ is reduced and $c_p(P)=0$. For each $x=(x_k)\in tP$, choose $m$ with $p^mx=0$. Then $x_k\in p^{k-m}C_{p^k}\subseteq pC_{p^k}$ for $k>m$, so its image in $P/pP\cong\Fp^{\N}$ has finite support. Conversely, every finitely supported residue lifts to a torsion element. Thus $(tP+pP)/pP=\Fp^{(\N)}$ and $b_p(P)=\dimp\Fp^{\N}/\Fp^{(\N)}=\cont$. Theorem~\ref{thm:2.2} identifies $P$ with the reduced summand. Note that $(\bigoplus_kC_{p^k})^{\wedge}_{p}$ is \emph{not} $P$: it has $b_p=0$.
\end{example}

\begin{example}\label{ex:14.5}
The countable group $H=\bigoplus_{k\ge 1}C_{p^k}$ is pseudofinite because it has infinitely many nonzero Ulm invariants. It is reduced, torsion and unbounded, so it cannot be algebraically compact, since reduced algebraically compact torsion groups are bounded \cite[Ch.~6]{Fu15}. Its canonical representative is the group of Example~\ref{ex:14.4}, so $H\equiv\prod_{n\to\cU}F_n$ but $H\not\cong\prod_{n\to\cU}F_n$.
\end{example}

\subsection{Pseudofinite groups outside \texorpdfstring{$\cK$}{K}}\label{sec:14.2}

\begin{example}\label{ex:14.6}
For a cardinal $\kappa$ let $B_\kappa=\Z_p\oplus\Pruf{p}\oplus\Q^{(\kappa)}$. Each $B_\kappa$ is algebraically compact, with $a_{p,k}=0$ and $b_p=c_p=s_p=q_p=1$, and $\rho(B_\kappa)=\kappa$. By Theorem~\ref{thm:4.4}(v) all $B_\kappa$ are pseudofinite, and they are elementarily equivalent. But $|B_\kappa|=\max(\cont,\kappa)$ and (K4) requires $\rho=\cont$, so $B_\kappa\in\cK$ if and only if $\kappa=\cont$; then $B_{\cont}\cong\prod_{n\to\cU}C_{p^n}$ by Example~\ref{ex:14.2}. Table~\ref{tab:2} compares four of these groups.
\begin{center}
$\begin{array}{lcccc}
\toprule
 & B_0 & B_1 & B_{\aleph_0} & B_{\cont}\\
\midrule
\text{pseudofinite} & \text{yes} & \text{yes} & \text{yes} & \text{yes}\\
\text{algebraically compact} & \text{yes} & \text{yes} & \text{yes} & \text{yes}\\
b_p=c_p=s_p=q_p & \text{yes} & \text{yes} & \text{yes} & \text{yes}\\
\rho=\cont & \text{no} & \text{no} & \text{no} & \text{yes}\\
\text{in }\cK & \text{no} & \text{no} & \text{no} & \text{yes}\\
\bottomrule
\end{array}$
\captionof{table}{The groups $B_\kappa$ for $\kappa=0,1,\aleph_0,\cont$.}\label{tab:2}
\end{center}
In particular $B_0=\Z_p\oplus\Pruf{p}$ contains no copy of $\Q$: $\Z_p$ is reduced, so $\Div(B_0)=\Pruf{p}$ and $\rho(B_0)=0$, although the torsion-free rank of $\Z_p$ is $\cont$.
\end{example}

\begin{example}\label{ex:14.7}
For every infinite $\kappa$, $C_p^{(\kappa)}$ is pseudofinite and saturated: its theory is strongly minimal and its dimension equals its cardinality. It lies in $\cK$ if and only if $\kappa=\cont$, by (K2) for necessity and Example~\ref{ex:14.1} with $r=1$ for sufficiency. Thus the cardinality condition in Theorem~\ref{thm:10.7} cannot be removed, and for $\kappa>\cont$ the group $C_p^{(\kappa)}$ is a pseudofinite $\aleph_1$-saturated group with $a_{p,1}=\kappa\notin\N_0\cup\{\cont\}$.
\end{example}

\begin{example}\label{ex:14.8}
Let $B=\Pruf{p}^{(\aleph_0)}\oplus\prod_{n\ge 1}\Z_p$. It is algebraically compact. Since $s_p(B)$ and $q_p(B)$ are infinite and all invariants of $B$ at primes $q\ne p$ vanish, $B$ is pseudofinite. Yet $s_p(B)=c_p(B)=\aleph_0$ and $q_p(B)=b_p(B)=\cont$. Thus algebraic compactness and pseudofiniteness together do not force condition (K3).
\end{example}

\begin{remark}\label{rem:14.9}
Whether $A\equiv\prod_{n\to\cU}F_n$ for finite $F_n$ is decided by Theorem~\ref{thm:4.4} and does not depend on $|A|$. Whether $A\cong\prod_{n\to\cU}F_n$ is decided by Theorem~\ref{thm:12.1} and forces $|A|=\cont$ and algebraic compactness. The second implies the first; Examples~\ref{ex:14.6}, \ref{ex:14.7} and~\ref{ex:14.8} show that the converse fails even for algebraically compact or saturated groups.
\end{remark}

\subsection{The saturation spectrum at exponent \texorpdfstring{$p^2$}{p\textasciicircum 2}}\label{sec:14.3}

\begin{proposition}\label{prop:14.10}
Let $\aleph_0\le\mu\le\cont$ and $Y_\mu=C_p^{(\mu)}\oplus C_{p^2}^{(\cont)}$. All $Y_\mu$ are pseudofinite, elementarily equivalent, of cardinality $\cont$, and for every uncountable $\theta$
\[
Y_\mu\text{ is $\theta$-saturated}\iff\theta\le\mu,\qquad Y_\mu\in\cK\iff\mu=\cont.
\]
\end{proposition}

\begin{proof}
The only nonzero invariants are $a_{p,1}=\mu$ and $a_{p,2}=\cont$; the invariants $s_p$ and $q_p$ vanish; so the groups $Y_\mu$ are elementarily equivalent, are pseudofinite, and $Y_\mu\in\cK$ if and only if $\mu=\cont$. Necessity follows from (K2), and $Y_{\cont}$ is realized by $F_n=C_p^{(n)}\oplus C_{p^2}^{(n)}$.

The group $Y_\mu$ is bounded, hence algebraically compact, $s_p(Y_\mu)=q_p(Y_\mu)=0$, and its infinite invariants are $a_{p,1}=\mu$ and $a_{p,2}=\cont$. So $\sigma(Y_\mu)=\mu$, and Theorem~\ref{thm:10.3} shows that $Y_\mu$ is $\theta$-saturated if and only if $\theta\le\mu$ for uncountable $\theta$.

For $\theta=\aleph_0$, the group $Y_{\aleph_0}$ is $\aleph_0$-saturated. Embed it in $Y_{\cont}$ as a direct summand, keeping the entire $C_{p^2}^{(\cont)}$-summand. This embedding is elementary by purity, elementary equivalence and pp-elimination. Realize a type over a finite parameter set in the saturated group $Y_{\cont}$. A permutation of the basis of the $C_p^{(\cont)}$-summand fixing the supports of the parameters moves the finite support of the realization in this summand into the chosen countable subset of the basis. Extending by the identity on $C_{p^2}^{(\cont)}$ gives a realization in $Y_{\aleph_0}$.
\end{proof}

\begin{example}\label{ex:14.11}
If $\cont>\aleph_1$, then $Y_{\aleph_1}=C_p^{(\aleph_1)}\oplus C_{p^2}^{(\cont)}$ is pseudofinite, $\aleph_1$-saturated and of cardinality $\cont$, but not in $\cK$. Thus, when $\cont>\aleph_1$, the cardinal hypothesis in Theorem~\ref{thm:12.1}(IV) and Proposition~\ref{prop:10.5} cannot be replaced by the assumption $|A|=\cont$. More generally, $Y_\theta$ for $\aleph_0\le\theta<\cont$ shows that no level of saturation below $\cont$ suffices. See the proof of Proposition~\ref{prop:14.10} and Corollary~\ref{cor:10.9}.
\end{example}

\subsection{The four cardinal conditions below the continuum}\label{sec:14.4}

Example~\ref{ex:14.11} concerns an Ulm invariant. We now show that, for $\aleph_1\le\theta<\cont$, each of the four cardinal conditions in Theorem~\ref{thm:12.1}(IV) can fail while the other three hold, even for $\theta$-saturated pseudofinite groups of cardinality $\cont$. For cardinals $\beta,\gamma,\delta\ge 1$ put
\[
A(\beta,\gamma,\delta)=\bigl(\Zloc^{(\beta)}\bigr)^{\wedge}_{p}\oplus\Pruf{p}^{(\gamma)}\oplus\Q^{(\delta)}.
\]
By Theorem~\ref{thm:2.2} this is the algebraically compact group with $b_p=\beta$, $c_p=\gamma$, $\rho=\delta$ and all other invariants zero.

\begin{theorem}\label{thm:14.12}
Let $\theta$ be a cardinal with $\aleph_1\le\theta\le\cont$.
\begin{enumerate}[label=\textup{(\alph*)},topsep=5pt,itemsep=3pt,parsep=0pt]
\item If $\theta\le\beta,\gamma,\delta\le\cont$, then $A(\beta,\gamma,\delta)$ is pseudofinite, $\theta$-saturated and of cardinality $\cont$; it lies in $\cK$ if and only if $\beta=\gamma=\delta=\cont$.
\item Let $\theta<\cont$. The groups $Y_\theta$, $A(\theta,\cont,\cont)$, $A(\cont,\theta,\cont)$ and $A(\cont,\cont,\theta)$ are pseudofinite, $\theta$-saturated and of cardinality $\cont$. None lies in $\cK$. For $i=1,2,3,4$, the $i$th group fails only the $i$th of the four cardinal conditions in Theorem~\ref{thm:12.1}(IV), listed below for all primes $p$ and all $k\ge 1$.
\[
a_{p,k}\in\N_0\cup\{\cont\},\qquad b_p\in\N_0\cup\{\cont\},\qquad c_p\in\N_0\cup\{\cont\},\qquad \rho\in\N_0\cup\{\cont\}.
\]
\end{enumerate}
\end{theorem}

\begin{proof}
(a) Let $A=A(\beta,\gamma,\delta)$ and let $R=(\Zloc^{(\beta)})^{\wedge}_{p}$ be its first summand. The invariants of $A$ are $a_{p,k}=0$, $b_p=\beta$, $c_p=\gamma$, $\rho=\delta$, and all invariants at primes $q\ne p$ vanish. By Theorem~\ref{thm:4.4}(v), $A$ is pseudofinite. Since all Ulm invariants vanish, Lemma~\ref{lem:4.3}(b) gives $s_p(A)=c_p(A)=\gamma$ and $q_p(A)=b_p(A)=\beta$. As $A$ is unbounded, $\sigma(A)=\min(\beta,\gamma,\delta)\ge\theta$, so $A$ is $\theta$-saturated by Theorem~\ref{thm:10.3}. The summand $R$ contains a copy of $\Z_p$ and has cardinality at most $\beta^{\aleph_0}\le\cont$, so $|A|=\cont$. Finally, as $A$ is unbounded, conditions (K1)--(K4) hold if and only if $\beta=\gamma=\delta=\cont$, and Theorem~\ref{thm:12.1} gives the last claim.

(b) For $Y_\theta$ this is Proposition~\ref{prop:14.10} with $\mu=\theta$: its only nonzero invariants are $a_{p,1}=\theta$ and $a_{p,2}=\cont$. For the other three groups it is (a), with $b_p=\theta$, $c_p=\theta$ and $\rho=\theta$ respectively, and all other invariants in $\N_0\cup\{\cont\}$.
\end{proof}

\begin{remark}\label{rem:14.13}
Let $A$ be pseudofinite and $\theta$-saturated with $\theta\ge\aleph_1$. By Theorem~\ref{thm:12.1}, $A\in\cK$ if and only if its invariants $a_{p,k},b_p,c_p,\rho$ lie in $\N_0\cup\{\cont\}$; this uses no hypothesis beyond ZFC. If $\theta=\cont$ and $|A|=\cont$, these conditions hold automatically by Theorem~\ref{thm:10.7}. For $\theta<\cont$, Theorem~\ref{thm:14.12} shows that none of the four conditions can be omitted, even for groups of cardinality $\cont$. Under CH the case $\aleph_1\le\theta<\cont$ does not occur, which is the content of Corollary~\ref{cor:10.9}; if CH fails, it occurs for every $\theta$ with $\aleph_1\le\theta<\cont$. Without the restriction to cardinality $\cont$, none of the four conditions can be omitted in ZFC: the groups $C_p^{(\cont^+)}$ (Example~\ref{ex:14.7}), $A(\cont^+,\cont,\cont)$, $A(\cont,\cont^+,\cont)$ and $A(\cont,\cont,\cont^+)$ are pseudofinite, $\cont$-saturated and of cardinality $\cont^+$, by the proof of Theorem~\ref{thm:14.12}(a) and $(\cont^+)^{\aleph_0}=\cont^+$. None of them lies in $\cK$, and the $i$th group fails only the $i$th of the four conditions.
\end{remark}

\subsection{Independence of the conditions (K1)--(K4)}\label{sec:14.5}

Fix $p$ and let $R=\bigl(\bigoplus_{k\ge 1}C_{p^k}^{(\cont)}\bigr)^{\wedge}_{p}$. The groups $E_1,\dots,E_4$ of Example~\ref{ex:14.14} are listed in Table~\ref{tab:3}.

\begin{center}
{\small\renewcommand{\arraystretch}{1.18}%
\begin{tabularx}{\textwidth}{@{}ll>{\raggedright\arraybackslash}X@{}}
\toprule
Failing condition & Pseudofinite group of cardinality $\cont$ & Defect\\
\midrule
(K1) algebraic compactness & $E_1=\bigoplus_kC_{p^k}^{(\cont)}\oplus\Z_p^{(\cont)}\oplus\Pruf{p}^{(\cont)}\oplus\Q^{(\cont)}$ & unbounded reduced torsion summand\\
(K2) cardinal values & $E_2=C_p^{(\aleph_0)}\oplus C_{p^2}^{(\cont)}$ & $a_{p,1}=\aleph_0$\\
(K3) $b_p=c_p=s_p=q_p$ & $E_3=R\oplus\Q^{(\cont)}$ & $b_p=c_p=0$, $s_p=q_p=\cont$\\
(K4) the invariant $\rho$ & $E_4=\Z_p\oplus\Pruf{p}$ & unbounded, $\rho=0$\\
\bottomrule
\end{tabularx}}
\captionof{table}{Pseudofinite groups of cardinality $\cont$, each failing exactly one of the conditions (K1)--(K4).}\label{tab:3}
\end{center}

\begin{example}\label{ex:14.14}
Each $E_i$ is pseudofinite, has cardinality $\cont$, satisfies the three conditions other than (K$i$), and fails (K$i$).
\end{example}

\begin{proof}
At primes $q\ne p$ all invariants vanish. Each group has cardinality $\cont$, since $|R|\le\cont^{\aleph_0}=\cont$ and $|\Z_p|=\cont$.

The divisible part of $E_1$ is $\Pruf{p}^{(\cont)}\oplus\Q^{(\cont)}$ and $E_1/(tE_1+pE_1)\cong(\Z_p/p\Z_p)^{(\cont)}$, so $c_p=b_p=\rho=\cont$; each $a_{p,k}=\cont$; and $s_p=q_p=\cont$ since $c_p\le s_p\le|E_1|$ and $b_p\le q_p\le|E_1|$. It is pseudofinite by Theorem~\ref{thm:4.4}(v). The summand $\bigoplus_kC_{p^k}^{(\cont)}$ is reduced, torsion and unbounded, hence not algebraically compact, so neither is $E_1$.

$E_2$ is infinite of bounded exponent, hence algebraically compact and pseudofinite. The invariants $s_p$, $q_p$, $c_p$, $b_p$, $\rho$ vanish, but $a_{p,1}=\aleph_0\notin\N_0\cup\{\cont\}$.

$E_3$ is algebraically compact. Write $X=\bigoplus_kC_{p^k}^{(\cont)}$. The coordinate maps embed $R$ in $\prod C_{p^{h_i}}$, so $\bigcap_mp^mR=0$ and $\Div(R)=0$. A coherent family modulo $p^mX$ has limit $u_0+\sum_{m\ge 1}p^mu_m$ with $u_m\in X$, so $R=X+pR$ and $b_p(R)=0$. For each $k$ the projection onto the summand $C_{p^k}^{(\cont)}$ extends to a retraction of $R$, so $a_{p,k}(R)=\cont$; by Lemma~\ref{lem:4.2} and $|E_3|=\cont$, $s_p=q_p=\cont$. Thus (K2) holds. The group $E_3$ has unbounded exponent and $\rho(E_3)=\cont$, so it satisfies (K4). It fails (K3) because $b_p=c_p=0\ne\cont=s_p$. It is pseudofinite since infinitely many $a_{p,k}$ are nonzero.

$E_4$ is algebraically compact, with $b_p=c_p=s_p=q_p=1$ and $a_{p,k}=0$ for all $k$. Its exponent is unbounded, but $\rho=0$ by Example~\ref{ex:14.6}.
\end{proof}

None of the $E_i$ is in $\cK$, by Theorem~\ref{thm:12.1}.

\section{U-rank, asymptotic classes and MS-measurability of abelian groups}\label{sec:15}

In this section we compute the U-rank of infinite pseudofinite abelian groups with finitely many infinite layers (Theorem~\ref{thm:15.9}), describe all $N$-dimensional asymptotic classes of finite abelian groups by the rows of their $L$-tables (Theorem~\ref{thm:15.26}), prove \cite[Conjecture~4.30]{CG26} (Theorem~\ref{thm:15.19}) and determine the MS-measurable abelian groups (Theorem~\ref{thm:15.29}). These questions arise in the preprint \cite{CG26} of C\'ordoba-Caycedo and Garc\'ia, written independently of the present work, which studies pseudofinite abelian groups together with asymptotic classes of finite abelian groups. Besides the criterion \cite[Theorem~3.17]{CG26} discussed in Section~\ref{sec:1.3}, it contains a new proof that the class of finite abelian groups is a multidimensional exact class (a result of \cite[Theorem~4.2.3]{AMSW24}), a study of the classes of finite abelian groups that are $N$-dimensional asymptotic classes, ending with \cite[Conjecture~4.30]{CG26}, and a computation of SU-ranks in an appendix. We also record clarifications of some statements of \cite{CG26} which, in the form in which they appear in the first arXiv version, need an additional convention, an additional hypothesis or a corrected value. The main criterion \cite[Theorem~3.17]{CG26} and the main results of \cite[Section~4]{CG26} are not affected. Numbers of statements of \cite{CG26} refer to arXiv:2610.13770v1.

\emph{Use of AI tools.} In the work on this section the authors used the AI assistants Claude (Anthropic) and ChatGPT (OpenAI). All statements and proofs of Section~\ref{sec:15} have been checked by the authors, who take full responsibility for them.

\subsection{Szmielew invariants and pseudofiniteness}\label{sec:15.1}

We use the notation of Section~\ref{sec:2} and write $C_{p^k}$ for the cyclic group denoted $\Z(p^k)$ in \cite{CG26}. The Szmielew invariants $U(p,n;A)$, $D(p,n;A)$, $\Tf(p,n;A)$ of \cite[Definition~2.19]{CG26} are the sizes of the $\Fp$-spaces $(p^nA)[p]/(p^{n+1}A)[p]$, $(p^nA)[p]$ and $p^nA/p^{n+1}A$, whose dimensions are $a_{p,n+1}(A)$, $D_{p,n}(A)$ and $T_{p,n}(A)$. A \emph{Szmielew group} is a group
\begin{equation}\label{eq:15.1}
S=\bigoplus_p\Bigl(\bigoplus_{k\ge 1}C_{p^k}^{(\kappa_{p,k})}\oplus\Pruf{p}^{(\lambda_p)}\oplus\Zloc^{(\mu_p)}\Bigr)\oplus\Q^{(\nu)},\qquad \kappa_{p,k},\lambda_p,\mu_p,\nu\le\aleph_0.
\end{equation}
For such $S$,
\begin{equation}\label{eq:15.2}
a_{p,k}(S)=\kappa_{p,k},\qquad D_{p,n}(S)=\sum_{k>n}\kappa_{p,k}+\lambda_p,\qquad T_{p,n}(S)=\sum_{k>n}\kappa_{p,k}+\mu_p,
\end{equation}
where $\lambda_p,\mu_p$ are the multiplicities of $\Pruf{p}$ and $\Zloc$ in the notation of \cite{CG26}, not to be confused with the entries $\lambda_{p,k}(F)$ of the $\lambda$-table and with the maps $\mu_{p,k}$; and every abelian group is elementarily equivalent to a Szmielew group \cite{Szm55}, \cite[\S A.2]{Hod93}.

\begin{remark}\label{rem:15.1}
(a) \emph{Values of the invariants.} In \cite[Definition~2.19]{CG26} the invariants are introduced as cardinalities, while Szmielew's theorem, \cite[Table~1]{CG26} and \cite[Lemma~2.23]{CG26} use them with values in $\N\cup\{\infty\}$, and the sentences of \cite[Observation~2.20]{CG26} distinguish only finite values. The second reading is the one needed throughout \cite{CG26}, and it is worth stating it explicitly. If distinct infinite cardinals were retained, the implication (1)$\Rightarrow$(2) of \cite[Theorem~3.17]{CG26} would fail for uncountable groups: the group $A$ of Example~\ref{ex:4.10} is pseudofinite, but $|(p^nA)[p]|=\aleph_0$ and $|p^nA/p^{n+1}A|=\cont$ for every $n$. For the same reason \cite[Lemma~2.23]{CG26}, which states $F(\prod_{i\in I}A_i)=\sup\{\prod_{i\in J}F(A_i):J\subseteq I\text{ finite}\}=F(\bigoplus_{i\in I}A_i)$ for every Szmielew invariant $F$, is to be read in $\N\cup\{\infty\}$: for $A_i=C_{p^2}$ $(i\in\omega)$ and $F=D(p,1;\cdot)$, the group $(p\prod_iC_{p^2})[p]=\prod_ipC_{p^2}$ has cardinality $\cont$, while $(p\bigoplus_iC_{p^2})[p]$ is countable. Since an $\Fp$-space of finite dimension $r$ has $p^r$ elements, in this reading \cite[Theorem~3.17]{CG26} coincides with condition (iii) of Theorem~\ref{thm:4.4}.

(b) \emph{The range of $n$.} In \cite[Theorem~3.17]{CG26} the condition is stated for $n>0$; the case $n=0$ follows from the case $n=1$ by Lemma~\ref{lem:4.2}.

(c) \emph{The summand $\Q^{(\nu)}$.} The proof of (3)$\Rightarrow$(1) in \cite[Theorem~3.17]{CG26} uses that $\Q^{(\nu)}$, $\nu\ge 1$, is pseudofinite. This follows from Example~\ref{ex:14.3}, since $\prod_{n\to\cU}C_{p_n}\cong\Q^{(\cont)}$ and all nontrivial torsion-free divisible groups are elementarily equivalent.
\end{remark}

\subsection{The \texorpdfstring{$\omega$}{omega}-stable case}\label{sec:15.2}

\cite[Theorem~3.27]{CG26} states that $G$ is pseudofinite and $\omega$-stable if and only if $G\cong\Q^{(\beta)}\oplus\bigoplus_{i=1}^{K}C_{p_i^{n_i}}^{(\gamma_i)}$ with cardinals $\beta,\gamma_i\le\omega$. For countable $G$ this is correct; for uncountable groups the bound $\le\omega$ has to be dropped, or $\cong$ replaced by $\equiv$. For instance, $\Q^{(\aleph_1)}$ is pseudofinite and $\omega$-stable. In the next proposition we follow \cite{CG26} and count finite groups as pseudofinite.

\begin{proposition}\label{prop:15.2}
For an abelian group $G$ the following are equivalent.
\begin{enumerate}[label=\textup{(\arabic*)}]
\item $G$ is pseudofinite and $\Th(G)$ is $\omega$-stable.
\item $G\cong\Q^{(\beta)}\oplus H$ for a cardinal $\beta$ and a group $H$ of bounded exponent.
\item $G\equiv\Q^{(\beta)}\oplus\bigoplus_{i=1}^{K}C_{p_i^{n_i}}^{(\gamma_i)}$ for some $K\in\N_0$, primes $p_i$, integers $n_i\ge 1$ and cardinals $\beta,\gamma_i\le\aleph_0$.
\end{enumerate}
In particular, \cite[Theorem~3.27]{CG26} holds for countable $G$, and for arbitrary $G$ with arbitrary cardinals $\beta,\gamma_i$.
\end{proposition}

\begin{proof}
By Macintyre's theorem \cite{Mac71}, $\Th(G)$ is $\omega$-stable if and only if $G=D\oplus H$ with $D$ divisible and $H$ of bounded exponent.

(1)$\Rightarrow$(2). Write $G=D\oplus H$ as above and $D\cong\Q^{(\beta)}\oplus\bigoplus_p\Pruf{p}^{(\delta_p)}$. If $G$ is finite, then $D=0$. Otherwise fix $p$ and let $p^e$ be the largest power of $p$ dividing the exponent of $H$. For $k\ge e$ the group $p^kH$ is annihilated by an integer prime to $p$, so $(p^kH)[p]=0$ and $p^kH=p^{k+1}H$; since $p^kD=D$, we get $T_{p,k}(G)=0$ and $D_{p,k}(G)=\dimp D[p]=\delta_p$. By Theorem~\ref{thm:4.4}(iii), $\delta_p=0$. Hence $G\cong\Q^{(\beta)}\oplus H$.

(2)$\Rightarrow$(1). $\Th(G)$ is $\omega$-stable by Macintyre's theorem. We may assume that $G$ is infinite. By the Pr\"ufer--Baer theorem, $H\cong\bigoplus_{p,k}C_{p^k}^{(\alpha_{p,k})}$ with only finitely many nonzero $\alpha_{p,k}$, and $D_{p,n}(G)=\sum_{k>n}\alpha_{p,k}=T_{p,n}(G)$ as cardinals. So $G$ is pseudofinite by Theorem~\ref{thm:4.4}(iii).

(2)$\Rightarrow$(3). Replace $\beta$ and each $\alpha_{p,k}$ by its minimum with $\aleph_0$; this does not change the Szmielew invariants or the exponent behavior, so the resulting group is elementarily equivalent to $G$ by Szmielew's theorem.

(3)$\Rightarrow$(2). Let $G'$ be the group on the right of (3) and $m=\prod_ip_i^{n_i}$. Then $mG'\cong\Q^{(\beta)}$ is divisible and torsion-free. For each $j\ge 1$, the sentences $\forall x\,\exists y\ mx=jmy$ and $\forall x\,(jmx=0\to mx=0)$ hold in $G'$ and hence in $G$. Thus $mG$ is divisible and torsion-free. Hence $G=mG\oplus H$ for some subgroup $H$, and $mH\subseteq mG\cap H=0$. So $H$ has bounded exponent and $mG\cong\Q^{(\beta')}$ for some cardinal $\beta'$.
\end{proof}

In the proof of \cite[Theorem~3.27]{CG26} the vanishing of the Pr\"ufer part is derived from the absence of a summand $\Zloc$; the computation in (1)$\Rightarrow$(2) ($T_{p,k}(G)=0$ for large $k$ forces $D_{p,k}(G)=0$) makes this step explicit.

\subsection{A pseudofinite group that is not MS-measurable}\label{sec:15.3}

\begin{remark}\label{rem:15.3}
\cite[Example~4.8]{CG26} considers $A=\prod_{n\to\cU}(C_p\oplus C_{p^2}\oplus\dots\oplus C_{p^n})$, which is the group of Example~\ref{ex:14.4}. Each factor has exactly one cyclic summand of order $p^k$ for every $k\le n$, and ``$a_{p,k}=1$'' is a first-order statement; hence $a_{p,k}(A)=1$ for every $k\ge 1$, i.e.\ $U(p,n;A)=p$ for all $n$, while \cite[Table~3]{CG26} lists the value $1$. The values $D(p,n;A)=\Tf(p,n;A)=\infty$ in \cite[Table~3]{CG26} are correct. By Example~\ref{ex:14.5}, $A\equiv\bigoplus_{k\ge 1}C_{p^k}$. Furthermore, $A\not\equiv(\Pruf{p}\oplus\Zloc)^{(\aleph_0)}$, since the sentence $\exists x\,(px=0\wedge x\ne 0\wedge\neg\exists y\ py=x)$ holds in every factor, hence in $A$, and fails in $(\Pruf{p}\oplus\Zloc)^{(\aleph_0)}$. By Example~\ref{ex:14.4}, $A\cong\Q^{(\cont)}\oplus\Pruf{p}^{(\cont)}\oplus\prod_{k\ge 1}C_{p^k}$. The conclusion of \cite[Example~4.8]{CG26} is unchanged. The group $A$ is pseudofinite and $T_{p,n}(A)$ is infinite for every $n$. By Corollary~\ref{cor:15.13}, $A$ is not superstable and hence not MS-measurable. As observed in \cite{CG26}, pseudofiniteness alone does not characterize the MS-measurable abelian groups, so \cite[Remark~4.14]{Kes14} does not hold in general. Theorem~\ref{thm:15.29} identifies superstability as the additional condition.
\end{remark}

\subsection{Forking and chains of pp-definable subgroups}\label{sec:15.4}

Every complete theory of abelian groups is stable \cite{Bau76,Pre88}, so SU-rank and Lascar's U-rank coincide; we write $\Ur$. Let $A$ be an abelian group, $T=\Th(A)$ and $\MM$ a monster model of $T$. In this and the next subsection a \emph{pp-definable subgroup} is one defined by a pp-formula $\varphi(x)$ in one variable without parameters; we identify it with its interpretation in $\MM$. Put $\Ur(A)=\sup\{\Ur(\pi):\pi\in S_1(M),\ M\models T\}$. We use only the following basic facts of stability theory \cite{Pil96}: a type over a model has a nonforking extension to every larger set, of the same U-rank; $\Ur(\pi)\ge\alpha+1$ if and only if $\pi$ has a forking extension of U-rank at least $\alpha$; a type that contains a formula dividing over $M$ forks over $M$; and a type over $N\supseteq M$ that is finitely satisfiable in $M$ does not fork over $M$. For ranks of modules and chains of pp-definable subgroups see \cite{Pre88,Zie84}; we give a self-contained proof of the finite case needed here. The dp-rank of abelian groups was computed in terms of similar invariants by Halevi and Palac\'in \cite{HP19}.

\begin{definition}\label{def:15.4}
For an abelian group $A$ let $\ell(A)\in\N_0\cup\{\infty\}$ be the supremum of all $d$ for which there are pp-definable subgroups $H_0>H_1>\dots>H_d$ of $A$ with $[H_i:H_{i+1}]$ infinite for all $i<d$.
\end{definition}

Since ``$[\varphi(A):\psi(A)]\ge j$'' is expressed by a sentence, $\ell(A)$ depends only on $\Th(A)$.

\begin{lemma}\label{lem:15.5}
Let $H_0>H_1>\dots>H_d$ be pp-definable subgroups with all indices $[H_i:H_{i+1}]$ infinite. Then there are a model $M$ and a type $\pi\in S_1(M)$ containing ``$x\in H_0$'' with $\Ur(\pi)\ge d$.
\end{lemma}

\begin{proof}
Induction on $d$; the case $d=0$ is trivial. Let $d\ge 1$. By induction for $H_1>\dots>H_d$ there are $M$ and $\pi_1\in S_1(M)$ containing ``$x\in H_1$'' with $\Ur(\pi_1)\ge d-1$. Since $[H_0:H_1]$ is infinite, by compactness there is $c\in H_0$ with $c\notin m+H_1$ for all $m\in M$.

\emph{Claim: the formula $x-c\in H_1$ divides over $M$.} Suppose some $\chi(x)\in\tp(c/M)$ had realizations in only finitely many, say $j$, cosets of $H_1$. This is expressed by a sentence with parameters in $M$, so there are $m_1,\dots,m_j\in M$ with $\chi(\MM)\subseteq\bigcup_i(m_i+H_1)$, contradicting the choice of $c$. Hence, by compactness, $\tp(c/M)$ has realizations in infinitely many pairwise distinct cosets of $H_1$, and by Ramsey's theorem and compactness there is an $M$-indiscernible sequence $(c_i)_{i<\omega}$ of realizations of $\tp(c/M)$ in pairwise distinct cosets. The set $\{x-c_i\in H_1:i<\omega\}$ is $2$-inconsistent, which proves the claim.

Let $N\succeq M$ contain $c$, let $a$ realize a nonforking extension of $\pi_1$ to $N$, and put $b=a+c$. Translation by $c$ is an $N$-definable bijection, so $\Ur(\tp(b/N))=\Ur(\tp(a/N))=\Ur(\pi_1)\ge d-1$. Since $a\in H_1$, the type $\tp(b/N)$ contains $x-c\in H_1$ and therefore forks over $M$. Hence $\Ur(\tp(b/M))\ge d$, and $b\in H_0$.
\end{proof}

For a model $M$ and $\pi\in S_1(M)$ let $\cH(\pi)$ be the set of pp-definable subgroups $H$ such that $\pi$ contains $x-m\in H$ for some $m\in M$. If $\pi$ contains $x-m\in H$ and $x-m'\in H'$, then $(m+H)\cap(m'+H')$ is a nonempty $M$-definable set, so it is $m''+(H\cap H')$ for some $m''\in M$. Thus $\cH(\pi)$ is closed under finite intersections.

\begin{lemma}\label{lem:15.6}
Let $M\preceq N$ be models of $T$, $\pi\in S_1(M)$ and $\pi'\in S_1(N)$ with $\pi\subseteq\pi'$. If $\pi'$ forks over $M$, then there is $H\in\cH(\pi')$ such that $[H':H'\cap H]$ is infinite for every $H'\in\cH(\pi)$.
\end{lemma}

\begin{proof}
Assume that for every $H\in\cH(\pi')$ there is $H'\in\cH(\pi)$ with $[H':H'\cap H]$ finite. We show that $\pi'$ is finitely satisfiable in $M$. We use the following observation several times: if $K\le L$ are pp-definable with $[L:K]=j$ finite, then, since $M\preceq\MM$, the group $L(M)$ contains representatives of all $j$ cosets of $K$ in $L$.

Let $\theta(x)\in\pi'$. By the Baur--Monk theorem \cite{Bau76}, \cite[\S A.1]{Hod93}, $\theta$ is equivalent to a Boolean combination of formulas $x-c_i\in H_i$ $(i\le s)$ with $c_i\in N$ and $H_i$ pp-definable. Indeed, $T$ decides the sentences, and a pp-formula with parameters in $N$ defines either the empty set or a coset of a pp-definable subgroup with a representative in $N$. Let $P=\{i:(x-c_i\in H_i)\in\pi'\}$. The formula
\[
\chi(x)=\bigwedge_{i\in P}x-c_i\in H_i\ \wedge\ \bigwedge_{i\notin P}x-c_i\notin H_i
\]
belongs to $\pi'$ and implies $\theta$. Its positive part defines a coset $c+H$ with $c\in N$ and $H=\bigcap_{i\in P}H_i\in\cH(\pi')$. If $P=\emptyset$, then $H$ is the whole group. Fix a realization $b$ of $\pi'$.

By assumption there are $H'\in\cH(\pi)$ and $m\in M$ with $(x-m\in H')\in\pi$ and $[H':H'\cap H]$ finite. Then $b-m\in H'$, so by the observation $b-m\in m_1+(H'\cap H)$ for some $m_1\in M$, and $c+H=m'+H$ with $m'=m+m_1\in M$.

Let $Q$ be the set of $i\notin P$ such that $(c_i+H_i)\cap(m'+H)\ne\emptyset$ and $[H:H\cap H_i]$ is finite, and let $R$ be the set of $i\notin P$ such that this intersection is nonempty and $[H:H\cap H_i]$ is infinite. Put $H^*=H\cap\bigcap_{i\in Q}H_i$, a subgroup of finite index in $H$. By the observation, $b\in m''+H^*$ for some $m''\in M$ with $m''+H^*\subseteq m'+H$. For $i\in Q$ the coset $m''+H^*$ lies in a single coset of $H_i$, which contains $b$ and is therefore different from $c_i+H_i$. Hence
\[
\chi(\MM)\supseteq(m''+H^*)\setminus\bigcup_{i\in R}(c_i+H_i).
\]
For $i\in R$ the set $(c_i+H_i)\cap(m''+H^*)\cap M$ is empty or a coset of $(H_i\cap H^*)(M)$, and $[H^*(M):(H_i\cap H^*)(M)]$ is infinite because $M\preceq\MM$. B.\,H.~Neumann's lemma \cite{Neu54} says that finitely many cosets of subgroups of infinite index cannot cover a group. Hence there is $m_0\in m''+H^*(M)$ outside $\bigcup_{i\in R}(c_i+H_i)$. Then $m_0\in M$ satisfies $\chi$, hence $\theta$.
\end{proof}

\begin{theorem}\label{thm:15.7}
Let $A$ be an abelian group and $d\in\N_0$. There is a $1$-type over a model of $\Th(A)$ of U-rank at least $d$ if and only if $d\le\ell(A)$. In particular, if $\ell(A)$ is finite, then $\Th(A)$ is superstable and $\Ur(A)=\ell(A)$.
\end{theorem}

\begin{proof}
If $d\le\ell(A)$, such a type exists by Lemma~\ref{lem:15.5}. For the converse we prove by induction on $d$: if $\pi\in S_1(M)$, $H\in\cH(\pi)$ and $\Ur(\pi)\ge d$, then there are pp-definable subgroups $H=H_0>H_1>\dots>H_d$ with all indices infinite. For $d=0$ there is nothing to prove. Let $\Ur(\pi)\ge d+1$. Then $\pi$ has a forking extension of U-rank $\ge d$; passing to a nonforking extension of the latter, we obtain $N\succeq M$ and $\pi'\in S_1(N)$, $\pi'\supseteq\pi$, forking over $M$, with $\Ur(\pi')\ge d$. By Lemma~\ref{lem:15.6} there is $K\in\cH(\pi')$ with $[H:H\cap K]$ infinite. Then $H_1=H\cap K\in\cH(\pi')$, and the induction hypothesis applied to $\pi'$ and $H_1$ gives $H_1>\dots>H_{d+1}$.

Applying this with $H$ the whole group, defined by $x=x$, we get $d\le\ell(A)$ whenever $\Ur(\pi)\ge d$. If $\ell(A)$ is finite, every $1$-type has ordinal U-rank at most $\ell(A)$, so the stable theory $\Th(A)$ is superstable, and $\Ur(A)=\ell(A)$.
\end{proof}

\subsection{Computation of the U-rank}\label{sec:15.5}

\begin{lemma}\label{lem:15.8}
Let $p$ be a prime, $J\subset\N$ a nonempty finite set, $N=\max J$, $r=\sum_{k\in J}k$ and $B=\bigoplus_{k\in J}C_{p^k}^{(\aleph_0)}$. There are pp-formulas $\chi_0(x),\dots,\chi_r(x)$ such that, in every abelian group, $\chi_i$ implies $\chi_{i+1}$ and $p^Nx=0$, and
\[
0=\chi_0(B)<\chi_1(B)<\dots<\chi_r(B)=B,\qquad \chi_{i+1}(B)/\chi_i(B)\cong C_p^{(\aleph_0)}.
\]
\end{lemma}

\begin{proof}
Let $\fB=\{(h,c)\in\N_0^2:h+c+1\in J\}$, so $|\fB|=r$; for $k\in J$ we call $\fB_k=\{(h,c)\in\fB:h+c+1=k\}$ the $k$th column, and the pair $(h,c)\in\fB_k$ corresponds to the quotient $p^hC_{p^k}/p^{h+1}C_{p^k}$. Order $\fB$ by $(h,c)\preceq(h',c')$ if and only if $h\le h'$ and $c\ge c'$. For $a\ge 0$ and $b\ge 1$ let $\gamma_{a,b}(x)$ be the pp-formula $p^a\mid x\wedge p^bx=0$. For $k\ge 1$,
\[
\gamma_{a,b}(C_{p^k})=p^aC_{p^k}\cap C_{p^k}[p^b]=p^jC_{p^k},\qquad j=\max\{\min(a,k),\,k-b,\,0\},
\]
so for $0\le h<k$ we have $p^hC_{p^k}\subseteq\gamma_{a,b}(C_{p^k})$ if and only if $h\ge a$ and $k-1-h\le b-1$. Thus $\gamma_{a,c+1}(C_{p^k})$ consists of the sections $(h',c')$ of column $k$ with $(h',c')\succeq(a,c)$.

For an up-set $S\subseteq\fB$ let $\chi_S$ be the pp-formula defining the sum $\sum_{(a,c)\in S}\gamma_{a,c+1}$, with $\chi_\emptyset$ the formula $x=0$. Since $S$ is an up-set, for $k\in J$ and $0\le h<k$ we have $p^hC_{p^k}\subseteq\chi_S(C_{p^k})$ if and only if $(h,k-1-h)\in S$. Within a column the sections $(h,k-1-h)$, $0\le h<k$, form a chain increasing with $h$, so $S$ meets column $k$ in a final segment $\{h\ge j_k(S)\}$ with $j_k(S)=k$ for the empty segment, and since pp-formulas commute with direct sums,
\[
\chi_S(B)=\bigoplus_{k\in J}\bigl(p^{j_k(S)}C_{p^k}\bigr)^{(\aleph_0)},\qquad \sum_{k\in J}\bigl(k-j_k(S)\bigr)=|S|.
\]
Enumerate $\fB=\{\beta_1,\dots,\beta_r\}$ so that $\beta_i\succeq\beta_j$ implies $i\le j$; then every $S_i=\{\beta_1,\dots,\beta_i\}$ is an up-set. Put $\chi_i=\chi_{S_i}$. Clearly $\chi_i$ implies $\chi_{i+1}$, and each $\gamma_{a,c+1}$ with $(a,c)\in\fB$ implies $p^Nx=0$ because $c+1\le N$. Passing from $S_i$ to $S_{i+1}$ lowers exactly one $j_k$ by $1$, so $\chi_{i+1}(B)/\chi_i(B)\cong C_p^{(\aleph_0)}$.
\end{proof}

For an abelian group $A$ put
\begin{gather*}
\Sigma(A)=\{(p,n):T_{p,n}(A)\ge\aleph_0\},\qquad \Sigma^*(A)=\Sigma(A)\cup\{(p,n):D_{p,n}(A)\ge\aleph_0\},\\
\cI(A)=\{(p,k):k\ge 1,\ a_{p,k}(A)\ge\aleph_0\}.
\end{gather*}
Thus $\Sigma(A)$ is the set used in \cite[Theorem~4.7]{CG26}, and $\cI(A)$ is the set of pairs at which the Ulm invariant is infinite. By Lemma~\ref{lem:4.2}, $(p,k)\in\cI(A)$ implies $(p,k-1)\in\Sigma(A)$, and if $A$ is pseudofinite then $\Sigma^*(A)=\Sigma(A)$ by Theorem~\ref{thm:4.4}(iii). When $\cI(A)$ is finite, let $n_p(A)=\max\{k:(p,k)\in\cI(A)\}$, with $n_p(A)=0$ if there is no such $k$, and put
\[
e(A)=\prod_pp^{n_p(A)},\qquad \varepsilon(A)=\begin{cases}1,&e(A)A\text{ is infinite},\\ 0,&\text{otherwise}.\end{cases}
\]

\begin{theorem}\label{thm:15.9}
Let $A$ be an infinite abelian group such that $\Sigma^*(A)$ is finite. Then $\cI(A)$ is finite, $\Th(A)$ is superstable, and
\[
\Ur(A)=\sum_{(p,k)\in\cI(A)}k\;+\;\varepsilon(A).
\]
In particular, this holds for every infinite pseudofinite abelian group $A$ with $\Sigma(A)$ finite.
\end{theorem}

\begin{proof}
Let $S\equiv A$ be a Szmielew group as in \eqref{eq:15.1}. Since $\Sigma^*(A)$ is finite, for every $p$ there is $n$ with $D_{p,n}(S)$ and $T_{p,n}(S)$ finite, so by \eqref{eq:15.2} $\lambda_p,\mu_p<\aleph_0$ and $\kappa_{p,k}=0$ for all but finitely many $k$. Moreover $\cI(A)=\{(p,k):\kappa_{p,k}=\aleph_0\}$ is finite. Write $S=B\oplus C$ with
\[
B=\bigoplus_{(p,k)\in\cI(A)}C_{p^k}^{(\aleph_0)},
\]
and $C$ the sum of the remaining summands. Then $C[p]$ and $C/pC$ are finite for every prime $p$, hence $C[m]$ and $C/mC$ are finite for every $m\ge 1$. A pp-formula in one variable is equivalent to a finite conjunction of formulas $jx=0$ and $p^i\mid jx$ \cite[Lemma~2.14]{CG26}. If a conjunct $jx=0$ with $j\ne 0$ occurs, the subgroup defined by the formula lies in $C[j]$ and is finite. Otherwise it contains some $mC$ and thus has finite index in $C$. Put $e=e(A)$. This is the exponent of $B$, so $eS=eC\cong C/C[e]$, and therefore $\varepsilon(A)=1$ if and only if $C$ is infinite. Let $r=\sum_{(p,k)\in\cI(A)}k$. By Theorem~\ref{thm:15.7} it suffices to show $\ell(S)=r+\varepsilon(A)$.

\emph{Upper bound.} For a pp-formula $\varphi$ and $(p,k)\in\cI(A)$ write $\varphi(C_{p^k})=p^{j_{p,k}(\varphi)}C_{p^k}$ with $0\le j_{p,k}(\varphi)\le k$, taking $k$ for the zero subgroup. Put $w(\varphi)=\sum_{(p,k)\in\cI(A)}j_{p,k}(\varphi)\in[0,r]$. Let $\varphi_0(S)>\dots>\varphi_d(S)$ be a chain with infinite indices. Since $\varphi(B\oplus C)=\varphi(B)\oplus\varphi(C)$,
\[
[\varphi_i(S):\varphi_{i+1}(S)]=[\varphi_i(B):\varphi_{i+1}(B)]\cdot[\varphi_i(C):\varphi_{i+1}(C)].
\]
If the first factor is infinite, then $w(\varphi_{i+1})>w(\varphi_i)$; this happens for at most $r$ indices $i$. If the second factor is infinite, then $\varphi_i(C)$ has finite index in $C$ and $\varphi_{i+1}(C)$ is finite; this happens for at most one $i$, and for none if $C$ is finite. Hence $d\le r+\varepsilon(A)$.

\emph{Lower bound.} Let $p_1,\dots,p_s$ be the primes occurring in $\cI(A)$ and let $\chi^{(i)}_0,\dots,\chi^{(i)}_{r_i}$ be the formulas of Lemma~\ref{lem:15.8} for $p_i$ and $J_i=\{k:(p_i,k)\in\cI(A)\}$; thus $r=r_1+\dots+r_s$. For $1\le i\le s$ and $0\le k\le r_i$ let $L_{i,k}$ be the pp-definable subgroup $\sum_{j<i}\chi^{(j)}_{r_j}(S)+\chi^{(i)}_k(S)$. Since $\chi^{(i)}_k$ implies $p_i^{n_{p_i}(A)}x=0$, its value on the $p_j$-component of $B$ is $0$ for $j\ne i$, and its value on $C$ is finite. Therefore the groups $L_{i,k}$, ordered lexicographically and with the repetitions $L_{i,r_i}=L_{i+1,0}$ omitted, form a strictly increasing chain from $L_{1,0}=0$ to $L_{s,r_s}$ with $r$ steps, all of infinite index, and $L_{s,r_s}=B\oplus F$ with $F\le C$ finite. If $C$ is infinite, $S>L_{s,r_s}$ is one more step of infinite index. Hence $\ell(S)\ge r+\varepsilon(A)$. If $\cI(A)=\emptyset$, then $S=C$ is infinite and the chain $S>0$ gives $\ell(S)\ge 1=\varepsilon(A)$.
\end{proof}

For an infinite abelian group $A$ with $\Sigma(A)=\{(p_1,n_1),\dots,(p_m,n_m)\}$ finite, \cite[Definition~5.3]{CG26} sets $t=\lcm(p_1^{n_1+1},\dots,p_m^{n_m+1})$, with $t=1$ if $\Sigma(A)=\emptyset$. We write $\rhoCG(A)$ for the invariant denoted by $\rho(A)$ there. Then $\rhoCG(A)=|\Sigma(A)|+1$ if $tA$ is infinite and $\rhoCG(A)=|\Sigma(A)|$ otherwise. The assertion of \cite[Theorem~5.4]{CG26} is that $\SU(A)\ge\rhoCG(A)$, with equality if $A$ is pseudofinite.

\begin{corollary}\label{cor:15.10}
Let $A$ be an infinite pseudofinite abelian group with $\Sigma(A)$ finite. Then $\Sigma(A)=\{(p,n):0\le n<n_p(A)\}$, the integer $t$ of \cite{CG26} equals $e(A)$, and
\[
\Ur(A)-\rhoCG(A)=\sum_{(p,k)\in\cI(A)}k-\sum_pn_p(A)\ \ge 0.
\]
Equality $\Ur(A)=\rhoCG(A)$ holds if and only if for every prime $p$ at most one Ulm invariant $a_{p,k}(A)$ is infinite.
\end{corollary}

\begin{proof}
With the notation of the proof of Theorem~\ref{thm:15.9}, \eqref{eq:15.2} gives $T_{p,n}(A)\ge\aleph_0$ if and only if $\kappa_{p,k}=\aleph_0$ for some $k>n$, i.e.\ if and only if $n<n_p(A)$. So $|\Sigma(A)|=\sum_pn_p(A)$ and $t=\prod_pp^{n_p(A)}=e(A)$. Finally $\sum_{k:(p,k)\in\cI(A)}k\ge n_p(A)$, with equality exactly when there is at most one such $k$.
\end{proof}

\begin{example}\label{ex:15.11}
Let $A=C_p^{(\aleph_0)}\oplus C_{p^2}^{(\aleph_0)}$. It has bounded exponent, so it is pseudofinite; it is elementarily equivalent to the infinite ultraproducts of the groups $H_{2,t}=C_p^{\,t}\oplus C_{p^2}^{\,t}$ of \cite[Example~4.29]{CG26}. Here $\Sigma(A)=\{(p,0),(p,1)\}$, $t=p^2$ and $tA=0$, so $\rhoCG(A)=2$, whereas $\cI(A)=\{(p,1),(p,2)\}$ and $\Ur(A)=1+2=3$ by Theorem~\ref{thm:15.9}. Directly, $A>A[p]>pA>0$ is a chain of pp-definable subgroups with $A/A[p]\cong A[p]/pA\cong pA\cong C_p^{(\aleph_0)}$. More generally, for $A_m=\bigoplus_{i=1}^mC_{p^i}^{(\aleph_0)}$ one gets $\rhoCG(A_m)=m$ and $\Ur(A_m)=m(m+1)/2$. For $m=2$ the value $3$ agrees with the dimension $N+1$ of $\{C_p^{\,t}\oplus C_{p^N}^{\,t}:t\ge 1\}$ at $N=2$ as computed in \cite[Example~4.29]{CG26} and Corollary~\ref{cor:15.22}.
\end{example}

\begin{remark}\label{rem:15.12}
In the proof of the upper bound in \cite[Theorem~5.4]{CG26}, each infinite section $H_i/H_{i+1}$ of a chain of definable subgroups is assigned a pair of $\Sigma(A)$, and different sections are assigned different pairs. By Lemma~\ref{lem:4.2}, $T_{p,n}=a_{p,n+1}+T_{p,n+1}$, so one pair may account for several infinite sections. In Example~\ref{ex:15.11} the section $A[p]/pA$ is infinite because $a_{p,1}(A)$ is infinite, and this is not recorded separately by $\Sigma(A)$. The lower bound $\SU(A)\ge\rhoCG(A)$ of \cite[Theorem~5.4]{CG26} is correct; it also follows from Lemma~\ref{lem:15.5} applied to the chain used in its proof.
\end{remark}

\begin{corollary}\label{cor:15.13}
Let $A$ be an infinite pseudofinite abelian group. If $\Sigma(A)$ is finite, then $\Th(A)$ is superstable of finite U-rank, given by Theorem~\ref{thm:15.9}. If $\Sigma(A)$ is infinite, then $\Th(A)$ is not superstable.
\end{corollary}

\begin{proof}
The first part is Theorem~\ref{thm:15.9}; the second is one direction of Rogers' theorem \cite{Rog77}, see \cite[Theorem~4.7]{CG26}. Directly: if $T_{p,n}(A)$ is infinite for infinitely many $n$ and some $p$, it is infinite for all $n$, and $A>pA>p^2A>\cdots$ is a chain of pp-definable subgroups with infinite indices; otherwise there are infinitely many primes $p_1,p_2,\dots$ with $T_{p_i,0}(A)$ infinite, and $A>p_1A>p_1p_2A>\cdots$ is such a chain, because $mA/mpA\cong A/pA$ for $p\nmid m$. An infinite descending chain $H_0>H_1>\cdots$ of definable subgroups, each of infinite index in its predecessor, is incompatible with superstability \cite{Pil96}: for every infinite cardinal $\kappa$ there are, by compactness, a model and elements $a_\eta$ $(\eta\in\kappa^{<\omega})$ in it such that for $\eta\in\kappa^n$ the cosets $a_{\eta^\frown i}+H_{n+1}$ $(i<\kappa)$ are pairwise distinct and contained in $a_\eta+H_n$; the branches of this tree give $\kappa^{\aleph_0}$ types over the $\kappa$ parameters $a_\eta$, so the theory is not stable in any $\kappa$ with $\kappa^{\aleph_0}>\kappa$. By K\"onig's theorem this happens at every singular cardinal of countable cofinality. Such cardinals are arbitrarily large, whereas a superstable theory is stable in every sufficiently large cardinal \cite{She90}.
\end{proof}

Thus the conclusion of \cite[Corollary~5.8]{CG26} holds as stated. The hypothesis that $\Sigma^*(A)$, and not only $\Sigma(A)$, is finite cannot be dropped in Theorem~\ref{thm:15.9}: for $A=\Pruf{p}^{(\aleph_0)}$ we have $\Sigma(A)=\emptyset$, but $\ell(A)=\infty$ because of the chains $A>A[p^j]>A[p^{j-1}]>\dots>0$, so $\Ur(A)$ is not finite by Theorem~\ref{thm:15.7} (cf.\ \cite[Example~5.7]{CG26}).

\subsection{Asymptotic classes of finite abelian groups}\label{sec:15.6}

We use the definition of Elwes \cite{Elw07}; by \cite[Lemma~2.2]{Elw07} it suffices to consider formulas $\varphi(x,\bar y)$ with a single variable $x$ (cf.\ \cite[Definition~4.9]{CG26}).

\begin{definition}\label{def:15.14}
Let $N\ge 1$. A class $\cC$ of finite $L$-structures is an \emph{$N$-dimensional asymptotic class} if for every $L$-formula $\varphi(x,\bar y)$:
\begin{enumerate}[label=\textup{(\roman*)}]
\item there are a finite set $\Delta\subset(\{0,\dots,N\}\times\R_{>0})\cup\{(0,0)\}$ and a partition $\{\Phi_{(d,\mu)}:(d,\mu)\in\Delta\}$ of the set of pairs $(M,\bar a)$ with $M\in\cC$ and $\bar a\in M^{|\bar y|}$ such that
\[
\bigl||\varphi(M,\bar a)|-\mu|M|^{d/N}\bigr|=o\bigl(|M|^{d/N}\bigr)\quad\text{as }|M|\to\infty,\ (M,\bar a)\in\Phi_{(d,\mu)};
\]
\item each $\Phi_{(d,\mu)}$ is definable: there is a formula $\psi_{(d,\mu)}(\bar y)$ with $(M,\bar a)\in\Phi_{(d,\mu)}$ if and only if $M\models\psi_{(d,\mu)}(\bar a)$.
\end{enumerate}
\end{definition}

By \cite[Corollary~2.8]{Elw07} (see \cite[Theorem~4.10]{CG26}), every infinite ultraproduct of members of an $N$-dimensional asymptotic class is supersimple of SU-rank at most $N$. For a finite abelian group $G$ the Ulm invariant $a_{p,k}(G)$ is the number of cyclic summands of order $p^k$ in a decomposition of $G$, and $r_p(G)=\dimp G[p]=\sum_ka_{p,k}(G)$ is the \emph{$p$-rank} of $G$. The following counting formula is implicit in the proof of \cite[Proposition~4.6]{CG26}.

\begin{lemma}\label{lem:15.15}
Let $\varphi(x,\bar y)$ be a formula of the language of groups. There are pp-formulas $\theta_1(x,\bar y),\dots,\theta_s(x,\bar y)$ and sentences $\sigma_1,\dots,\sigma_u$ with the following property. For $S\subseteq\{1,\dots,s\}$ let $\theta_S=\bigwedge_{i\in S}\theta_i$, with $\theta_\emptyset$ given by $x=x$. Then for every finite abelian group $G$ and every $\bar a$,
\[
|\varphi(G,\bar a)|=\sum_{S\subseteq\{1,\dots,s\}}c_S(G)\,\delta_S(G,\bar a)\,|\theta_S(G,\bar 0)|,
\]
where $\delta_S(G,\bar a)=1$ if $G\models\exists x\,\theta_S(x,\bar a)$ and $\delta_S(G,\bar a)=0$ otherwise, and the integers $c_S(G)$, $|c_S(G)|\le 2^s$, depend only on the truth values of $\sigma_1,\dots,\sigma_u$ in $G$.
\end{lemma}

\begin{proof}
By the Baur--Monk theorem \cite{Bau76}, $\varphi$ is equivalent in all abelian groups to a Boolean combination $\beta$ of pp-formulas $\theta_1,\dots,\theta_s$ and sentences $\sigma_1,\dots,\sigma_u$. For $T\subseteq\{1,\dots,s\}$ let $X_T(G,\bar a)$ be the set of $x\in G$ with $G\models\theta_i(x,\bar a)$ exactly for $i\in T$. Then $\varphi(G,\bar a)$ is the disjoint union of the sets $X_T(G,\bar a)$ over the family $\cT(G)$ of those $T$ for which $\beta$ is true; $\cT(G)$ depends only on the truth values of the $\sigma_j$ in $G$. By inclusion--exclusion, $|X_T(G,\bar a)|=\sum_{S\supseteq T}(-1)^{|S\setminus T|}|\theta_S(G,\bar a)|$, and $|\theta_S(G,\bar a)|=\delta_S(G,\bar a)|\theta_S(G,\bar 0)|$ because a pp-formula with parameters defines the empty set or a coset. So $c_S(G)=\sum_{T\in\cT(G),\,T\subseteq S}(-1)^{|S\setminus T|}$.
\end{proof}

\begin{theorem}\label{thm:15.16}
Let $\cC$ be a class of finite abelian groups such that $R_p=\sup_{G\in\cC}r_p(G)$ is finite for every prime $p$. Then $\cC$ is a $1$-dimensional asymptotic class.
\end{theorem}

\begin{proof}
For $G\in\cC$ and $m\ge 1$,
\[
|G/mG|=|G[m]|=\prod_{p\mid m}|G[p^{v_p(m)}]|\le\prod_{p\mid m}p^{v_p(m)R_p}.
\]
Let $\psi(x)$ be a pp-formula, written as a conjunction of formulas $jx=0$ and $p^i\mid jx$ \cite[Lemma~2.14]{CG26}. If a conjunct $jx=0$ with $j\ne 0$ occurs, call $\psi$ \emph{small}; then $|\psi(G)|\le|G[j]|$ is bounded on $\cC$. Otherwise call $\psi$ \emph{large}; then $\psi(G)\supseteq mG$ for a suitable $m\ge 1$ depending only on $\psi$, so $[G:\psi(G)]$ is bounded on $\cC$.

Let $\varphi(x,\bar y)$ be given and take $\theta_i,\sigma_j$ as in Lemma~\ref{lem:15.15}. For $G\in\cC$ and $\bar a$ let $\tau(G,\bar a)$ consist of: the truth values of the $\sigma_j$ in $G$; the values $\delta_S(G,\bar a)$; the orders $o_S=|\theta_S(G,\bar 0)|$ for small $\theta_S(x,\bar 0)$; and the indices $i_S=[G:\theta_S(G,\bar 0)]$ for large $\theta_S(x,\bar 0)$. By the previous paragraph, $\tau$ takes only finitely many values on $\cC$, and each condition $\tau(G,\bar a)=\tau_0$ is expressed by a formula $\psi_{\tau_0}(\bar y)$. By Lemma~\ref{lem:15.15},
\[
|\varphi(G,\bar a)|=\mu(\tau)|G|+c(\tau),\qquad \mu(\tau)=\sum_{S\ \text{large}}\frac{c_S\delta_S}{i_S}\in\Q,\qquad c(\tau)=\sum_{S\ \text{small}}c_S\delta_So_S\in\Z,
\]
where $\tau=\tau(G,\bar a)$. Assign to $\tau$ the pair $(1,\mu(\tau))$ if $\mu(\tau)>0$; the pair $(0,c(\tau))$ if $\mu(\tau)=0$ and $c(\tau)>0$; and $(0,0)$ otherwise. If $\mu(\tau)<0$, or $\mu(\tau)=0$ and $c(\tau)<0$, then $\tau$ is realized only in groups of bounded order, because $|\varphi(G,\bar a)|\ge 0$. Letting $\Phi_{(d,\mu)}$ be the union of the classes of those $\tau$ to which $(d,\mu)$ is assigned, conditions (i) and (ii) of Definition~\ref{def:15.14} hold with $N=1$: the error term is $|c(\tau)|=O(1)$ for $d=1$, and it is $0$ for $d=0$ and $|G|$ large.
\end{proof}

\begin{corollary}\label{cor:15.17}
For every $r\ge 1$ the class of finite abelian groups generated by at most $r$ elements, i.e.\ with $L_{p,1}(F)\le r$ for all $p$ in the notation of Section~\ref{sec:3}, is a $1$-dimensional asymptotic class.
\end{corollary}

For $r=1$ this is the theorem of Macpherson and Steinhorn on finite cyclic groups \cite[Theorem~3.14]{MS08}, see \cite[Theorem~4.11]{CG26}.

For a related obstruction, see \cite[Lemma~4.14]{CG26}.

\begin{proposition}\label{prop:15.18}
Let $\cC$ be a class of finite abelian groups. If $\cC$ is an $N$-dimensional asymptotic class for some $N\ge 1$, then $\sup_{G\in\cC}L_{p,N+1}(G)<\infty$, that is, $T_{p,N}$ is bounded on $\cC$, for every prime $p$. In particular, suppose that there are a prime $p$ and groups $G_j\in\cC$ $(j\in\N)$ such that $T_{p,n}(G_j)\to\infty$ as $j\to\infty$, for every $n\ge 0$. Then $\cC$ is not an $N$-dimensional asymptotic class for any $N\ge 1$.
\end{proposition}

\begin{proof}[First proof]
Let $\cC$ be an $N$-dimensional asymptotic class, and suppose that $L_{p,N+1}$ is unbounded on $\cC$. Choose $G_j\in\cC$ with $L_{p,N+1}(G_j)\to\infty$ and let $A=\prod_{j\to\cU}G_j$. By Lemma~\ref{lem:3.1} and \eqref{eq:3.2}, $T_{p,n}(G_j)=L_{p,n+1}(G_j)\ge L_{p,N+1}(G_j)$ for $n\le N$. By \L o\'s's theorem $T_{p,n}(A)$ is infinite for $n\le N$, so $A>pA>\dots>p^{N+1}A$ is a chain of pp-definable subgroups with infinite indices and $\ell(A)\ge N+1$. By Theorem~\ref{thm:15.7}, $A$ has a type of U-rank at least $N+1$. Since $\Th(A)$ is stable, this contradicts \cite[Corollary~2.8]{Elw07}.

The second statement follows from the first, because $T_{p,N}=L_{p,N+1}$ on finite groups. It can also be seen directly: if $G_j$ are as in the second statement and $A=\prod_{j\to\cU}G_j$, then by \L o\'s's theorem $T_{p,n}(A)$ is infinite for all $n$, so $A>pA>p^2A>\cdots$ is a chain of pp-definable subgroups with infinite indices and $\ell(A)=\infty$. By Theorem~\ref{thm:15.7}, $A$ has types of U-rank at least $d$ for every $d$. Since $\Th(A)$ is stable, this contradicts \cite[Corollary~2.8]{Elw07} for every $N$.
\end{proof}

\begin{proof}[Second proof]
This proof uses only Definition~\ref{def:15.14} and the $L$-rows; it needs neither ultraproducts nor ranks. Let $\psi(x)$ be the formula $p^N\mid x\wedge px=0$. For every finite abelian group $G$, Lemma~\ref{lem:3.1} gives $|\psi(G)|=|(p^NG)[p]|=p^{L_{p,N+1}(G)}$. Moreover $\log_p|G[p^{N+1}]|=\sum_{k=1}^{N+1}L_{p,k}(G)$, since a cyclic summand of order $p^j$ contributes $\min\{j,N+1\}$ to both sides and summands of order prime to $p$ contribute $0$, and $L_{p,k}(G)$ is nonincreasing in $k$. Hence
\[
|G|\ \ge\ |G[p^{N+1}]|\ =\ p^{\sum_{k=1}^{N+1}L_{p,k}(G)}\ \ge\ p^{(N+1)L_{p,N+1}(G)}\ =\ |\psi(G)|^{N+1}.
\]
Let $\cC$ be an $N$-dimensional asymptotic class, and suppose that $L_{p,N+1}$ is unbounded on $\cC$. Choose $G_j\in\cC$ with $L_{p,N+1}(G_j)\to\infty$; then $|G_j|\to\infty$. Apply Definition~\ref{def:15.14} to $\psi$, with the empty tuple $\bar y$. Since $\Delta$ is finite, infinitely many of the $G_j$ lie in one class $\Phi_{(d,\mu)}$, and $(d,\mu)\ne(0,0)$ because $|\psi(G_j)|\ge 1$. Thus $|\psi(G_j)|/|G_j|^{d/N}\to\mu>0$ along this subsequence. If $d=0$, this contradicts $|\psi(G_j)|=p^{L_{p,N+1}(G_j)}\to\infty$. If $d\ge 1$, it contradicts
\[
\frac{|\psi(G_j)|}{|G_j|^{d/N}}\ \le\ |G_j|^{1/(N+1)-d/N}\ \longrightarrow\ 0.
\]
The second statement follows from the first as in the first proof. Indeed, for the groups $G_j$ of the second statement we have $T_{p,N}(G_j)=L_{p,N+1}(G_j)\to\infty$ for every $N\ge 1$, which contradicts the first statement.
\end{proof}

The index $N+1$ in Proposition~\ref{prop:15.18} cannot be replaced by $N$: by Corollary~\ref{cor:15.22}(1) the class $\{C_{p^N}^{\,t}:t\ge 1\}$ is an $N$-dimensional asymptotic class, while $L_{p,N}(C_{p^N}^{\,t})=t$ is unbounded.

Following \cite[Definition~4.13]{CG26}, for a finite abelian group $G$ let $p\text{-width}(G)=\max_ka_{p,k}(G)$, and for a class $\cC$ let $p\text{-width}(\cC)=\sup_{G\in\cC}p\text{-width}(G)$. \cite[Conjecture~4.30]{CG26} states: if $p\text{-width}(\cC)$ is finite for every prime $p$, then $\cC$ is either a $1$-dimensional asymptotic class or not an $N$-dimensional asymptotic class for any $N\ge 1$.

\begin{theorem}\label{thm:15.19}
Let $\cC$ be a class of finite abelian groups such that $p\text{-width}(\cC)$ is finite for every prime $p$.
\begin{enumerate}[label=\textup{(\arabic*)},topsep=5pt,itemsep=3pt,parsep=0pt]
\item If $\sup_{G\in\cC}r_p(G)<\infty$ for every prime $p$, then $\cC$ is a $1$-dimensional asymptotic class.
\item If $\sup_{G\in\cC}r_p(G)=\infty$ for some prime $p$, then $\cC$ is not an $N$-dimensional asymptotic class for any $N\ge 1$.
\end{enumerate}
In particular, \cite[Conjecture~4.30]{CG26} holds.
\end{theorem}

\begin{proof}
(1) is Theorem~\ref{thm:15.16}. For (2) let $w=p\text{-width}(\cC)$ and fix $n\ge 0$. A group $G\in\cC$ has at most $nw$ cyclic $p$-summands of order at most $p^n$, hence at least $r_p(G)-nw$ cyclic summands of order greater than $p^n$, and $T_{p,n}(G)=\sum_{k>n}a_{p,k}(G)\ge r_p(G)-nw$. Choosing $G_j\in\cC$ with $r_p(G_j)\ge j$, we are in the situation of the second statement of Proposition~\ref{prop:15.18}. Indeed, then $T_{p,n}(G_j)\ge j-nw\to\infty$ as $j\to\infty$ for every fixed $n\ge 0$.

Alternatively, (2) follows from the first statement of Proposition~\ref{prop:15.18} directly from the $\lambda$--$L$ tables. For $G\in\cC$ we have $\lambda_{p,k}(G)=a_{p,k}(G)\le w$ for all $k$ by Lemma~\ref{lem:3.1}, so for every $N\ge 1$
\[
r_p(G)=L_{p,1}(G)=\sum_{k=1}^{N}\lambda_{p,k}(G)+L_{p,N+1}(G)\le Nw+L_{p,N+1}(G).
\]
If $\cC$ were an $N$-dimensional asymptotic class, the right-hand side would be bounded on $\cC$, contrary to $\sup_{G\in\cC}r_p(G)=\infty$.
\end{proof}

In the notation of Section~\ref{sec:3}, for a finite group $G$ we have $r_p(G)=L_{p,1}(G)$, $p\text{-width}(G)=\max_k\lambda_{p,k}(G)$ and $T_{p,n}(G)=L_{p,n+1}(G)$. Thus Theorem~\ref{thm:15.16} and Proposition~\ref{prop:15.18} are conditions on the $L$-rows of the members of $\cC$, and Theorem~\ref{thm:15.19} says that, when the $\lambda$-tables are bounded at every prime, the answer is determined by the first $L$-row.

\begin{remark}\label{rem:15.20}
The last sentence of \cite[Example~4.21]{CG26} states that if $p\text{-width}=1$ for every prime $p$, then the ultraproducts have SU-rank $1$. This holds for infinite ultraproducts of cyclic groups, since then all $T_{p,n}\le 1$ and Theorem~\ref{thm:15.9} gives $\Ur=1$. It fails in general. Fix a prime $p$, let $q_1,q_2,\dots$ be the other primes, and put
\[
B_t=\bigoplus_{k=1}^{t}C_{p^k}\oplus\bigoplus_{i=1}^{t}C_{q_i}\qquad(t\ge 1).
\]
For every prime $q$ the $q$-width of the class $\{B_t:t\ge 1\}$ is $1$. On the other hand $T_{p,n}(B_t)=\max\{t-n,0\}\to\infty$ for every $n$, so by Corollary~\ref{cor:15.13} no nonprincipal ultraproduct of the sequence $(B_t)_{t\ge 1}$ is superstable. The first summand of $B_t$ is the group of \cite[Example~4.8]{CG26}. By Theorem~\ref{thm:15.19}, for classes of finite $p$-width at every prime, the decisive condition is boundedness of the $p$-rank at each prime. For cyclic groups both the $p$-rank and the $p$-width are at most $1$.
\end{remark}

\cite[Corollary~4.24]{CG26} states that a class closed under direct sums is either contained in $\{C_p^{\,t}:t\ge 1\}$ or is not an $N$-dimensional asymptotic class for any $N$. In view of \cite[Example~4.26]{CG26}, where the class $\{C_{p^2}^{\,t}:t\ge 1\}$, which is closed under direct sums, is shown to be a $2$-dimensional asymptotic class, an additional hypothesis is needed. The general statement is the following.

\begin{theorem}\label{thm:15.21}
Let $\cC$ be a class of finite abelian groups which is closed under finite direct sums and contains a nontrivial group. The following are equivalent.
\begin{enumerate}[label=\textup{(\arabic*)}]
\item $\cC$ is an $N$-dimensional asymptotic class for some $N\ge 1$.
\item There are a prime $p$ and a nontrivial finite abelian $p$-group $G_0$ such that every member of $\cC$ is isomorphic to $G_0^{\,t}$ for some $t\ge 0$.
\end{enumerate}
Moreover, for every finite abelian $p$-group $G_0$ of order $p^N$, $N\ge 1$, every class $\cC\subseteq\{G_0^{\,t}:t\ge 0\}$ is an $N$-dimensional asymptotic class.
\end{theorem}

\begin{proof}
We first prove the last statement, which gives (2)$\Rightarrow$(1). Let $|G_0|=p^N$. For a pp-formula $\psi(x)$ let $d(\psi)=\log_p|\psi(G_0)|\in\{0,\dots,N\}$. Since pp-formulas commute with direct sums, for $G=G_0^{\,t}$
\[
|\psi(G)|=|\psi(G_0)|^t=p^{d(\psi)t}=|G|^{d(\psi)/N}.
\]
Let $\varphi(x,\bar y)$ be given, take $\theta_i,\sigma_j$ as in Lemma~\ref{lem:15.15}, and let $\tau(G,\bar a)$ consist of the truth values of the $\sigma_j$ in $G$ and of the values $\delta_S(G,\bar a)$. Then $\tau$ takes finitely many values, each definable by a formula in $\bar y$, and
\[
|\varphi(G,\bar a)|=P_\tau\bigl(|G|^{1/N}\bigr),\qquad P_\tau(X)=\sum_Sc_S\delta_SX^{d(\theta_S(x,\bar 0))}\in\Z[X],\qquad \deg P_\tau\le N.
\]
If $P_\tau\ne 0$ has leading term $CX^d$ with $C>0$, assign to $\tau$ the pair $(d,C)$; then $|P_\tau(X)-CX^d|=O(X^{d-1})=o(X^d)$ for $d\ge 1$, and $P_\tau=C$ for $d=0$. If $P_\tau=0$ or the leading coefficient is negative, assign $(0,0)$. A negative leading coefficient is possible only for groups of bounded order. This verifies Definition~\ref{def:15.14}.

(1)$\Rightarrow$(2). Let $\cC$ be an $N$-dimensional asymptotic class. We use the following consequence of Definition~\ref{def:15.14} for a pp-formula $\psi(x)$ without parameters:

$(\dagger)$ If $G_j\in\cC$ and $|G_j|\to\infty$, then there are $d\in\{0,\dots,N\}$, $\mu>0$ and an infinite set of indices $j$ along which $|\psi(G_j)|/|G_j|^{d/N}\to\mu$.

Indeed, infinitely many $G_j$ lie in one class $\Phi_{(d,\mu)}$, and $(d,\mu)\ne(0,0)$ because $|\psi(G_j)|\ge 1$.

\emph{Step 1: every nontrivial member of $\cC$ has prime power order.} Let $G\in\cC$ and suppose that $|G|=p^am$ with $a\ge 1$, $m>1$ and $p\nmid m$. Let $\psi(x)$ be $p^ax=0$, so $|\psi(G^j)|=p^{aj}$. By $(\dagger)$ for $G_j=G^j$, the sequence $p^{aj}/(p^am)^{jd/N}$ has a subsequence converging to a positive real, which forces $p^{aN}=(p^am)^d$. As $m>1$ is prime to $p$, this gives $d=0$ and then $p^{aN}=1$, a contradiction. Consequently all nontrivial members of $\cC$ are $p$-groups for one prime $p$: if $G$ is a nontrivial $p$-group and $G'$ a nontrivial $q$-group in $\cC$ with $p\ne q$, then $G\oplus G'\in\cC$ contradicts what we have just proved.

\emph{Step 2: proportionality.} For a nontrivial $G\in\cC$ let $g(G)=\log_p|G|=\sum_kk\,a_{p,k}(G)$. Let $G,G'\in\cC$ be nontrivial and $\psi(x)$ pp, and put $a=\log_p|\psi(G)|$, $a'=\log_p|\psi(G')|$, $g=g(G)$, $g'=g(G')$. Consider $G_j=G^j\oplus G'^{\,j^2}\in\cC$. By $(\dagger)$ there are $d$ and an infinite set of $j$ along which
\[
\log_p\frac{|\psi(G_j)|}{|G_j|^{d/N}}=j\Bigl(a-\frac{gd}{N}\Bigr)+j^2\Bigl(a'-\frac{g'd}{N}\Bigr)
\]
converges. A polynomial in $j$ that is bounded on an infinite set of integers is constant, so $a/g=d/N=a'/g'$. Apply this to the formulas $\psi_n(x)\colon p^n\mid x\wedge px=0$, for which $\log_p|\psi_n(G)|=D_{p,n}(G)=\sum_{k>n}a_{p,k}(G)$. We get $\sum_{k>n}a_{p,k}(G)/g(G)=\sum_{k>n}a_{p,k}(G')/g(G')$ for all $n\ge 0$, hence
\[
\frac{a_{p,k}(G)}{g(G)}=\frac{a_{p,k}(G')}{g(G')}\qquad\text{for all }k\ge 1.
\]

\emph{Step 3.} Fix a nontrivial $G_1\in\cC$, let $e$ be the greatest common divisor of the numbers $a_{p,k}(G_1)$, and let $G_0=\bigoplus_kC_{p^k}^{(a_{p,k}(G_1)/e)}$. By Step~2, for every nontrivial $G\in\cC$ the vector $(a_{p,k}(G))_k$ is a positive rational multiple $\frac uv(a_{p,k}(G_0))_k$ with $\gcd(u,v)=1$; since $v$ divides every $a_{p,k}(G_0)$ and the greatest common divisor of these numbers is $1$, we have $v=1$. Thus $G\cong G_0^{\,u}$.
\end{proof}

\begin{corollary}\label{cor:15.22}
\leavevmode
\begin{enumerate}[label=\textup{(\arabic*)}]
\item For every $N\ge 1$ the class $\{C_{p^N}^{\,t}:t\ge 1\}$ is an $N$-dimensional asymptotic class \cite[Examples~4.17, 4.26, 4.27]{CG26}.
\item For every $N\ge 2$ the class $\{C_p^{\,t}\oplus C_{p^N}^{\,t}:t\ge 1\}$ is an $(N+1)$-dimensional asymptotic class \cite[Example~4.29]{CG26}.
\item For distinct primes $p,q$ the classes $\{C_p^{\,m}\oplus C_q^{\,n}:m,n\ge 1\}$ and $\{C_p^{\,m}\oplus C_q^{\,m}:m\ge 1\}$, and hence every class containing one of them, are not $N$-dimensional asymptotic classes for any $N$ \cite[Examples~4.22, 4.23]{CG26}; the same holds for $\{C_{p_1}^{\,t}\oplus\dots\oplus C_{p_M}^{\,t}:t\ge 1\}$ with distinct primes $p_1,\dots,p_M$, $M\ge 2$ \cite[Example~4.25]{CG26}.
\item The class $\{C_p^{\,m}\oplus C_{p^2}^{\,n}:m,n\ge 0\}$ is not an $N$-dimensional asymptotic class for any $N$.
\end{enumerate}
\end{corollary}

\begin{proof}
(1) and (2) are instances of the last statement of Theorem~\ref{thm:15.21}, with $G_0=C_{p^N}$ and $G_0=C_p\oplus C_{p^N}$. The classes in (3) and (4) are closed under direct sums and do not satisfy condition (2) of Theorem~\ref{thm:15.21}; every subclass of an $N$-dimensional asymptotic class is itself an $N$-dimensional asymptotic class.
\end{proof}

Item (1) is also a case of a theorem of Van Abel \cite[Proposition~6.10]{VA24}: if all infinite ultraproducts of members of a class of finite structures are models of one uncountably categorical theory, then the class is an $N$-dimensional asymptotic class, where $N$ is the Morley rank of this theory. In (2) the theory of the infinite ultraproducts is not uncountably categorical, because the two multiplicities can be chosen independently.

\begin{remark}\label{rem:15.23}
Item (4) shows that the conclusion of \cite[Corollary~2.8]{Elw07} does not characterize $N$-dimensional asymptotic classes of finite abelian groups: every infinite ultraproduct of groups $C_p^{\,m}\oplus C_{p^2}^{\,n}$ has exponent dividing $p^2$, so it is $\omega$-stable, and its U-rank is at most $3$ by Theorem~\ref{thm:15.9}.
\end{remark}

\begin{remark}\label{rem:15.24}
Let $p\ne q$ be primes, $G=C_p^{\,m}\oplus C_q^{\,m}$ and $X=G[q]$. For $0\le d\le N$,
\[
\frac{|X|}{|G|^{d/N}}=\Bigl(\frac{q^{\,N-d}}{p^{\,d}}\Bigr)^{m/N}.
\]
Since $q^{N-d}\ne p^d$, this ratio tends to $0$ or to $\infty$ as $m\to\infty$ and never to a positive real number. This gives Corollary~\ref{cor:15.22}(3) directly for these groups and for the classes containing them; for $\{C_{p_1}^{\,t}\oplus\dots\oplus C_{p_M}^{\,t}\}$ one takes $X=G[p_2]$ in the same way.
\end{remark}

\subsection{A criterion in terms of the \texorpdfstring{$L$}{L}-rows}\label{sec:15.7}

The problem of \cite[Section~4.3]{CG26} is to determine which classes of finite abelian groups are $N$-dimensional asymptotic classes. We answer it in terms of the $L$-tables of Section~\ref{sec:3}. Theorem~\ref{thm:15.16} and the last statement of Theorem~\ref{thm:15.21} are special cases; their proofs above give in addition explicit formulas for the sizes of definable sets.

\begin{lemma}\label{lem:15.25}
Let $\psi(x)$ be a pp-formula in one variable without parameters. There is a finite set $E$ of pairs $(p,k)$, $p$ prime, $k\ge 1$, such that, with $\Lambda(G)=\prod_{(p,k)\in E}p^{L_{p,k}(G)}$, either $|\psi(G)|=\Lambda(G)$ for all finite abelian groups $G$, or $[G:\psi(G)]=\Lambda(G)$ for all finite abelian groups $G$.
\end{lemma}

\begin{proof}
Write $\psi$ as a finite conjunction of formulas $jx=0$ and $p^i\mid jx$ \cite[Lemma~2.14]{CG26}. For a prime $p$ and $k\ge 0$ let $\psi(C_{p^k})=p^{f_p(k)}C_{p^k}$ with $0\le f_p(k)\le k$, and put $g_p(k)=k-f_p(k)$, so that $|\psi(C_{p^k})|=p^{g_p(k)}$. Homomorphisms preserve pp-formulas; applying this to the embedding $C_{p^k}\to C_{p^{k+1}}$ and to the projection $C_{p^{k+1}}\to C_{p^k}$ we get $g_p(k)\le g_p(k+1)$ and $f_p(k)\le f_p(k+1)$. Hence for $k\ge 1$ the differences $g_p(k)-g_p(k-1)$ and $f_p(k)-f_p(k-1)$ are $0$ or $1$. Let $G_p$ be the $p$-component of $G$. The interpretations of pp-formulas commute with direct sums, and $\sum_k\lambda_{p,k}(G)g(k)=\sum_k(g(k)-g(k-1))L_{p,k}(G)$ for every function $g$ with $g(0)=0$. Therefore
\begin{align*}
\log_p|\psi(G_p)|&=\sum_{k\ge 1}\bigl(g_p(k)-g_p(k-1)\bigr)L_{p,k}(G),\\
\log_p[G_p:\psi(G_p)]&=\sum_{k\ge 1}\bigl(f_p(k)-f_p(k-1)\bigr)L_{p,k}(G).
\end{align*}
If a conjunct $jx=0$ with $j\ne 0$ occurs, then $\psi(C_{p^k})\subseteq C_{p^k}[j]$, so $g_p$ is bounded by $v_p(j)$; hence $g_p(k)-g_p(k-1)=1$ holds for only finitely many pairs $(p,k)$. Let $E$ be the set of these pairs; the first formula gives $|\psi(G)|=\Lambda(G)$. Otherwise $\psi(G)\supseteq mG$ for some $m\ge 1$ depending only on $\psi$, so $f_p$ is bounded by $v_p(m)$, and the second formula gives $[G:\psi(G)]=\Lambda(G)$, where $E$ is the finite set of pairs with $f_p(k)-f_p(k-1)=1$.
\end{proof}

A different expression for the sizes of these subgroups, through the numbers $|G/cG|$, is given in \cite[Lemma~4.5]{CG26}.

\begin{theorem}\label{thm:15.26}
Let $\cC$ be a class of finite abelian groups and $N\ge 1$. The following are equivalent.
\begin{enumerate}[label=\textup{(\arabic*)}]
\item $\cC$ is an $N$-dimensional asymptotic class.
\item For every prime $p$ and every $k\ge 1$ there is a finite partition of $\cC$ into subclasses, each defined in $\cC$ by a sentence, such that for each subclass $\cC'$ there are $d\in\{0,\dots,N\}$ and $\mu>0$ with
\begin{equation}\label{eq:15.3}
p^{L_{p,k}(G)}=\bigl(\mu+o(1)\bigr)|G|^{d/N}\qquad\text{as }|G|\to\infty,\ G\in\cC'.
\end{equation}
\end{enumerate}
\end{theorem}

\begin{proof}
(1)$\Rightarrow$(2). By Lemma~\ref{lem:3.1}, $p^{L_{p,k}(G)}=|(p^{k-1}G)[p]|$ is the size of the set defined in $G$ by $p^{k-1}\mid x\wedge px=0$. Apply Definition~\ref{def:15.14} to this formula. Since the set contains $0$, the class $\Phi_{(0,0)}$ contains only groups of bounded order, for which \eqref{eq:15.3} imposes no restriction.

(2)$\Rightarrow$(1). Let $\varphi(x,\bar y)$ be a formula and let $\theta_1,\dots,\theta_s$, $\sigma_1,\dots,\sigma_u$ be as in the proof of Lemma~\ref{lem:15.15}. For $S\subseteq\{1,\dots,s\}$ put $H_S(G)=\theta_S(G,\bar 0)$; thus $H_T(G)\le H_S(G)$ if $S\subseteq T$. By Lemma~\ref{lem:15.25} the orders $|H_S(G)|$ are determined by $|G|$ and by finitely many of the numbers $p^{L_{p,k}(G)}$. A common refinement of the corresponding partitions in (2) is a finite partition of $\cC$ into subclasses defined by sentences such that on each subclass $\cC'$, as $|G|\to\infty$,
\[
|H_S(G)|=\bigl(\mu_S+o(1)\bigr)|G|^{d_S/N},\qquad \mu_S>0,\ d_S\in\Z,\qquad S\subseteq\{1,\dots,s\}.
\]
Subclasses containing only groups of bounded order impose no condition, so let $\cC'$ contain groups of arbitrarily large order. Then $0\le d_S\le N$, because $1\le|H_S(G)|\le|G|$. If $S\subseteq T$, then $[H_S(G):H_T(G)]=(\mu_S/\mu_T+o(1))|G|^{(d_S-d_T)/N}$. Hence $d_T\le d_S$; and if $d_T=d_S$, then the index, being an integer, is equal to the constant $i_{S,T}=\mu_S/\mu_T$ for all $G\in\cC'$ of sufficiently large order.

Divide the pairs $(G,\bar a)$ with $G\in\cC'$ into finitely many classes according to the truth values of $\sigma_1,\dots,\sigma_u$ in $G$ and the values $\delta_S=\delta_S(G,\bar a)$ of Lemma~\ref{lem:15.15}; each class is defined by a formula in $\bar y$. Fix one of them. The estimates below are uniform on this class. As in the proof of Lemma~\ref{lem:15.15}, $\varphi(G,\bar a)$ is the disjoint union of the sets
\[
X_T=\theta_T(G,\bar a)\setminus\bigcup_{i\notin T}\theta_{T\cup\{i\}}(G,\bar a),\qquad T\in\cT,
\]
where the family $\cT$ depends only on the class. If $\delta_T=0$, then $X_T=\emptyset$. Let $\delta_T=1$ and $Q=\{i\notin T:d_{T\cup\{i\}}=d_T\}$. For $S\subseteq Q$ the group $H_{T\cup S}=H_T\cap\bigcap_{i\in S}H_{T\cup\{i\}}$ has bounded index in $H_T$, so $d_{T\cup S}=d_T$, and by inclusion--exclusion, for $|G|$ large,
\[
\Bigl|\theta_T(G,\bar a)\setminus\bigcup_{i\in Q}\theta_{T\cup\{i\}}(G,\bar a)\Bigr|=q_T\,|H_T(G)|,\qquad q_T=\sum_{S\subseteq Q}(-1)^{|S|}\,\frac{\delta_{T\cup S}}{i_{T,T\cup S}}.
\]
The union of the other sets $\theta_{T\cup\{i\}}(G,\bar a)$, $i\notin T\cup Q$, has cardinality $o(|H_T(G)|)$, since $d_{T\cup\{i\}}<d_T$ for each such $i$. The number $q_T$ depends only on the class. If $q_T<0$, then the class contains only groups of bounded order and imposes no condition. If $q_T=0$, then $X_T=\emptyset$ for $|G|$ large. If $q_T>0$, then $|X_T|=(q_T\mu_T+o(1))|G|^{d_T/N}$. Let $\cT^+$ be the set of all $T\in\cT$ with $\delta_T=1$ and $q_T>0$. If $\cT^+=\emptyset$, then $\varphi(G,\bar a)=\emptyset$ for $|G|$ large, and we assign the pair $(0,0)$ to the class. Otherwise let $d=\max\{d_T:T\in\cT^+\}$ and let $\mu$ be the sum of $q_T\mu_T$ over all $T\in\cT^+$ with $d_T=d$. Then $\mu>0$ and $|\varphi(G,\bar a)|=(\mu+o(1))|G|^{d/N}$, and we assign the pair $(d,\mu)$. Assign $(0,0)$ to the classes of bounded order and combine all classes with the same pair by finite disjunction. This verifies Definition~\ref{def:15.14}.
\end{proof}

\begin{corollary}\label{cor:15.27}
Let $\cC$ be an $N$-dimensional asymptotic class of finite abelian groups and let $G_j\in\cC$ with $|G_j|\to\infty$. Then $L_{p,k}(G_j)\to\infty$ for at most $N$ pairs $(p,k)$.
\end{corollary}

\begin{proof}
Let $E$ be a nonempty finite set of such pairs. Passing to a subsequence we may assume that \eqref{eq:15.3} holds along $(G_j)$ for every $(p,k)\in E$, with $d=d_{p,k}$; then $d_{p,k}\ge 1$, because the left-hand side tends to infinity. If $K$ is the largest $k$ occurring in $E$, then $\prod_{(p,k)\in E}p^{L_{p,k}(G)}\le\prod_p|G[p^K]|\le|G|$ for every $G$, since $|G[p^K]|=\prod_{k\le K}p^{L_{p,k}(G)}$. Hence $|E|\le\sum_{(p,k)\in E}d_{p,k}\le N$.
\end{proof}

Since $L_{p,k}(G)$ is nonincreasing in $k$, groups $G_j$ with $L_{p,N+1}(G_j)\to\infty$ satisfy $L_{p,k}(G_j)\to\infty$ for the $N+1$ pairs $(p,1),\dots,(p,N+1)$. Hence Corollary~\ref{cor:15.27} contains the first statement of Proposition~\ref{prop:15.18} and gives a further proof of it that does not use ranks. It is more general, since it bounds the total number of pairs $(p,k)$ with $L_{p,k}(G_j)\to\infty$ along the same sequence $(G_j)$.

\begin{example}\label{ex:15.28}
(a) If $\sup_{G\in\cC}r_p(G)<\infty$ for every prime $p$, then each $L_{p,k}$ takes finitely many values on $\cC$, and \eqref{eq:15.3} holds with $d=0$ and $\mu=p^r$ on the subclass defined by ``$L_{p,k}=r$''. This is Theorem~\ref{thm:15.16}.

(b) If $G_0$ is a $p$-group of order $p^N$ with $N\ge 1$, then $p^{L_{p,k}(G_0^{\,t})}=|G_0^{\,t}|^{L_{p,k}(G_0)/N}$ and $L_{p,k}(G_0)\le N$. This is the last statement of Theorem~\ref{thm:15.21}.

(c) Let $B_t=C_p^{\,t}\oplus C_{p^t}$ \cite[Example~4.28]{CG26}. Then $|B_t|=p^{2t}$, $L_{p,1}(B_t)=t+1$ and $L_{p,k}(B_t)=1$ for $2\le k\le t$. So $p^{L_{p,1}(B_t)}=p\,|B_t|^{1/2}$, the other rows are eventually constant, and $\{B_t:t\ge 1\}$ is a $2$-dimensional asymptotic class, as stated in \cite{CG26}.

(d) Two primes. Since $\log_32$ is irrational, there are $m_j,n_j\to\infty$ with $2^{m_j}/3^{n_j}\to 1$. For $G_j=C_2^{\,m_j}\oplus C_3^{\,n_j}$ the numbers $2^{L_{2,1}(G_j)}$ and $3^{L_{3,1}(G_j)}$ are both $(1+o(1))|G_j|^{1/2}$, and all other rows vanish. So $\{G_j:j\in\N\}$ is a $2$-dimensional asymptotic class with infinite $2$-width and infinite $3$-width. Thus in Corollary~\ref{cor:15.22}(3) the obstruction is not the presence of two primes but the relative growth of the two components.
\end{example}

\subsection{MS-measurability and minimal asymptotic dimension}\label{sec:15.8}

A structure is \emph{MS-measurable} \cite{MS08,EM08} if there is a function $X\mapsto(\Dim X,\Meas X)\in(\N_0\times\R_{>0})\cup\{(0,0)\}$ on its definable sets such that $(\Dim X,\Meas X)=(0,|X|)$ for finite $X$, the function takes only finitely many values on each family defined by a formula $\varphi(\bar x,\bar y)$ without parameters, each of them on a parameter-free definable set of tuples $\bar y$, and for a definable surjection $X\to Y$ with $Y\ne\emptyset$ all of whose fibers have the value $(d,\mu)$ one has $\Dim X=\Dim Y+d$ and $\Meas X=\mu\Meas Y$. More generally, partition $Y$ into nonempty definable sets $Y_i$ according to the fiber values $(d_i,\mu_i)$. If $Y_i$ has value $(e_i,\nu_i)$, then $\Dim X=\max_i(d_i+e_i)$ and $\Meas X=\sum_{d_i+e_i=\Dim X}\mu_i\nu_i$ \cite[Definition~3.1]{EM08}. For a finite disjoint union of nonempty definable sets, the dimension is the maximum of the dimensions of the pieces and the measure is the sum of the measures of the pieces of maximal dimension \cite[Lemma~3.3]{EM08}. By \cite[Example~4.8]{CG26} not every pseudofinite abelian group is MS-measurable; the following theorem characterizes the infinite MS-measurable abelian groups.

\begin{theorem}\label{thm:15.29}
For an infinite abelian group $A$ the following are equivalent.
\begin{enumerate}[label=\textup{(\arabic*)}]
\item $A$ is MS-measurable.
\item $A$ is pseudofinite and $\Th(A)$ is superstable.
\item For some $N\ge 1$, $A$ is elementarily equivalent to an ultraproduct of members of an $N$-dimensional asymptotic class of finite abelian groups.
\end{enumerate}
If these conditions hold, then the least $N$ in \textup{(3)} is $\Ur(A)=\sum_{(p,k)\in\cI(A)}k+\varepsilon(A)$.
\end{theorem}

\begin{proof}
(3)$\Rightarrow$(1). An infinite ultraproduct of members of an $N$-dimensional asymptotic class is MS-measurable \cite[Proposition~3.9]{EM08}, and MS-measurability is preserved under elementary equivalence \cite[Remark~3.8]{EM08}.

(1)$\Rightarrow$(2). The theory of an MS-measurable structure is supersimple \cite[Corollary~3.7]{EM08}, and $\Th(A)$ is stable, so it is superstable. Let $p$ be a prime and $k\ge 0$, and put $X=p^kA$, $Y=p^{k+1}A$ and $Z=(p^kA)[p]$. The fibers of the surjection $X\to Y$, $x\mapsto px$, are the cosets of $Z$, so $\Dim X=\Dim Y+\Dim Z$ and $\Meas X=\Meas Y\cdot\Meas Z$. If $[X:Y]=m$ is finite, then $X$ is a disjoint union of $m$ translates of $Y$, so $\Dim X=\Dim Y$ and $\Meas X=m\Meas Y$; hence $\Dim Z=0$ and $\Meas Z=m$. A definable set of dimension $0$ is finite, because an infinite one would contain $n$ points, and so have measure at least $n$, for every $n$; hence $|Z|=m$. If $[X:Y]$ is infinite, then $\Dim Y<\Dim X$, since otherwise $\Meas X\ge n\Meas Y$ for every $n$; hence $\Dim Z>0$ and $Z$ is infinite. So condition (iii) of Theorem~\ref{thm:4.4} holds, and $A$ is pseudofinite.

(2)$\Rightarrow$(3). By Corollary~\ref{cor:15.13}, $\Sigma(A)$ is finite. Let $S\equiv A$ be a Szmielew group as in \eqref{eq:15.1}, and $\cI=\cI(A)$. By the proof of Theorem~\ref{thm:15.9}, $\cI=\{(p,k):\kappa_{p,k}=\aleph_0\}$ is finite, $\lambda_p$ and $\mu_p$ are finite, for each $p$ only finitely many $\kappa_{p,k}$ are not $0$, and $\varepsilon(A)=0$ if and only if the summand $C$ of the decomposition $S=B\oplus C$ in the proof of Theorem~\ref{thm:15.9} is finite, which holds if and only if $A$ is bounded. By Theorem~\ref{thm:4.4}(v) applied to $S$, $\lambda_p=\mu_p$. Indeed, for $n$ with $\kappa_{p,k}=0$ for all $k>n$, \eqref{eq:15.2} gives $D_{p,n}(S)=\lambda_p$ and $T_{p,n}(S)=\mu_p$, both finite and equal by Theorem~\ref{thm:4.4}(iii). Put $\kappa'_{p,k}=0$ for $(p,k)\in\cI$ and $\kappa'_{p,k}=\kappa_{p,k}$ otherwise, and for $j\in\N$ let
\[
E_j=\bigoplus_{p\le j}\Bigl(\bigoplus_{k\le j}C_{p^k}^{(\kappa'_{p,k})}\oplus C_{p^{j+1}}^{(\mu_p)}\Bigr)\oplus E'_j,
\]
where $E'_j=0$ if $\varepsilon(A)=0$, and $E'_j$ is cyclic of prime order greater than $j$ if $\varepsilon(A)=1$. If $\varepsilon(A)=0$, then all $\mu_p$ are $0$ and $E_j$ is a fixed finite group for large $j$; put $X_j=j$ in this case. If $\varepsilon(A)=1$, put $X_j=|E_j|$, which tends to infinity. For the finitely many primes $p$ occurring in $\cI$ let $m_{p,j}$ be the largest integer with $p^{m_{p,j}}\le X_j$, and put
\[
G_j=\bigoplus_{(p,k)\in\cI}C_{p^k}^{(m_{p,j})}\oplus E_j.
\]
Since $1/p<p^{m_{p,j}}/X_j\le 1$, we may pass to a subsequence along which these quotients converge to positive numbers $\alpha_p$. A single subsequence can be chosen for all these primes by compactness of the finite product of the intervals $[1/p,1]$. We use only this subsequence from now on. Along it we keep the notation $E_j$, $X_j$, $m_{p,j}$ and $G_j$. Let $N=\sum_{(p,k)\in\cI}k+\varepsilon(A)$; this is $\Ur(A)$ by Theorem~\ref{thm:15.9}, and $N\ge 1$. Then $|G_j|=(\nu+o(1))X_j^N$ for some $\nu>0$. In fact $\nu=\bigl(\lim_j|E_j|/X_j^{\varepsilon(A)}\bigr)\prod_{(p,k)\in\cI}\alpha_p^k$, with the empty product equal to $1$. Fix $p$ and $k$, and put $h=|\{i\ge k:(p,i)\in\cI\}|$. For large $j$ we have $L_{p,k}(G_j)=h\,m_{p,j}+\sum_{i\ge k}\kappa'_{p,i}+\mu_p$, where we omit the first term if $h=0$. Thus $p^{L_{p,k}(G_j)}=(\mu+o(1))|G_j|^{h/N}$ for some $\mu>0$, and $h\le N$. By Theorem~\ref{thm:15.26}, $\{G_j\}$ is an $N$-dimensional asymptotic class. Let $G$ be a nonprincipal ultraproduct of the groups $G_j$. By Proposition~\ref{prop:5.3}, $a_{p,k}(G)$ is infinite for $(p,k)\in\cI$ and equal to $\kappa_{p,k}$ otherwise, and $s_p(G)=q_p(G)=\mu_p$; moreover, $G$ is bounded if and only if $\varepsilon(A)=0$, that is, if and only if $A$ is bounded. So $G\equiv S\equiv A$ by Szmielew's theorem.

Finally, if \textup{(3)} holds with some $N$, then $\Ur(A)\le N$ by \cite[Corollary~2.8]{Elw07}.
\end{proof}

The equivalence of (1) and (2) can also be obtained by comparing Kestner's classification \cite[Theorem~4.13]{Kes14} with Theorem~\ref{thm:4.4}(v) and Corollary~\ref{cor:15.13}. By the last statement of the theorem, the dimensions $N$, $2$ and $N+1$ found in \cite[Examples~4.27--4.29]{CG26} are the least possible ones, since they are the U-ranks of the infinite ultraproducts.

\section{Conclusion}\label{sec:16}

Pseudofiniteness of an infinite abelian group is an algebraic property. It is the balance, up to the distinction finite/infinite, of kernels and cokernels of multiplication by $p$ on the layers $p^kA$ (Theorem~\ref{thm:4.4}); equivalently, for each prime either $a_{p,k}(A)\ne 0$ for infinitely many $k$ or $b_p$ and $c_p$ are equal or both infinite. These criteria are read off directly from the invariants of the group itself, and the $\lambda$--$L$ table construction gives explicit finite groups realizing prescribed invariants. Isomorphism with an ultraproduct of finite groups over $\N$ is a strictly stronger property, which depends on the cardinals (Theorem~\ref{thm:12.1}); it holds exactly for the saturated pseudofinite groups of cardinality $\cont$ (Theorem~\ref{thm:10.7}), which serve as canonical models of pseudofinite theories (Theorem~\ref{thm:13.2}). Relative to the work of Eklof and Ivanov on ultrapowers, what is specific to finite factors is the finite balance $(p^kF)[p]\cong p^kF/p^{k+1}F$, which gives $s_p=q_p$ and hence $b_p=c_p$. The same invariants also determine the U-rank of pseudofinite groups with finitely many infinite layers (Theorem~\ref{thm:15.9}), and the $L$-rows characterize the $N$-dimensional asymptotic classes of finite abelian groups (Theorem~\ref{thm:15.26}).

An isomorphism classification of all pseudofinite groups would in particular classify all reduced $p$-groups (Remark~\ref{rem:4.7}); the two levels of the paper, elementary equivalence for all pseudofinite groups and isomorphism inside $\cK$, are the natural ones.

\section{Acknowledgments}

The authors thank the participants of the Seminar on Model Theory named after Academician A.~D.~Taimanov at L.~N.~Gumilyov Eurasian National University (Astana, Kazakhstan).

The authors presented the main ideas of this paper, including those concerning pseudofinite abelian groups, at seminars held at Peking University (Beijing, December 2025) and Vietnam National University (Hanoi, December 2026), as well as at model theory workshops at Fudan University (Shanghai, October 2025) and Nazarbayev University (Astana, September 2026), and at the Alatoo Model Theory Day (Bishkek, November 2026).

This research was supported by the Science Committee of the Ministry of Science and Higher Education of the Republic of Kazakhstan (Grant No.~AP26194247).

\end{document}